\documentclass[12pt,reqno]{article} %{amsart}
\usepackage{amsmath,amsfonts,amssymb,amsthm}
\usepackage{thmtools}
\usepackage[left=3cm,top=3cm,right=3cm,bottom=3cm]{geometry}
\usepackage[usenames,dvipsnames]{color}
\usepackage{bbm,bm}
\usepackage{dsfont}	%for indicator function

\usepackage{xcolor}
\usepackage{tikz}
\usepackage{enumitem}
\usepackage[colorlinks]{hyperref}
\usepackage[noabbrev,capitalize]{cleveref}
\usepackage{graphicx}

\date{}

  \newcommand{\lab}[1]{\label{#1}}                % hides labels

\newcommand{\remove}[1]{}
\usepackage{ifthen} %Used to alt the 'star notation'
\remove{

}

\newtheorem{thm}{Theorem}[section]
\newtheorem{lemma}[thm]{Lemma}
\newtheorem{prop}[thm]{Proposition}
\newtheorem{claim}[thm]{Claim}
\newtheorem{coro}[thm]{Corollary}
\newtheorem{rem}[thm]{Remark}

\newtheorem{defn}[thm]{Definition}
\newtheorem{obs}[thm]{Observation}

\numberwithin{equation}{section}

 \newcommand{\N}{{\mathbbm N}}
\newcommand{\R}{{\mathbbm R}}
\newcommand{\Prob}{\mathbbm{P}}
\newcommand{\Bin}{\mathrm{Bin}}
\newcommand{\pr}{\Prob}
\renewcommand{\Pr}{\Prob}
\newcommand{\E}{\mathbbm E}

\newcommand{\Ind}{\ensuremath{\mathds{1}}}

\newcommand{\ff}[2]{( #1 )_{#2}} %Notation: Falling factorials

\newcommand{\bo}{O}
\newcommand{\la}{\lambda}
\newcommand{\eqn}[1]{(\ref{#1})}
\newcommand{\be}{\begin{equation}}
\newcommand{\bel}[1]{\begin{equation}\lab{#1}\ }
\newcommand{\ee}{\end{equation}}
\newcommand{\bean}{\begin{align*}}
\newcommand{\eean}{\end{align*}}
\newcommand{\bea}{{\begin{align}}}
\newcommand{\eea}{{\end{align}}}

\newcommand{\inprob}{{\,\in\,}}
\newcommand{\edge}{{P2}}
\renewcommand{\path}{{P3}}
 \newcommand{\Rcal}{{\cal R}} % repetition set

\newcommand{\dsetminus}{\dset^-} % This has a  lower bound on degrees
\newcommand{\dsetplus}{\dset} % this is the version with no lower bound on degrees

 \newcommand{\Gcal}{{\cal G}} % set of graphs with correct colour degrees on V2
\newcommand{\btheta}{\bm{\theta}} % computes degees induced by a set
 \newcommand{\Fcal}{{\cal F}} % an event determining t-degree sequence
 \newcommand{\Jcal}{{\cal J}} % with subscript, an event  
\newcommand{\Ucal}{{\cal U}} % a property of a subset of [n^2]
\newcommand{\cE}{{\cal E}} % set of equality pairs
\newcommand{\Dv}{{\bf D}} % random deg seq
\newcommand{\M}{{\cal M}} % space of multinomials
\newcommand{\Lat}[1]{{\cal DB}(#1)} % a space of deg seqs of bipartite graphs
\newcommand{\ds}{\ensuremath{{\bf d}}}		%degree sequence
\newcommand{\dv}{\ds}		%degree sequence
\newcommand{\dsr}{\ensuremath{{\bf D}}}		%random degree sequence in the independent multinomial model
\newcommand{\dg}[2]{\ensuremath{ d_{#1 , #2}}}	%degree of a vertex #1 in color #2
\newcommand{\ud}[2]{\ensuremath{{\bf e}_{#1 , #2}}}		%unit degree sequence for subtraction (vertices #1, colors #2)
\newcommand{\dset}{\ensuremath{\mathfrak{D}}}	%set of all degree sequences considered
\newcommand{\D}{\dset}
\newcommand{\tbeta}{\tilde\beta}      % modified beta
\newcommand{\ttau}{\tilde\tau}      % modified tau
\newcommand{\td}{\tilde d}
\newcommand{\tdv}{\tilde \dv}

\newcommand{\istar}{{i^*}}
\newcommand{\kstar}{{k^*}}
\newcommand{\ctstar}{{^*\ct }}
\newcommand{\dvstar}{{^*\dv }}
\newcommand{\dvstarp}{{^*\wtdvp }}
\newcommand{\dstar}{{^*d }}

\newcommand{\ellstar}{{^*\ell }}
\newcommand{\xstar}{{^*x }}
\newcommand{\ystar}{{^*y }}
\newcommand{\tstar}{{^*t }}

\newcommand{\Ltilde}{{  \widetilde L}}

\newcommand{\wtdvp}{\widetilde{\dv'}}
\newcommand{\wtdp}{\widetilde{d'}}

\newcommand{\se}{\ensuremath{\subseteq}}		
\newcommand{\sm}{\ensuremath{\setminus}}		

\newcommand{\ct}{\ensuremath{\mathrm{ct}}}
\newcommand{\dFun}{\ensuremath{\mathrm{{\bf ds}}}}

\newcommand{\NrC}{\ensuremath{\mathfrak{N}}}	%Number of graphs with a given degree sequence

\renewcommand{\P}[2]{\ensuremath{P_{#1 , #2}}}	%Prob of path #1 with colors #2
\newcommand{\B}[2]{\ensuremath{B_{#1 , #2}}}	%'Bad' probabilities
\newcommand{\Ra} [2]{\ensuremath{R_{#1 , #2}}}	%Ratio NrC(d)/NrC(d-e1vt+e2vt)

\newcommand{\Pg}[2]{\ensuremath{\mathcal{P}_{#1 , #2}}}	%Asymptotic approximation for \P
\newcommand{\Bg}[2]{\ensuremath{\mathcal{B}_{#1 , #2}}}	%Approximation \B

\renewcommand{\dg}[2]{			%Use this command for d_a instead of d_{a,*} 
 \ifthenelse{\equal{#2}{*}}{\ensuremath{ d_{#1}}}{\ensuremath{ d_{#1 , #2}}}
 }

\begin{document}
\title{On the asymptotic number of Latin rectangles}
  \author{ Kevin Leckey \\
            School of Mathematics\\
            Monash University VIC 3800\\
            Australia \\
                        {\tt  kevin.leckey@tu-dortmund.de}
        \and Anita Liebenau\thanks{Supported by an ARC DECRA Fellowship DE170100789 and ARC  DP220103074.}\\
            School of Mathematics and Statistics\\
            UNSW Sydney NSW 2052\\
            Australia\\
            {\tt a.liebenau@unsw.edu.au }
        \and Nick Wormald\thanks{Research supported by the Australian Laureate Fellowships grant FL120100125 and ARC DP220103074.}\\
            School of Mathematics\\
            Monash University VIC 3800\\
            Australia \\
            {\tt nick.wormald@monash.edu}
            }

\maketitle

\begin{abstract} 
 Estimates of the number of $k\times n$ Latin rectangles  have appeared, with ever-increasing upper bounds on $k$, for the past 80 years. The last published result was by Godsil and McKay in 1990, for $k=o(n^{6/7})$. We show that their formula also holds for all $k=o(n/\log^2 n)$. All the previous milestones were achieved by estimating the number of ways of adding a new compatible row to a random $(k-1)\times n$ Latin rectangle. Our method is completely different, and gives additionally a more general formula for the number of $k\times n$ matrices with entries from $\{1,\ldots, n\}$, with distinct entries in each column, and with given frequencies of each entry in each row.
 \end{abstract}

\section{Introduction}
 A Latin rectangle is a matrix in which each row is a permutation of $\{1,\ldots,n\}$, where~$n$ is the number of columns, and each column has distinct entries. 
% Thus a $k\times n$ Latin rectangle is equivalent to a properly $k$-edge-coloured $\rho$-regular bipartite graph on $n$ vertices.
Let $\mathfrak{L}_{k,n}$ be the number of $k\times n$ Latin rectangles.

Riordan~\cite{R44} first showed that  $\mathfrak{L}_{3,n}\sim (n!)^3e^{-3}$, and soon after Erd{\H o}s and Kaplansky~\cite{ErdosKaplansky} showed $\mathfrak{L}_{k,n}\sim(n!)^k e^{-k(k-1)/2}$
for $k<(\log n)^{3/2-\epsilon}$, and Yamomoto~\cite{Y51} extended the validity of this estimate to $k<n^{1/3-\epsilon}$. To reach higher values of $k$, a correction term is necessary, and Yamamoto~\cite{Y69} showed that $\mathfrak{L}_{k,n}\sim(n!)^k e^{-k(k-1)/2 - k^3/6n}$  for $k = o(n^{5/12})$. 
Stein~\cite{Stein} showed this in turn applies for larger $k$, up to $k = o(n^{1/2})$.
The next   step was a big one,   made by Godsil and McKay~\cite{GodsilMcKay} in 1990: 
$$
\mathfrak{L}_{k,n}\sim \frac{(n!)^k ([n]_k)^n }{e^{k/2}\left(1-\frac k n \right)^{n/2} n^{k n}} \ \mbox{ for $k = o(n^{6/7})$}.
$$ 
They conjectured that this relation holds for all $k=o(n^{1-\delta})$, for every fixed $\delta>0$.

There the progress was stalled for more than 25 years, until we announced the main result of the present paper (see for example~\cite{W})  that the above estimate is valid for all $k=o(n/\log^3 n)$, which in particular   verifies the conjecture in~\cite{GodsilMcKay}.
 Our main result now gives a slight improvement to  
$k=o(n/\log^2 n)$.  We moreover conjectured (see for example~\cite{Wtalk}) that the formula remains valid for all $k=o(n)$, which was recently announced to be solved by Li~\cite{Li} with an AI-assisted proof  that uses a very different approach from ours.

All the above-mentioned papers achieve their results essentially by considering the number of ways to extend a random $(k-1)\times n$ Latin rectangle by adding one more valid row. We have a completely different approach that is based on taking a more general class of (improperly) edge-coloured bipartite graphs, and applying the enumeration technique developed by the second and third authors~\cite{LW} for counting graphs with given degrees. This technique relies on a very particular way of writing recursions for the numbers so that certain mappings defined by the recursions are contractive.

To free up ``$k$", we henceforth use $\rho$ for the number of rows. Let $\mathfrak{L}_{\rho,n}$ be the number of Latin rectangles with $\rho$ rows and $n$ columns.  We assume for convenience that $\rho=\omega( \log^2 n)$, as the result has long been known for smaller $\rho$. This assumption is not required for our method, but it simplifies several of the details in the proof. We use $\ff x y =x (x-1) \cdots (x-y+1)$, and  $\alpha_n\ll\beta_n$   means $\alpha_n=o(\beta_n)$. The proof we use yields in a natural way a different formula that is easily seen to be equivalent to that of Godsil and McKay by standard expansions.  
\begin{thm}\lab{t:main}
If $\log^2 n \ll \rho = \rho(n)\ll n/\log^2  n$ as $n\rightarrow\infty$, then
\begin{align*}
\mathfrak{L}_{\rho,n} =\left( \frac{n!}{\sqrt e}\right)^\rho \frac{ \ff n \rho^{2n}}{\ff {n^2} {\rho n}} \big (1+O \big (\sqrt{\rho\log(n/\rho )/n}\log n\big )\big ).
\end{align*}
\end{thm}

In order to carry out our technique, we  need to consider a generalisation of Latin rectangles which we will call {\em $\rho\times n$ column-Latin rectangles}. These are $\rho \times n$ matrices with all entries in $[n]=\{1,\ldots, n\}$ in which each column contains   distinct entries.  Latin rectangles are just   column-Latin rectangles with distinct entries in every row. We define the {\em row profile} of such a matrix to be the matrix $\dv$ with $(i,j)$ entry $d_{i,j}$ being the number of  occurrences of entry  $j$ in row $i$ for $j\in [n]$ and $i\in [\rho]$.
Below, for our proofs, we interpret such rectangles  as edge-coloured bipartite graphs. Alternatively, in preferential voting, the number of such rectangles with row profile $\dv$ is  the number of ways that $n$ people can rank their preferred $\rho$ out of $n$ candidates such that candidate  $j$ is ranked in position $i$  on exactly $d_{i,j}$ voting cards (for all $i$ and $j$).

The following theorem gives the distribution of row profiles for random $\rho\times n$ column-Latin rectangles. 
It is asymptotically a conditional multinomial distribution. More precisely, the numbers of such rectangles with given row profiles is given asymptotically for all ``typical'' row profiles.  The theorem assumes the definition of {\em conservative} matrices in \cref{defD0} as well as the (rather complicated) definition of $H(\dv)$ in~\eqn{Hdef}. It gives the number of column-Latin rectangles with a given ``typical" row profile.  The choice of    $3 \log  n$ for the upper bound  on
 $d_{i,j}$   is   somewhat arbitrary, but convenient, for our method, and  covers all but a vanishingly small proportion of the $k\times n$ Latin rectangles for the values of $k$ that we consider.
\begin{thm}\lab{t:general}
Suppose $\log^2 n \ll \rho\ll n/\log^2  n$.  
Then  for a conservative matrix $\dv$,  the number of  $k\times n$   column-Latin rectangles with row profile $\dv$ is  
\begin{align*}
 \frac{(n!)^{ n+\rho} \ff n \rho^{n}\, H(\dv) 
	\left(1+O( \lambda+\rho \log^2 n/n)\right)}{e^{\rho/2} (n^2)_{\rho n} 
	 \prod_{j\in [n]}\Big( (n-d_j)! \prod_{ i\in [\rho]} d_{i,j}! \Big)}, 
\end{align*}
 uniformly as  $n\rightarrow\infty$, where $d_j=\sum_i d_{i,j}$.
 Moreover, the probability that a $\rho\times n$ column-Latin rectangle chosen uniformly at random does not have a conservative row profile tends to 0. 
\end{thm}

 The value of  $H(\dv)$ turns out to be 1 when all $d_{i,j}$ are equal to 1,  and thus \cref{t:main} agrees with \cref{t:general} in this  special case. On the other hand, the typical value of  $H(\dv)$ is quite different, roughly $e^{\rho/2}$, as shown in \cref{lem:H-expec}. 

 We note here that our results also give an accurate formula  for the number of partial Latin rectangles (i.e.\ with  up to say $\log n$ entries blank). However, this result is very restrictive, in the sense that our method is fine-tuned in this paper to Latin rectangles and would give a much broader range of this type of result after some small adjustments.

\tableofcontents

\section{Preliminaries and sketch of proof}

\subsection{Notation}\label{sec:notation}
 We use $\N_0$ for the non-negative integers, and the following standard asymptotic notation. Let $(\alpha_n)_{n\in\N_0}$ and $(\beta_n)_{n\in\N_0}$  be real-valued sequences. As usual, $\alpha_n=\bo(\beta_n)$ denotes the existence of a constant $C>0$ such that $|\alpha_n| \leq C |\beta_n|$ for all $n\in\N_0$,  $\alpha_n=o(\beta_n)$ denotes   $\alpha_n/\beta_n \rightarrow 0$ as $n\rightarrow\infty$, and $\alpha_n\sim\beta_n$ denotes $\alpha_n=\beta_n(1+o(1))$.   We also use $\alpha_n\ll \beta_n$, or $\beta_n \gg \alpha_n$, if $\alpha_n = o(\beta_n).$  
 Througout the paper, we let 
$$\istar = \kstar = \lceil \log n\rceil,$$ 
(using two variables to distinguish their   different roles in our proofs). 

We now formalise the  bipartite graph  setting  used in our arguments. 
 Let $A$ and $V$ be disjoint sets, each of size $n$. Whenever it is useful, we implicitly assume that the vertices have been canonically labelled as $A=A_n=\{a_1,\ldots, a_n\}$ and $V=V_n=\{v_1,\ldots, v_n\}$. 
We denote by $Q=Q_n=[\rho]$ the set of (edge) colours, and we assume that $Q$ is disjoint from $A$ and $V$.   
All our graphs are simple. 
To each column-Latin rectangle we associate a coloured bipartite graph as follows.  In the graph, there is an edge $a_iv_j$  of colour $q$ if and only if the $(q,j)$ entry of the rectangle is $i$. Thus $A$ corresponds to the entries of the rectangle, $V$ to columns, and $Q$ to rows.
If the  row profile  of the rectangle is $\dv=(d_{a,q})$ then $d_{a,q}$ is the number of edges of colour $q$ incident with vertex $a$ in the associated graph.

We need to consider a wider class of bipartite graphs than those corresponding to column-Latin rectangles. Given $n$ and $\rho$,  let $\ds=(\dg x q)_{x\in A\cup V, q\in Q}$ be a matrix of nonnegative integers (with rows indexed by the vertices in $A\cup V$,  with the convention that rows indexed by $A$ come first). For convenience, we call such a matrix a   {\em colour-degree sequence} (or {\em cd-sequence} for short).   We say that an edge-coloured bipartite graph $G$ with vertex set $A\cup V$ as above, and colour set $Q$, has {\em  cd-sequence $\ds$} if the degree of $x$ in $G|_q$ is equal to $\dg x q$ for every $x\in A\cup V$ and $q\in Q$. If  an edge-coloured bipartite graph $G$ exists with vertex partition $(A,V)$ and cd-sequence $\dv$, we say that $\dv$  is {\em realisable}. Observe that such a graph corresponds to a column-Latin rectangle if and only if $\dg v q=1$ for all $v\in V$ and $q\in Q$, and to a Latin rectangle if and only if, in addition, $\dg a q=1$ for all $a\in A$ and $q\in Q$.  Clearly, the restriction of  the cd-sequence to the rows indexed by $A$  is the  row profile of the corresponding rectangle.  

Given an arbitrary cd-sequence $\dv$, let 
$\NrC(\ds)$ denote the number of bipartite graphs with vertex partition $(A,V)$ as above which have cd-sequence $\dv$. 
Let ${\bf 1}$ denote the cd-sequence $(\dg v t)_{v\in A\cup V, t\in Q}$ with $\dg x t=1$ for all $x\in A \cup V$ and $q\in Q$. By the correspondence between coloured bipartite graphs and Latin rectangles, $\NrC ({\bf 1})$ is the number of  $\rho\times n$ Latin rectangles. 
In order to determine $\NrC ({\bf 1})$, we first consider graphs with the following type of degree sequence, that is, for which every vertex in $V$ has  all  colour-degrees equal to 1. 
 \begin{defn}\label{def_ds}Let $\dset$ be the set of all cd-sequences $(\dg x q)_{x\in A\cup V, q\in Q}$ which satisfy
\begin{align*}
\dg v q&=1 \ \text{ and }\  %\dg a q\in\N_0,\quad 
\sum_{a\in A} \dg a q=n\quad 
 \mbox{for all $v\in V$, $q\in Q$},
\end{align*}
and let $\mathcal{G}$ denote the set of bipartite graphs with vertex partition $(A,V)$ whose cd-sequence is in $\dset$. The probability space on $\cal G$ with uniform measure is denoted by $\Lat{n,\rho}$.
\end{defn} 
 Again by the above correspondence,    $\NrC(\ds)$ is the number of $\rho\times n$ column-Latin rectangles for  $\ds\in\dset$, and a random sample from $\Lat{n,\rho}$ corresponds to a uniformly random $\rho\times n$ column-Latin rectangle.

%
%\nmc{Note for later section: Need to recall defn of $\Lat{n,\rho}$ in Section~\ref{s:mainproof}.}

\subsection{Preliminary lemmas}

The proof of the following lemma is trivial and hence omitted.
\begin{lemma}\lab{l:graphmodel}
The edges of a random graph $G\in \Lat{n,\rho}$ can be generated as follows. Independently for each vertex $v\in V$, do the following. Choose a set of $\rho$ distinct vertices in $ A$ uniformly at random, and then   join $v$ to each of these, choosing the $\rho$ edge colours uniformly at random subject to each colour appearing once. 
 \end{lemma}

\begin{lemma}\lab{lem:count:D1}
Let $\dset$ be as in Definition \ref{def_ds}. Then
\begin{align*}
\sum_{\ds\in\dset} \NrC(\ds)= \ff n \rho^n.
\end{align*}
\end{lemma}
\begin{proof}The sum in the lemma is equal to $|\mathcal{G}|$, and each graph   can be generated in a unique way by the procedure in \cref{l:graphmodel}.  Since there are $\ff n \rho$ choices for each $v\in V$, %we obtain a total number of $\ff n \rho^n$ elements in \eqref{def_Gset} as claimed.
the lemma follows.
\end{proof}
  
  \subsection{Sketch of   proof}

The proof of \cref{t:main} is based on  the   approach introduced in~\cite{LW} that applies to graphs with given degrees having certain edges forbidden, in particular Lemma~2.1 and the template of the method in Section~4 in that paper. Ratios of numbers of graphs with similar degree sequences are  estimated  in terms of recurrences which are of a very special type, such that when initialised with estimates of the numbers, applying the recurrences gives more accurate estimates.  

As observed above, for Theorem~\ref{t:main} we just need to estimate $\NrC ({\bf 1})$. Recall that $\dset$ contains the set of degree sequences of graphs in $\Lat{n,\rho}$. We first define a convenient subset  $\dset_0$ of $\dset$ that contains the degree sequences of ``almost all'' graphs in $\Lat{n,\rho}$. For arbitrary $\dv\in  \dset_0$, we estimate the ratio   $\NrC (\dv)$/$\NrC ({\bf 1})$ to high accuracy. To do this, we  consider the ratios $\NrC (\dv) / \NrC (\dv') $ for two ``neighbouring'' cd-sequences $\dv$ and $\dv'$, i.e.\ where $\dv'$ is the same as $\dv$ except for two components, one of which is greater by 1 and the other smaller by 1. The desired ratio $\NrC (\dv)$/$\NrC ({\bf 1})$ can be expressed as a telescoping product of the ratio $\NrC (\dv)$/$\NrC ({\bf 1})$ over an appropriate set of neighbouring cd-sequences $\dv$ and $\dv'$.  In view of \cref{lem:count:D1}, we will use $ \sum_{\dv\in \dset_0} \NrC (\dv) / \NrC ({\bf 1}) $ as an estimate of  $ \ff n \rho^n/ \NrC ({\bf 1})$, and hence $\NrC ({\bf 1})$. This estimate is shown to be accurate by using sharp concentration inequalities 
to observe that
 the contribution from the cd-sequences in $\dset\setminus  \dset_0$ is negligible. 
\medskip

\noindent
{\bf Estimating   $\NrC (\dv) / \NrC (\dv') $.\ }
\smallskip

 This is the topic of \cref{s:adj}.   We use essentially the same recurrences as derived in~\cite{LW} with very little required for the adaptation to the present setting, the main difference being that edges here are coloured.  The recurrences involve two different functions: besides the formula  for the ratio $\NrC (\dv) / \NrC (\dv') $, it also involves the formula for the probability that a random graph with cd-sequence $\dv''$ has   edges  of given colour  in given positions (either one position, or two adjacent positions). This is needed for cd-sequences $\dv''$ that are close to $\dv$ but are not in $\dset$.  In order to refer to such sequences, we must work in a slightly expanded version of $\dset_0$, which we call $\dset_k$. All cd-sequences in $\dset_k$   can be obtained  from  those in $\dset_0$   by reducing $O(k)$ of the colour degrees, and the resulting cd-sequences are all realisable. 
 This need for the extended sets $\dset_k$ arises since our recurrences are obtained by analysing the deletion of edges in graphs. 
Iterating the recurrences given an initial guess for the  two formulae produces two more accurate formulae. This works because the recurrences correspond to the ones used for uncoloured graphs in~\cite{LW}, which were shown there to be essentially equivalent to a contractive mapping of the two formulae. 
\medskip

\noindent
{\bf Estimating  $ \sum_{\dv\in \dset_0} \NrC (\dv) / \NrC ({\bf 1}) $.\ }
\smallskip

 As described above, we write $\NrC (\dv) / \NrC ({\bf 1}) $ as the telescoping product of a set of ratios $\NrC (\dv') / \NrC (\dv'') $ for a set of values of $\dv',\dv''$ that form a ``path" of cd-sequences, joining $\dv$ to $\bf 1$, such that each step along the path changes only a couple of coordinates, by $\pm 1$. There are many choices for such a path, and in \cref{s:mainproof} we define a canonical one, denoted by $\ct(\dv)$.
 The resulting estimate for  $\NrC (\dv) / \NrC ({\bf 1})$  can be written as
$$
\frac{\Prob(\dsr=\dv)}{\Prob(\dsr={\bf 1})}
H(\dv)
$$
where   $\Dv\inprob \M(n,\rho)$ for a (quite simple) probability space $\M(n,\rho)$. Unfortunately, the definition of the function $H(\dv)$ is quite complex, since it is a product involving rather complicated functions of $\dv'$, where $\dv'$   runs over cd-sequences in $\ct(\dv)$. The problem then becomes estimation of  
$$
\sum_{\dv\in \dset_0}  \Prob(\dsr=\dv)  
H(\dv),
$$
or equivalently, the expected value of  $H(\dsr)\Ind_{\{\dsr\in\dset_0\}}$ for $\Dv\inprob \M(n,\rho)$.
\medskip

\noindent
{\bf Estimating  $\E [ H(\dsr)\Ind_{\{\dsr\in\dset_0\}}]$.}
\smallskip

This is the central topic of \cref{s:mainproof}. Unfortunately, $H$ can have large variation on $\dset_0$. The strategy is to define a set $\dsetminus_0\subseteq \dset_0$ that has probability very close to 1 in $ \M(n,\rho)$, and  show   using typical sharp concentration arguments that we may instead estimate  $\E [ H(\dsr)\mid \dsr\in\dsetminus_0]$. The point of this is that $H$ is much better behaved on $\dsetminus_0$, or at least we find it easier to prove that it is. For the detailed argument, we work with $L:=\log H$. We show that $L$ is sharply concentrated on $\dsetminus_0$, so much so that we may approximate $\E [ H(\dsr)\mid \dsr\in\dsetminus_0] =  \E [  e^{L(\dsr)} \mid \dsr\in\dsetminus_0]$  by $e^{\E [ L(\dsr)\mid \dsr\in\dsetminus_0]}$. The two remaining tasks are to show this concentration, and to compute the expectation of $L$ on $\dsetminus_0$. For the concentration, the   highly variable nature of $L$  on $\dset\setminus \dsetminus_0$ causes a problem, and for computing the expectation, it is much easier to compute on $\dset$ as a whole. To overcome both of these problems, we work with a new function $\Ltilde$ in place of $L$, which agrees with $L$ on $\dsetminus_0$ but has reduced variation   outside that set. Roughly speaking, this is achieved by capping the degrees in the formula for $L$ at a convenient value. Then we show sharp concentration of $\Ltilde$ on $\dset$,  and find an accurate estimate of  its expected value in \cref{s:proof4.5}. This estimate is  transferred with negligible error in \cref{s:last}  to estimate the expected value of $L$ on  $\dsetminus_0$, as required.

 To show the sharp concentration and expected value of $\Ltilde$ as described above, we define a simpler model of the probability space $\M(n,\rho)$ using random injections (see Section~\ref{s:permmodel}). This can be written as a product space of random variables, which makes the required arguments considerably easier.
  
\subsection{Sets of typical cd-sequences}

Here we define some of the sets of  cd-sequences mentioned in the sketch of proof above, and show that they are indeed typical for graphs in $\Lat{n,\rho}$. 

For $a\in A$ and $q\in Q$, define
\begin{align}\label{eq:ColourTails}
T_{a,q}(\dv)  = \sum_{i=q}^{\rho} (\dg a i -1), 
\end{align}
which may be interpreted as   a tail of the colour-degree discrepancy  at vertex $a$.   
\begin{defn}\lab{defD0}
Let $\dsetplus_0$ denote the subset of $\dset$ containing each   degree sequence $(\dg x q)_{x\in V, q\in Q}$ such that  for all $a\in A$ and $q\in Q$
\begin{align*}
 \left|\dg a * -\rho \right|\leq 10 \sqrt{\rho \log n},\quad \dg a q \leq  3\log n. 
\end{align*}
Also, let $\dsetminus_0$ be the set of all $\dv\in\dset$ such that
\[
\dg a q\le 3\log n
\quad\text{for every }a\in A,\ q\in Q,
\]
and
\[
|T_{a,q}(\dv)|\le 6\sqrt{\rho\log n}
\quad\text{for every }a\in A,\ q\in Q.
\]
 With $n$ and $\rho$ given, we call a matrix {\em conservative} if it is a member of $\dsetminus_0$. 
\end{defn}
We note that
$\dsetminus_0 \se \dsetplus_0$ 
follows from the condition on $T_{a,1}$.

We use the following Chernoff-type bound several times. (See,  for example 
\cite[Theorems~2.10 and 2.1]{JLR}.) If $X$ is distributed as a binomial or hypergeometric random variable with expected value $\mu$, then   
\bel{chernoff}
\pr(|X-\mu|> t)\le 2e^{-t^2/2(\mu+t/3)}
\ee
for all $t\ge 0$.

\begin{lemma}\lab{l:D0conc:graphs}
If $\rho\ge \log n$, then
\[
\Prob_{\Lat{n,\rho}}\big(\ds(G)\in \dsetminus_0\big)
= 1 - O(n^{-4}).
\]
\end{lemma}

\begin{proof}
Let $ G\in \Lat{n,\rho}$ be generated as in
\cref{l:graphmodel}. Recall that the choices associated with distinct
vertices $v\in V $ are independent.
We first bound the individual colour degrees.
For every $a\in A$ and $q\in Q$, we have that 
$\dg a q(G)$ has the binomial distribution $\Bin(n,1/n)$.
Therefore, for $r= \lfloor 3\log n\rfloor$, 
\begin{align*}
\Prob\bigl(\dg a q(G)>3\log n\bigr)
&\leq {n\choose r}n^{-r}
\leq \frac{1}{r!} 
=o(n^{-6}).
\end{align*}

 We next bound the tails of the colour-degree discrepancies $T_{a,q}$. Fix $a\in A$ and $q\in Q$, and
write
$ m_q=\rho-q+1$
and
\[
X_{a,q}(G)=\sum_{i=q}^{\rho}\dg a i (G).
\]
For each $v\in V$, the probability that $a$ is adjacent to $v$ by an edge of colour $q$ or larger is exactly $m_q/n$. These events are independent for distinct $v\in V$. Consequently,
$X_{a,q}(G)$ has distribution $\Bin\left(n, m_q/n \right)$, and thus $\E X_{a,q}(G)=m_q.$
By definition we have that $T_{a,q}(\ds(G))
=X_{a,q}(G)-m_q.$ 
Therefore, by applying the Chernoff bound~\eqn{chernoff} with $t=6\sqrt{\rho\log n}$, we obtain  
\begin{align*}
\Prob\left(
  \left|T_{a,q}(\ds(G))\right|>
  6\sqrt{\rho\log n}
\right)
&\leq
2\exp\left(
-\frac{t^2}{2(m_q+t/3)}
\right) 
% \leq 2\exp\left(
%-\frac{6 \log n}{6\rho}
%\right)\\
\le 2n^{-6}, 
\end{align*}
where we use that $m_q+\frac{t}{3} \le 3\rho$ since $m_q\leq\rho$ and $\rho>\log n$. 
Taking the union bound over the $\rho n$ choices of $a$ and $q$, the lemma follows. 
\end{proof}

% \nbc{Actually, the binomial probability of degree $\ge k$ is at most $1/k!$ (search for $/k!$ later in the paper) and hence we can put an upper bound on $d_{a,q}$ of something like $3 \log n / \log \log n$. This would mean that the sharp concentration result in Section~\ref{s:mainproof} would work for $\rho=o(\nfk{n / (\log \log n \log^2 n)}$. We could point this out, but if Section~\ref{s:adj} can't be improved above $o(n/\log^2 n)$, there is no point giving details.}

As a consequence of \cref{lem:count:D1,l:D0conc:graphs}, 
\begin{align}\label{rel_latin:ratios}
\NrC({\bf 1})=\frac{\ff n \rho^n}{\sum_{\ds\in\dsetminus_0} \NrC(\ds)/\NrC({\bf 1})} \big(1+ O(n^{-4})\big).
\end{align}
Thus, it is sufficient to derive the ratios $\NrC(\ds)/\NrC({\bf 1})$ for $\ds \in\dsetminus_0$. 
We will derive local ratio estimates on the larger set $\dsetplus_0$, since such ratios are required for deriving the finer estimates for ratios on $\dsetminus_0$.

%%%%%%%%%%%%%
\section{Determining ratios for adjacent degree sequences}\lab{s:adj}

With the ultimate aim of deriving the first order asymptotics of $\NrC(\ds)/\NrC({\bf 1})$, in this section we focus on the ratio between two ``adjacent"  cd-sequences. To be more precise, we introduce the following notation. 
For $x\in A\cup V$ and $q\in Q$, let $\ud xq$ be the cd-sequence  with a $1$ in coordinate $(x,q)$ and zeros elsewhere. For $x,y\in A\cup V$, write
\[
\ud{xy}q=\ud xq+\ud yq.
\]
%Whenever a cd-sequence is specified only on $A\times Q$, we identify it with
%the full array on $(A\cup V)\times Q$ obtained by adjoining
%$d_{v,q}=1$ for every $(v,q)\in V\times Q$. \nlc{Do we want to say that here? It could be confusing, as the reader might keep wondering at a particular point in the argument whether the degrees in $V$ have been specified, or not. In particular I think we don't need it until section 6, at which point it will be simpler because we can say that henceforth we only deal with things with all degrees in $V$ equal to 1, so we drop them from the cd-sequence. (Or define it at that point to be a short cd-sequence say, ie scd-sequence. Or call the present one a long one but I'm not keen on that.}
For $a,b\in A$ and $q\in Q$, consider any cd-sequence   
$\ds$ for which $\NrC(\ds-\ud bq)\ne0$, and define
\begin{align}
\Ra{ab}q(\ds)
  =\frac{\NrC(\ds-\ud aq)}{\NrC(\ds-\ud bq)}.
\lab{def:ratios}
\end{align}
In particular, $\Ra{aa}q(\ds)=1$. 
Note that $\ds$ has the wrong parity to be realisable;  it is defined in this way  for symmetry reasons.

We next  define inductively  a family $\{\beta_{a,q}^{(i)}(\ds):i\geq 0,a\in A,q\in Q\}$ of parameters that occur in the ratio estimate. For a
cd-sequence $\dv$, $a\in A$, and $q\in Q$, let
\begin{align}\lab{betadef}
\beta_{a,q}^{(0)}(\ds) =\dg a q,\qquad \beta_{a,q}^{(i)} (\ds)= \sum_{r\in Q} \sum_{c\in A} \beta_{a,r}^{(i-1)}(\ds) \dg c r \dg c q,\quad i\geq 1.
\end{align}
Note that these parameters depend only on the entries indexed by $A\times Q$.
An equivalent   definition,  derived by iterating~\eqn{betadef}  and used repeatedly in \cref{s:mainproof}, is 
\begin{align}
\beta_{a,q}^{(i)}(\dv)
=\sum_{(r_1,\ldots,r_i)\in Q^i}
 \sum_{(c_1,\ldots,c_i)\in A^i}
 d_{a,r_1}d_{c_i,q}
 \prod_{h=1}^{i}d_{c_h,r_h}
 \prod_{h=1}^{i-1}d_{c_h,r_{h+1}},
\qquad i\ge1.
\lab{altbeta}
\end{align}
The following bound will be used in this section as well as the next one.
\begin{obs}\lab{r:beta}
Let $\dv$ be a cd-sequence such that, for some
 $\Delta$ and $K$, we have
$d_{a,q}\le\Delta$, $ d_a\le K\rho$, and $\sum_{c\in A}d_{c,q}\le n$
for every $a\in A$ and $q\in Q$. Then  for every  $q\in Q$, 
\[
\sum_{r\in Q}\sum_{c\in A}d_{c,r}d_{c,q}
 =\sum_{c\in A}d_cd_{c,q}\le K\rho n, 
\]
and hence, inductively from \eqref{betadef},
\bel{betabound}
    \max_{a,q}\,\beta_{a,q}^{(i)}(\dv)\le \Delta (K\rho n)^{i} \text{ for all } i\ge 0.
\ee
In particular, with $K\rho=n$, we have $\beta_{a,q}^{(i)}(\dv)\le n^{2i+1} \text{ for all } \dv\in\dset$ and all relevant $i$, $a$ and $q$.
\end{obs}

  Recall from \cref{sec:notation} that  
 $$\istar=\lceil\log n\rceil.$$ 
 The main result of this section is the following asymptotic estimate.
 
\begin{lemma}\lab{lem:ratios}
Let $a,b\in A$ be distinct and let $t\in Q$.  Suppose that $\ds$ is a
cd-sequence such that
$\ds-\ud at,\ds-\ud bt\in\dsetplus_0$. Then
\begin{align*}
\Ra{ab}t(\ds)
=
\frac{d_{a,t}(1-(d_b-1)/n)}
     {d_{b,t}(1-(d_a-1)/n)}
\left(
1+
\sum_{i=0}^{\istar}
\frac{\beta_{b,t}^{(i)}(\ds)-\beta_{a,t}^{(i)}(\ds)}
     {n^{2i+1}} 
\right) \left(1+ O\Big(\frac{\log^2n}{n^2}\Big)\right).
\end{align*}
\end{lemma}

\subsection{Exact degree-switching identities}

The proof of \cref{lem:ratios} is based on a precise study of the edge probabilities of random edge-coloured graphs with a given  cd-sequence. 

Let $\Gcal(\dv)$ be the uniform probability space of all simple
edge-coloured bipartite graphs with bipartition $(A,V)$ and cd-sequence
$\dv$, where $\dv$ is realisable with respect to $(A,V)$. For $G\in\Gcal(\dv)$, let  $\varphi_G: E(G)\to Q$ be its edge colouring, and 
  for $a,b\in A$, $v\in V$  and $t,s\in Q$, define 
\begin{align}
\P {av} t (\ds)& =\Prob\left( av\in E(G), \varphi_G(av)=t\right);\lab{def_edge}\\
\P {avb} {ts}(\ds)& =\Prob\left(av\in E(G), bv\in E(G), \varphi_G (av)=t, \varphi_G (bv)=s\right);\label{def_path}\\
\P {av} * (\ds) &=\sum_{t\in Q} \P {av} t (\ds),\quad \P {avb} {t*} (\ds) =\sum_{s\in Q} \P {avb} {ts} (\ds).
\end{align}
For $a,b\in A$, define
\begin{align}
\B{ab}t(\dv)
  =\frac1{d_{a,t}}\sum_{w\in V}\P{awb}{t*}(\dv)
\lab{def_bad}
\end{align}
when $a\ne b$ and $d_{a,t}>0$, and set $\B{ab}t(\dv)=0$ otherwise.

For convenience, all the quantities in \eqref{def_edge}--\eqref{def_bad}
are set equal to zero when $\dv$ is not realisable.

\smallskip
\noindent
{\bf Notation.\,} For prescribed edge conditions $\mathcal C$, we write
$\NrC(\dv\mid\mathcal C)$ for the number of graphs $G$ in
$\mathcal G(\dv)$ satisfying $\mathcal C$. Edge conditions that we use repeatedly are $(av)_t$ to denote $av\in E(G)$ with colour $t$,  $(av)^+$ to mean that $av\in E(G)$, 
and $(av)^-$ to mean that $av\notin E(G)$. 

\smallskip

The following  lemma is adapted from  Proposition~3.1(b) in~\cite{LW}. 
\begin{lemma}\lab{lem:ratio:bad}
Let $a,b\in A$ and let $t\in Q$. Suppose that
$\ds-\ud bt$ is a realisable  cd-sequence and
$\B{ba}t(\ds-\ud at)\ne1$. Then
\begin{align*}
\Ra{ab}t(\ds)
=\frac{d_{a,t}}{d_{b,t}}
 \frac{1-\B{ab}t(\ds-\ud bt)}
      {1-\B{ba}t(\ds-\ud at)}.
\end{align*}
\end{lemma}
\begin{proof}
Recall that $\Ra {ab} t (\ds)= \NrC(\ds-\ud a t)/\NrC(\ds-\ud b t)$.  Note that  $\dg b t>0$ because $\ds-\ud b t$ is realisable. Thus, 
 the assumptions imply that  $\Ra {ab} t (\ds)$ is well defined. Moreover, if $a=b$ the claim is true since each function $B$ equals 1 by definition. 
 %Otherwise, we see that both functions $B$ are  also well defined.
For $a\neq b$, count pairs $(G,w)$ with $G\in\mathcal G(\ds-\ud at)$, $(bw)_t$
present, and $aw$ absent. Moving $(bw)_t$ to $(aw)_t$ is a bijection to
the analogous pairs with $G'\in\mathcal G(\ds-\ud bt)$, $(aw)_t$
present, and $bw$ absent.
Consequently,
\bel{degswitch}
\NrC(  \ds -\ud a t |(bw)_t   (aw)^-) =\NrC( \ds -\ud b t | (aw)_t   (bw)^- )
\ee
 for all $w\in V$. 
Moreover, note that $\sum_{w\in V} \NrC(\ds -\ud a t  | (bw)_t)=\dg b t \NrC(\ds -\ud a t)$. 
Thus 
 \begin{align*}
\dg b t \NrC(\ds-\ud a t) &= \sum_{w\in V}\NrC(\ds-\ud a t | (bw)_t)\\
&=\sum_{w\in V}\NrC(\ds-\ud a t | (bw)_t(aw)^-)+\NrC(\ds-\ud a t | (bw)_t(aw)^+).
\end{align*}
Writing the same expression with $a$ and $b$ interchanged, and noting that by~\eqn{degswitch} the first terms in the two results are equal, gives
\begin{align*}
&\dg b t \NrC(\ds-\ud a t) - \sum_{w\in V} \NrC(\ds-\ud a t | (bw)_t(aw)^+)\\
&\quad = \dg a t \NrC(\ds-\ud b t) - \sum_{w\in V} \NrC(\ds-\ud b t | (aw)_t(bw)^+).
\end{align*}
 Noting that $\NrC(\ds-\ud a t | (bw)_t(aw)^+)= \NrC(\ds-\ud a t) \P {bwa} {t*} (\ds-\ud a t)$ (which holds even if $\dv-\ud a t$ is not realisable by the convention that then $P_{bwa,t*}=0$), and recalling the definition~\eqn{def_bad} of $B_{ab,t}$, we obtain the lemma. 
\end{proof}

It remains to evaluate $\B {ab} t(\ds)$, which is done based on the relations in the next lemma. 
For $t\in Q$, write
$$A_t^+(\dv)=\{b\in A:d_{b,t}>0\}.$$
The next exact relations are adapted from parts (a) and (c) of~\cite[Proposition~3.1]{LW}.
\begin{lemma}\lab{lem:rel:P}
Let $\dv$ be a realisable cd-sequence, and let $a\in A$, $v\in V$, and $t\in Q$ satisfy
$\P{av}t(\dv)>0$. Then the expressions in \eqref{def_edge}--\eqref{def_bad} satisfy the following.
\begin{enumerate}[label=(\alph*)]
\item\label{rel_edge}
If
$\B{ab}t(\dv-\ud{bv}t)\ne1$ for every $b\in A_t^+(\dv)$, then
\begin{align*}
\P{av}t(\dv)
=d_{a,t}d_{v,t}
\left(
\sum_{b\in A_t^+(\dv)}d_{b,t}
\frac{1-\B{ba}t(\dv-\ud{av}t)}
     {1-\B{ab}t(\dv-\ud{bv}t)}
\frac{1-\P{bv}*(\dv-\ud{bv}t)}
     {1-\P{av}*(\dv-\ud{av}t)}
\right)^{-1}.
\end{align*}

\item\label{rel_path}
For every $b\in A\setminus\{a\}$ and $s\in Q$,
\begin{align*}
\P{avb}{ts}(\dv)
=\frac{\P{av}t(\dv)}{1-\P{av}*(\dv-\ud{av}t)}
\left(
\P{bv}s(\dv-\ud{av}t)
-\P{bva}{s*}(\dv-\ud{av}t)
\right).
\end{align*}
\end{enumerate}
\end{lemma}
\noindent We note here that for all 
our applications of part (a),  the restriction on $\B{ab} t(\dv-\ud{b } t)$ will be satisfied.
\begin{proof}
Since $\P{av}t(\dv)>0$, we can remove the edge $av$ of colour $t$ from some graph with cd-sequence $\dv$ to produce a graph with cd-sequence $\ds-\ud {av} t$ and no edge $av$. Therefore, the colour degree sequence $\dv-\ud{av}t$ is realisable and
$1-\P{av}*(\dv-\ud{av}t)>0$. 
Also, the bijection induced by this edge removal shows  
\begin{align}
\NrC(\dv)\P{av}t(\dv)
&=\NrC(\ds | (av)_t)=\NrC(\ds - \ud { av} t|  (av)^-)
=\NrC(\dv-\ud{av}t)
  \bigl(1-\P{av}*(\dv-\ud{av}t)\bigr).
\lab{eq:simpleBijection}
\end{align}

Consider \ref{rel_edge}.   Let $a\in A$, $v\in V$ and $t\in Q$.  Note that  the hypothesis $P_{av,t}(\dv)>0$ implies $d_{a,t}>0$ and $d_{v,t}>0$, and the summation index restriction $b\in A_t^+(\dv)$ implies $d_{b,t}>0$. This means that the functions $B$ in~\ref{rel_edge} are well defined. 

From~\eqn{eq:simpleBijection}, noting that $\Ra {ab} t (\ds-\ud {v} t )=\NrC(\ds - \ud { av} t)/\NrC(\ds - \ud { bv} t)$,  we have for $b\in A_t^+(\dv)$
\begin{align*}
\frac{\P{bv}t(\dv)}{\P{av}t(\dv)}
&=\Ra{ba}t(\dv-\ud vt)
  \frac{1-\P{bv}*(\dv-\ud{bv}t)}
       {1-\P{av}*(\dv-\ud{av}t)}.
%&=\frac{d_{b,t}}{d_{a,t}}
%  \frac{1-\B{ba}t(\dv-\ud{av}t)}
%       {1-\B{ab}t(\dv-\ud{bv}t)}
%  \frac{1-\P{bv}*(\dv-\ud{bv}t)}
%       {1-\P{av}*(\dv-\ud{av}t)},
\end{align*}
This also holds for $b\notin  A_t^+(\dv)$, because then $d_{b,t}=0$ and hence $\P{bv}t(\dv)=0=\Ra {ba} t(\ds-\ud {v} t )$.
Since $\sum_b \P {bv} t (\ds) =\dg v t$, summing the above equation  over  $b\in V$  gives \begin{align*}
\frac {\dg v t }{\P {av} t (\ds)}=\sum_{ b\in V} \Ra {ba} t (\ds-\ud {v} t )\frac{1-\P {bv} * (\ds-\ud {bv} t)}{1-\P {av} * (\ds-\ud {av} t)}.
\end{align*}
Thus \ref{rel_edge} holds by Lemma \ref{lem:ratio:bad}.

For \ref{rel_path},  let $a,b\in A,$ $v\in V$ and $t,s\in Q$  be fixed. If no graph with cd-sequence $\ds$ has both edges   $(av)_t$ and  $(bv)_s$, then  it is easily checked that both sides of the required equation are 0. So   
consider deleting the edge $(av)_t$  from graphs with both of these edges,  to obtain
\begin{align*}
\NrC(\ds | (av)_t (bv)_s)&=\NrC(\ds -\ud {av} t | (bv)_s (av)^-  )\\
&=\NrC(\ds-\ud {av}t | (bv)_s)-\NrC(\ds -\ud {av}t | (bv)_s (av)^+).
\end{align*}
Dividing this equation by $\NrC(\ds)$ yields 
\begin{align*}
\P {avb}{ts} (\ds)= \frac{\NrC(\ds-\ud {av} t)}{\NrC(\ds)} \left(\P {bv} s(\ds-\ud {av} t) - \P {bva} {s*} (\ds-\ud {av} t)\right).
\end{align*}

Since $\NrC(\ds |(av)_t)=\NrC(\ds-\ud {av} t| (av)^-) = \NrC(\ds -\ud {av} t) -\NrC(\ds -\ud {av} t|(av)^+)$, we have
\begin{align*}
\frac{\NrC(\ds-\ud {av} t)}{\NrC(\ds)}=\frac{\NrC(\ds-\ud {av} t)}{\NrC(\ds-\ud{av} t|(av)^-)} \cdot \frac{\NrC(\ds| (av)_t)}{\NrC(\ds)}=\frac{\P {av} t (\ds)}{1-\P {av} * (\ds-\ud {av} t)}  
\end{align*}
and the assertion follows.
\end{proof}
As we will see later in this section, the relations in Lemma~\ref{lem:rel:P} can be used recursively to determine $\B {ab} t(\ds)$ up to the error we need for Lemma \ref{lem:ratios}. 
However, note that   $\ds \in \dsetplus_0\se \dset$ (see \cref{def_ds}) requires $d_{v,t}=1$, whilst $\ds-\ud  {av} t$ has this  colour degree reduced by 1 and is thus not in $\dset$.
Such cd-sequences arise in situations where an edge $av$ is deleted from a graph with cd-sequence $\dv$. To discuss such sequences, we define the following neighbourhoods of the ``typical" set $\dset_0$: for $k\ge1$, 
\begin{align*}
\dset_k=\dset_{k-1}\cup
\bigl\{
\dv-\ud{av}t:
\dv\in\dset_{k-1},\ a\in A,\ v\in V,\ t\in Q,
\ d_{a,t}\ge1,\ d_{v,t}=1
\bigr\}.
\end{align*}
Thus a cd-sequence in $\dset_k$ is obtained whenever at most $k$ edges are deleted from some  graph with cd-sequence $\dv \in\dset_0$. Note that $d_{v,t}\in\{0,1\}$ for any $\dv\in\dset_k$, $v\in V$ and $ t\in Q.$

For any cd-sequence $\dv$, set
\begin{align}
N_t(\dv)=\sum_{v\in V}d_{v,t}, 
\lab{eq:def-Nt}
\end{align}
which is  the number of edges of colour $t$ in a graph with cd-sequence $\dv$, if one exists. 
For $\dv\in\dset_k$, the degree sums on the two sides obviously agree,  so
$N_t(\dv)=\sum_{a\in A}d_{a,t}$.
 For future reference we note here that for $\dv\in\dset_k$ and all $s,t\in Q$, 
\begin{align}
 N_t(\dv)-k
\le\sum_{v\in V}d_{v,t}d_{v,s}&\le N_t(\dv).
\lab{eq:colour-intersection}
\end{align}

We next verify that every cd-sequence we will need in the recursive use of \cref{lem:rel:P}  is realisable. For this purpose we restrict attention to $k\le \kstar$ where we recall from \cref{sec:notation} that 
$$
\kstar = \lceil\log n \rceil.
$$
\begin{lemma}\lab{l:realisable}
For $\log n\ll\rho\ll n/\log n$, every cd-sequence in $\dset_{\kstar}$ is realisable for all sufficiently large
$n$.
\end{lemma}
\begin{proof}
Fix $\dv\in\dset_k$ for $k\le\kstar$. Let $L=3\log n$ and $\Delta=2\rho$. For large $n$,
$d_{a,t}\le L$ and $d_a\le\Delta$ for every $a,t$, by \cref{defD0} and since
edge deletions only decrease degrees.  
Moreover, at most $k$ deletions give $N_t(\dv)\ge n-k$, and hence for $n$ large enough 
\begin{align}
N_t(\dv)-\Delta\ge n-k-2\rho > \Delta L.
\lab{eq:Hall-room}
\end{align}

We construct a graph with cd-sequence $\dv$ colour by colour. 
For $t\in Q=[\rho]$, suppose that edges of colour less than $t$ have already been
placed to achieve those required colour degrees. Let us call this graph $G_t$. Let $S_t=\{v\in V:d_{v,t}=1\}$, so $|S_t|=N_t(\dv)$. Replace 
each $a\in A$ by $d_{a,t}$ clones and create an auxiliary graph $H$ in which each clone of $a$ is joined to those
vertices $v\in S_t$ for which $av \notin E(G_t)$.
There are $N_t(\dv)$ clones in total, and each clone has at least
$N_t(\dv)-\Delta$ neighbours.

We verify Hall's condition for the existence of a matching in $H$ saturating the set of all clones. Let $X$ be a non-empty subset of these clones. If
$|X|\le N_t(\dv)-\Delta$, then the neighbourhood of any clone in $X$ has
size at least $|X|$, and hence $|N(X)|\ge|X|$. Otherwise, $|X|> N_t(\dv)-\Delta>  \rho L$ by~\eqref{eq:Hall-room}. Let  $v\in S_t$. There are at most $t-1<\rho$ vertices adjacent to $v$ in $G_t$, and each has at most $L$ clones, so some clone $X$ is adjacent in $H$ to $v$. Thus $|N(X)|=|S_t|=N_t(\dv)\ge|X|$ (again). Hall's theorem gives a matching in $H$  of all the clones
into $S_t$, which corresponds to a set of colour $t$ edges we can add to $G_t$ to achieve  the prescribed degrees. Iterating over $t\in Q$
produces a graph with cd-sequence $\dv$.
\end{proof}

The asymptotic behaviour of $\Ra {ab} t (\ds)$  is derived in three steps:
\begin{itemize}
\item First we find approximations  $\Pg {av} t $, $\Pg {avb} {t*}$ and $  \Bg {ab} t $ to $P_ {av,t}$, $\P_{avb,t*}$ and $B_{ab,t}$ respectively that, up to some sufficiently small error, satisfy the analogues of \cref{lem:rel:P}  and~\eqref{def_bad}. 
\item  
 We prove that \cref{lem:rel:P} and 
\eqref{def_bad} already determine $\P {av} t(\ds),\P {avb} {t*} (\ds)$, and $\B {ab} t (\ds)$ up to a sufficiently high accuracy, yielding  
\begin{align*}
\B {ab} t (\ds) =\Bg {ab} t (\ds)+\bo\left(\frac{\log^2 n}{n^2}\right).
\end{align*}
\item We apply Lemma~\ref{lem:ratio:bad} to estimate $\Ra {ab} t (\ds)$. 
\end{itemize}

\subsection{An educated guess}\lab{s:guess}  
After iterating the relations in \cref{lem:rel:P} several times  it is possible (though perhaps requiring  a human  much patience) to notice a pattern emerging in the formulae for $\P {av} t (\ds)$, $\P{avb}{t*}(\ds)$ and $\B {ab} t (\ds)$. We start this subsection by giving `guessed' approximations to these quantities.

As  preparation we define for $a,b\in A$, $q,r\in Q$, $i\ge0$, and a cd-sequence $\dv$,
\begin{align}
\alpha_{a,b}^{(i)}(\dv)
&=\sum_{t\in Q}\beta_{a,t}^{(i)}(\dv)d_{b,t},
&
\gamma_{q,r}^{(i)}(\dv)
&=\sum_{c\in A}d_{c,q}\beta_{c,r}^{(i)}(\dv),
\lab{alphagammadef}
\end{align}
where $\beta_{a,t}^{(i)}$ is as in \eqref{betadef}. 
 The alternative definition~\eqn{altbeta} reveals that the quantities above can be used to express $\beta^{(i+1)}$. 
 We note here that the $\alpha$ quantities exhibit a symmetry in $a$ and $b$, which is easy to deduce by reversing the order of factors in~\eqref{altbeta}: 
\begin{align}\lab{eq:alpha-sym}
     \alpha_{a,b}^{(i)}(\dv) = \alpha_{b,a}^{(i)}(\dv) \text{ for all } a,b\in A,\ i\ge 0. 
\end{align}
Moreover, for $v\in V$, let 
\[
F(v,\dv)=\{r\in Q:d_{v,r}=0\}
\]
and call a colour $r\in F(v,\dv)$ {\em forbidden at $v$ in $\dv$}. Also recall that $\istar=\lceil \log n \rceil$. 

For a  cd-sequence  $\dv$ with non-negative entries for which $N_t(\dv)>0$ for all $t\in Q$, define 
\begin{equation}
\begin{aligned}
\Pg{av}t(\dv)
&=\frac{d_{a,t}d_{v,t}}{N_t(\dv)}
\left(
1+\sum_{r\in F(v,\dv)}\sum_{i=0}^{\istar}
\left(
\frac{\beta_{a,r}^{(i)}(\dv)}{n^{2i+1}}
-\frac{\gamma_{t,r}^{(i)}(\dv)}{n^{2i+2}}
\right)
\right), \\
\Pg{av}*(\dv)
&=\sum_{t\in Q}\Pg{av}t(\dv), \\
\Pg {avb} {t*}(\ds)&=\Pg {av} t (\ds) \left(\Pg {bv} * (\ds-\ud {av}t)+\left(1-\frac{\dg b *}{n}\right)\sum_{i = 0}^{\istar}\sum_{s\in Q}\frac{\dg a s \dg v s\beta_{b,s}^{(i)}(\ds)}{n^{2i+2}}\right),  \\
\Pg{avb}{**}(\dv)
&=\sum_{t\in Q}\Pg{avb}{t*}(\dv),  \\ 
\Bg{ab}t(\dv)
&=\frac{d_b}{n}
+\left(1-\frac{d_b}{n}\right)
\sum_{i=0}^{\istar}
\left(
\frac{\alpha_{a,b}^{(i)}(\dv)}{n^{2i+2}}
-\frac{\beta_{b,t}^{(i)}(\dv)}{n^{2i+1}}
\right) \text{  if $a\ne b$ and $d_{a,t}>0$,}  \\
\Bg{ab}t(\dv)&=0\mbox{ otherwise}. 
\end{aligned}
\label{guessdefs}
\ee
For an integer sequence $\dv$ with any negative entry, the quantities on the left side in \eqref{guessdefs} are all defined to be 0. In particular, this convention avoids
calls for evaluating a $\beta$ parameter when   $\dv$ has a negative entry.  Notice 
that although in $\Pg {av} *(\ds)$ the ``$*$" denotes a summation, in $\Pg {avb} {t*}(\ds)$ it does not; instead we use a more convenient ``guess'' for the actual $P_{avb,t*}(\ds)$ than summing a guess (which we have no need to define) for $P_{avb,ts}(\ds)$.

We next collect the bounds we will use  to analyse  the accuracy of these guessed approximations. 
\begin{lemma}\lab{l:abg}
There is an absolute constant $C>0$ such that the following statements
hold uniformly in all indices $a,b\in A$, $q,r\in Q$, $i\ge 0$ and $\dv,\dv'\in\mathcal{\dset}_\kstar$.

\begin{enumerate}[label=(\alph*)]
\item\lab{l:abg:a}
\begin{align*}
\beta_{a,q}^{(i)}(\dv)
&=O\bigl(C^i\rho^i n^i\log n\bigr),\  \alpha_{a,b}^{(i)}(\dv)
=O\bigl(C^i\rho^{i+1}n^i\log n\bigr),
\gamma_{q,r}^{(i)}(\dv)
=O\bigl(C^i\rho^i n^{i+1}\log n\bigr).
\end{align*}

\item\lab{l:abg:b}
If $\dv'=\dv\pm\ud xr$ for some $x\in A\cup V$, then
\[
|\beta_{a,q}^{(i)}(\dv)-\beta_{a,q}^{(i)}(\dv')|
=
\begin{cases}
O(1),&i=0,\\
O\bigl(C^i\rho^{i-1}n^i\log n\bigr),&i\ge1.
\end{cases}
\]

\item\lab{l:abg:c}
Under the same assumptions as \ref{l:abg:b},
$
|\alpha_{a,b}^{(i)}(\dv)-\alpha_{a,b}^{(i)}(\dv')|
=O\bigl(C^i\rho^i n^i\log n\bigr).
$

\item\lab{l:abg:d}
Under the same assumptions \ref{l:abg:b},
$$ |\gamma_{q,r}^{(i)}(\dv)-\gamma_{q,r}^{(i)}(\dv')|
=
\begin{cases}
O(\log n),&i=0,\\
O\bigl(C^i\rho^{i-1}n^{i+1}\log n\bigr),&i\ge1.
\end{cases}
$$
\end{enumerate}
\end{lemma}
\begin{proof}
For part~\ref{l:abg:a}, the bound on $\beta$ follows from
\cref{r:beta} with $\Delta = 3\log n$, $L = 2\rho$ and $M= n$, by definition of $\mathcal{\dset}_\kstar$. 
The bounds on $\alpha$ and $\gamma$ then follow from
\eqref{alphagammadef}, using $d_b=O(\rho)$ and
$\sum_c d_{c,q}=O(n)$.

For parts~\ref{l:abg:b}-\ref{l:abg:d}, first observe that
$\beta$, $\alpha$, and $\gamma$ depend only on the entries indexed by
$A\times Q$. Hence all three differences vanish when $x\in V$, and we
may assume that $x\in A$. 
For part~\ref{l:abg:b}, the case $i=0$ is immediate. For $i\ge1$,
subtract the two recurrences in \eqref{betadef}. The terms containing
a difference of $(i-1)$st-order $\beta$ parameters contribute at most
\[
O(\rho n)
\max_{s\in Q}
|\beta_{a,s}^{(i-1)}(\dv)-\beta_{a,s}^{(i-1)}(\dv')|.
\]
The remaining terms arise from factors involving the changed coordinate
and are bounded using part~\ref{l:abg:a}. For $i=1$ they contribute
$O(n\log n)$, and induction gives the claimed bound.

Parts~\ref{l:abg:c} and~\ref{l:abg:d} now follow by subtracting the
corresponding definitions in \eqref{alphagammadef}. 
\end{proof}

The following immediate consequence of the previous lemma and~\eqn{betadef} will be useful, e.g.\ for showing that products of various lower order terms can be ignored. 

\begin{coro}\lab{lem:series:alpha:beta:gamma} Assume that $\rho = o(n)$. 
Uniformly for $\dv\in \dset_\kstar$ and all indices $a,b\in A$, $q,r\in Q$, 
\begin{align*}
\sum_{i=0}^{\istar}
\frac{\beta_{a,q}^{(i)}(\dv)}{n^{2i+1}}
&=\frac{d_{a,q}}n+O\left(\frac{\rho\log n}{n^2}\right),\\
\sum_{i=0}^{\istar}
\frac{\alpha_{a,b}^{(i)}(\dv)}{n^{2i+2}}
&=O\left(\frac{\rho\log n}{n^2}\right),\\
\sum_{i=0}^{\istar}
\frac{\gamma_{q,r}^{(i)}(\dv)}{n^{2i+2}}
&=O\left(\frac{\log n}{n}\right).
\end{align*}
Moreover, if $\dv,\dv'\in\dset_\kstar$  have distance  at most  2  in $L^1$,  
then 
\begin{align}
&
\sum_{i=1}^{\istar}
\frac{|\beta_{a,q}^{(i)}(\dv)-\beta_{a,q}^{(i)}(\dv')|}{n^{2i+1}}
+
\sum_{i=0}^{\istar}
\frac{|\alpha_{a,b}^{(i)}(\dv)-\alpha_{a,b}^{(i)}(\dv')|}{n^{2i+2}}
=O\left(\frac{\log n}{n^2}\right).
\lab{eq:weighted-perturbation}
\end{align}
\end{coro}

We also need rough, uniform estimates for the approximate ``guesses'' that follow from \cref{lem:series:alpha:beta:gamma} and our conditions on $\dset_\kstar$. 
\begin{coro}\lab{lem:asym:guess}
Assume that $\log^2n =o( \rho)$, and let $0\le k\le\kstar $, $\dv\in\dset_k$, $a,b\in A$ with $a\ne b$, $v\in V$, and
$t\in Q$. Then
\begin{align*}
\Pg{av}t(\dv)
&=\frac{d_{a,t}d_{v,t}}{N_t(\dv)}
  \left(1+O\left(\frac{|F(v,\dv)|\log n}{n}\right)\right)=\frac{d_{a,t}d_{v,t}}n
  \left(1+O\left(\frac{k\log n}{n}\right)\right),\\
\Pg{av}*(\dv)
&=\frac{d_a}{n}
  \left(1+O\left(k\log n/\rho\right)\right)
  =\Theta(\rho/n).
\end{align*}
If $k\le\kstar$ and $a\ne b$, then
$\Pg{avb}{t*}(\dv)=0$ when $d_{a,t}d_{v,t}=0$, whilst otherwise
\begin{align*}
\Pg{avb}{t*}(\dv)
=\frac{d_{a,t}d_{v,t}d_b}{n^2}(1+o(1))
=\Theta(d_{a,t}\rho/n^2).
\end{align*}
Moreover, $\Bg{ab}t(\dv)=0$ when $d_{a,t}=0$, whilst for $d_{a,t}>0$,
\begin{align*}
\Bg{ab}t(\dv)
={d_b}/{n}+O(\log n/n)
=\Theta(\rho/n).
\end{align*}
\end{coro}
\begin{proof}
We estimate the first two quantities for all $k\le \kstar+1$, an extension useful in estimating $\Pg{avb}{t*}(\dv)$. The first estimate  of $\Pg {av} t (\ds)$  follows  from the definition, \cref{lem:series:alpha:beta:gamma} and the fact that $\dg c q \le 3\log n$ for $\ds\in\dset_{\kstar}$, while the simpler one follows  from 
$N_t(\dv)=n-O(k)$ and $|F(v,\dv)|\le k$ for $\dv\in\dset_k$. 

To estimate the other three quantities, we repeatedly use  
\begin{align}
|d_a-\rho|
\le 10\sqrt{\rho\log n}+k=o(\rho),
\lab{eq:row-degree-asymptotic}
\end{align}
uniformly for $a\in A$ and $\dv\in\dset_k$. Indeed, the corresponding
bound without the term $k$ holds in $\dsetplus_0$, and passing to
$\dset_k$ affects $d_a$ by at most  
$k\le\kstar+1=O(\log n)=o(\rho)$, and $\log n =o(\rho)$. 
Summing the preceding estimate for $\Pg{av}t(\dv)$ over $t$ gives
\begin{align*}
\Pg{av}*(\dv)
&=\left(
\frac{d_a}{n}
-\sum_{t\in F(v,\dv)}\frac{d_{a,t}}n
\right)
\left(1+O(k\log n/n)\right), 
\end{align*}
which, together with $|F(v,\dv)|\le k$, $d_{a,t}\le3\log n$, $d_a = \Theta(\rho)$, and $ \log^2n=o(\rho)$ yields the required  estimate  for $\Pg{av}*(\dv)$.  

We now restrict to $k\le \kstar$. If $d_{a,t}d_{v,t}=0$, then $\Pg{avb}{t*}(\dv)=0$ by definition.
Otherwise $\dv-\ud{av}t$ is nonnegative and lies in  $\dv\in\dset_{\kstar+1}$, so  the preceding  result applies to estimate 
$\Pg{bv}*(\dv-\ud{av}t)$. 
Moreover, since $d_{v,s}\le1$, the definition of~$\alpha$ in \eqref{alphagammadef} and
\cref{lem:series:alpha:beta:gamma} give
\begin{align*}
\sum_{i=0}^{\istar}\sum_{s\in Q}
\frac{d_{a,s}d_{v,s}\beta_{b,s}^{(i)}(\dv)}{n^{2i+2}}
&\le
\sum_{i=0}^{\istar}
\frac{\alpha_{b,a}^{(i)}(\dv)}{n^{2i+2}}
=O\left(\frac{\rho\log n}{n^2}\right).
\end{align*}
This is $o(d_b/n)$ since $d_b=\Theta(\rho)$. The estimate for $\Pg{avb}{t*}$ follows from the definition, applying the first two estimates of $\Pg {av} t (\ds)$ and $\Pg {bv} * (\ds-\ud {av}t)$. The
estimate for $\Bg{ab}t$ is immediate from its definition, $d_b = \Theta(\rho)$, and \cref{lem:series:alpha:beta:gamma}.
\end{proof}

We now come to an examination how close  the ``guessed'' formulae are to  satisfying the exact relations from \cref{lem:rel:P}. 
\begin{prop}\lab{lem:rel:guess}
Let $0\le k<\kstar$ and $\dv\in\dset_k$.
\begin{enumerate}[label=(\alph*)]
\item\label{rel_Pg_edge}
For every $a\in A$, $v\in V$, and $t\in Q$,
\begin{align*}
\Pg{av}t(\dv)
&=d_{a,t}d_{v,t}
\left(
\sum_{b\in A_t^+(\dv)}d_{b,t}
\frac{1-\Bg{ba}t(\dv-\ud{av}t)}
     {1-\Bg{ab}t(\dv-\ud{bv}t)}
\frac{1-\Pg{bv}*(\dv-\ud{bv}t)}
     {1-\Pg{av}*(\dv-\ud{av}t)}
\right)^{-1}\\
&\qquad\times
\left(1+O\left(\frac{(k+1)^2\log^2n}{n^2}\right)\right).
\end{align*}

\item\label{rel_Bg}
For distinct $a,b\in A$ and every $t\in Q$,
\begin{align*}
d_{a,t}\Bg{ab}t(\dv)
=\sum_{v\in V}\Pg{avb}{t*}(\dv)
+O\left(\frac{d_{a,t}(k+1)\log^2 n}{n^2}\right).
\end{align*}

\item\label{rel_Pg_path}
For distinct $a,b\in A$, $v\in V$, and $t\in Q$,
\begin{align*}
\Pg{avb}{t*}(\dv)
&=\frac{\Pg{av}t(\dv)}
        {1-\Pg{av}*(\dv-\ud{av}t)}
\left(
\Pg{bv}*(\dv-\ud{av}t)
-\Pg{bva}{**}(\dv-\ud{av}t)
\right)\\
&\qquad
+O\left(\frac{d_{a,t}(k+1)\log^2n}{n^3}\right).
\end{align*}
\end{enumerate}
\end{prop}
We note that the denominators in these formulae are non-zero for large $n$ in view of Corollary~\ref{lem:asym:guess} and the fact that $d_{b,t}$ cannot be 0 for all $b$---which is needed in (a). 

The proof of this proposition takes up the next subsection.

\subsection{Proof of Proposition~\ref{lem:rel:guess}: good guesses}

We first  re-estimate  $\Pg {av} * (\ds)$ in a form suited to the calculations below. Recall  from the start of Subsection~\ref{s:guess} that $F(v,\ds)=\{q\in Q :\dg v q=0\}$.
\begin{lemma}\lab{lem:PgStar} Assume that $\rho =o(n/\log n)$. Then 
uniformly for $0\le k\le\kstar$,  $\dv\in\dset_k$, $a\in A$, and
$v\in V$,
\begin{align}
\Pg{av}*(\dv)
=\frac{d_a}{n}
-\left(1-\frac{d_a}{n}\right)
\sum_{r\in F(v,\dv)}\sum_{i=0}^{\istar}
\frac{\beta_{a,r}^{(i)}(\dv)}{n^{2i+1}}
+O(\xi_{k,v}),
\lab{lemma_eq}
\end{align}
where
$\xi_{k,v}=\big(k\log n+|F(v,\dv)|^2\log^2n\big)/{n^2}\le (k+1)^2\log^2n/n^2.$
\end{lemma}

\begin{proof}
 Let $0\le k\le\kstar$ and  $\dv\in\dset_k$. 
Recall that $N_t(\dv)=\sum_{w\in V}d_{w,t}$ and   
$$ \Pg {av} *(\ds)=\sum_{t\in Q} \frac{\dg a t\dg v t} {N_t(\ds)} \bigg(1+\sum_{r\in F(v,\ds)}\sum_{i = 0}^{\istar}\Big(\frac{\beta_{a,r}^{(i)}(\ds)}{n^{2i+1}}-\frac{\gamma_{t,r}^{(i)}(\ds)}{n^{2i+2}}\Big) \bigg)
$$
by definition. 
 Let $c_t=n-N_t(\dv)$, which corresponds to the number of deleted edges of colour $t$ in a graph with cd-sequence $\dv$. 
Then $0\le  c_t\le k$ and 
$\sum_t c_t\le k$. 
 We use these, together with $d_{a,t}=O(\log n)$ and  $\sum_{t\in Q} \dg a t \dg v t = \sum_{t\notin F(v,\ds)}\dg a t = \dg a * -\sum_{t\in F(v,\ds)} \dg a t$ to deduce that 
\begin{align}
\sum_{t\in Q}\frac{d_{a,t}d_{v,t}}{N_t(\dv)}
&=\frac{d_a}{n}
-\sum_{t\in F(v,\dv)}\frac{d_{a,t}}n
+\sum_{t\in Q} \frac{\dg a t \dg v t c_t}{n^2}+\bo\left(\frac{1} {n^3} \sum_{t\in Q} \dg a t \dg v t c_t^2\right)\nonumber \\
&= \frac{\dg a *} n -\sum_{t\in F(v,\ds)}\frac{\beta_{a,t}^{(0)}(\ds)}{ n} +O\left(\frac{k\log n}{n^2}\right).
\lab{singleterm}
\end{align}
For the remaining part of the definition of $\Pg{av}*$ we use $
N_t(\dv)= n\left(1+O\left(c_t/n\right)\right)$, and recall that $d_{v,t}=1$ for $t\notin F(v,\dv)$, and is zero otherwise. 
This yields 
\begin{align}
&\sum_{t\in Q}
\frac{d_{a,t}d_{v,t}}{N_t(\dv)}
\sum_{r\in F(v,\dv)}
\sum_{i=0}^{\istar}
\left(
\frac{\beta_{a,r}^{(i)}(\dv)}{n^{2i+1}}
-\frac{\gamma_{t,r}^{(i)}(\dv)}{n^{2i+2}}
\right)
\notag\\
={}&
\sum_{r\in F(v,\dv)}
\sum_{i=0}^{\istar}
\sum_{t\in Q}
\frac{d_{a,t}}{n}
\left(
\frac{\beta_{a,r}^{(i)}(\dv)}{n^{2i+1}}
-\frac{\gamma_{t,r}^{(i)}(\dv)}{n^{2i+2}}
\right)
\lab{mainterm}\\
&+
\sum_{r\in F(v,\dv)}
\sum_{i=0}^{\istar}
\sum_{t\in Q}
O\left(\frac{c_t}{n}\right)
\frac{d_{a,t}d_{v,t}}{n}
\left(
\frac{\beta_{a,r}^{(i)}(\dv)}{n^{2i+1}}
+\frac{\gamma_{t,r}^{(i)}(\dv)}{n^{2i+2}}
\right)
\lab{err1}\\
&+
O(1)
\sum_{r\in F(v,\dv)}
\sum_{i=0}^{\istar}
\sum_{t\in F(v,\dv)}
\frac{d_{a,t}}{n}
\left(
\frac{\beta_{a,r}^{(i)}(\dv)}{n^{2i+1}}
+\frac{\gamma_{t,r}^{(i)}(\dv)}{n^{2i+2}}
\right).
\lab{err2}
\end{align}

To evaluate~\eqn{mainterm}, observe that  $\sum_{t\in Q} \dg a t \gamma_{t,r}^{(i)}(\ds)=\beta_{a,r}^{(i+1)}(\ds)$, which  follows immediately from the definitions in~\eqref{betadef} and~\eqref{alphagammadef}. Note also that $\beta_{a,r}^{(\istar+1)}(\ds)  =O(n^{2\istar+1})$ by the upper bounds   in \cref{l:abg}\ref{l:abg:a} and the fact that $\rho=o(n/\log n)$. Thus, recalling also that $\sum_{t\in Q} \dg a t = \dg a *$, we see that the main term~\eqn{mainterm} is equal to
 \begin{align}
&\frac 1 n
\sum_{r\in F(v,\ds)} \left(
 \sum_{i= 0}^{i^\ast} \frac{\dg a * \beta_{a,r}^{(i)}(\ds)}{n^{2i+1}} 
- 
 \sum_{i= 1}^{i^\ast} \frac{\beta_{a,r}^{(i)}(\ds)}{n^{2i}}\right) +\bo\left(\frac{|F(v,\ds)|}{n^2}\right).\lab{main2}
\end{align}

Since $\ds\in\dset_k$ we have that $d_{v,t}\le 1$, $d_a =O(\rho)$ and $d_{a,t} =O(\log n)$. Then using the same observations as in deriving~\eqn{main2}, together with Corollary~\ref{lem:series:alpha:beta:gamma}, and again that $c_t\le k=O(\log n)$, we may bound~\eqn{err1} by $O(|F(v,\ds)|k\rho \log n )/n^3=O( |F(v,\ds)|\log^2 n / n^2)$, and~\eqn{err2} by $O(|F(v,\ds)|^2  \log^2 n )/n^2$. Both of these bounds are $O(\xi_{k,v})$.

Adding~\eqn{singleterm} to the main term in~\eqn{main2} gives 
\begin{align*}
\frac{\dg a *} n - \left(1-\frac{\dg a *} n \right)\sum_{r\in F(v,\ds)}\sum_{i= 0}^\istar\frac{\beta_{a,r}^{(i)}(\ds)}{n^{2i+1}},
\end{align*}
and the lemma is established. 
\end{proof}

We are now ready to prove  \cref{lem:rel:guess}.
%We are now ready to prove the first part of  Proposition~\ref{lem:rel:guess}.

\begin{proof}[Proof of \cref{lem:rel:guess}\ref{rel_Pg_edge}]
If $d_{a,t}$ or $d_{v,t}$ is 0 then both  $\Pg {av} t(\ds) $ and the main (non-error) term in the formula in (a) are zero. So we may assume that both $d_{a,t}$ and $d_{v,t}$ are at least 1. Then letting $\ds^\prime=\ds-\ud {av} t$, we have that $\ds'\in\dset_{k+1}\subseteq\dset_\kstar$.
For $b\in A_t^+(\dv)$ we have $d_{b,t}>0$, so $\Bg {ba} t(\ds^\prime)$ is defined.
 Thus by  definition of $\Bg{ba}t (\ds')$ and \cref{lem:PgStar}  
\begin{align*}
&\Bg {ba} t(\ds^\prime)-\Pg {av} * (\ds^\prime)\\
&= \left(1-\frac{\dg a *-1} n \right)\sum_{i= 0}^{\istar} \left[ \frac{\alpha_{b,a}^{(i)}(\ds^\prime)} {n^{2i+2}} -\frac{\beta_{a,t}^{(i)}(\ds^\prime)}{n^{2i+1}}+\sum_{r\in F(v,\ds^\prime)}\frac{\beta_{a,r}^{(i)}(\ds^\prime)}{n^{2i+1}}\right]+ \bo\left(\frac{(k+1)^2\log^2 n }{n^2}\right).
\end{align*}
Moreover, note that $F(v,\ds^\prime)=F(v,\ds)\cup \{t\}$, and so the middle term in square brackets above cancels with a term in the summation over $r$. Also $\beta_{a,r}^{(0)}(\ds^\prime)=\beta_{a,r}^{(0)}(\ds)$ for $r\neq t$ and 
\begin{align*}
\alpha_{b,a}^{(i)} (\ds^\prime)=\alpha_{b,a}^{(i)}(\ds)+\bo\left((C\rho n )^{i}\log n\right),\quad \beta_{a,t}^{(i+1)}(\ds^\prime)=\beta_{a,t}^{(i+1)}(\ds)+\bo\left( C^i \rho^{i} n^{i+1} \log n\right)
\end{align*}
for every $i\geq 0$ by \cref{l:abg}  (applied twice, once with $(x,r)=(a,t)$ and once with $(x,r)=(v,t)$). Thus
\begin{align*}
&\Bg {ba} t(\ds^\prime)-\Pg {av} * (\ds^\prime)\\
&\qquad =\left(1-\frac{\dg a *-1} n \right)\sum_{i= 0}^{i^\ast} \left[ \frac{\alpha_{b,a}^{(i)}(\ds)} {n^{2i+2}} +\sum_{r\in F(v,\ds)}\frac{\beta_{a,r}^{(i)}(\ds)}{n^{2i+1}}\right]
+\bo\left(\frac{ (k+1)^2  \log^2 n }{n^2}\right).
\end{align*}
In particular, $\Bg {ba} t(\ds^\prime)-\Pg {av} * (\ds^\prime)=\bo(k\log n / n)$ by \cref{lem:series:alpha:beta:gamma}. Hence, \cref{lem:asym:guess}  (and replacing the above numerator $d_a-1$ by $d_a$),    yields
\begin{align*}
\frac{1-\Bg {ba} t(\ds')}{1-\Pg {av} *(\ds')}
&=1-\frac{\Bg {ba} t(\ds')-\Pg {av} * (\ds')}{1-\Pg {av} * (\ds')} 
= 1- \frac{\Bg {ba} t(\ds')-\Pg {av} * (\ds')}{1-d_a/n }+\bo\left(\frac{(k+1)^2  \log^2 n }{n^2}\right)
\\
&
=1-\sum_{i = 0}^{\istar} \left[ \frac{\alpha_{b,a}^{(i)}(\ds)} {n^{2i+2}} +\sum_{r\in F(v,\ds)}\frac{\beta_{a,r}^{(i)}(\ds)}{n^{2i+1}}\right]+\bo\left(\frac{ (k+1)^2  \log^2 n }{n^2}\right).
\end{align*}
 Swapping $a$ and $b$ where needed, and recalling from~\eqn{eq:alpha-sym} that $\alpha_{a,b}^{(i)}(\ds)=\alpha_{b,a}^{(i)}(\ds)$, we thus obtain  
 \begin{align*}
&\frac{1-\Bg {ba} t (\ds-\ud {av} t )}{1-\Bg {ab} t (\ds-\ud {bv} t)}\cdot \frac{1-\Pg {bv} *(\ds-\ud {bv} t)}{1-\Pg {av} * (\ds-\ud {av} t)}\\
& \quad =
1 - \sum_{r\in F(v,\ds)}\sum_{i =0}^{\istar} \frac{\beta_{a,r}^{(i)}(\ds)-\beta_{b,r}^{(i)}(\ds)}{n^{2i+1}} +\bo\left(\frac{ (k+1)^2  \log^2 n }{n^2}\right).
\end{align*}
Therefore 
\begin{align*}
&\sum_{b\in A_t^+(\dv)}\dg b t \frac{1-\Bg {ba} t (\ds-\ud {av} t )}{1-\Bg {ab} t (\ds-\ud {bv} t)}\frac{1-\Pg {bv} *(\ds-\ud {bv} t)}{1-\Pg {av} * (\ds-\ud {av} t)}\\
& =
\bigg( N_t(\ds)-\sum_{r\in F(v,\ds)} \sum_{i= 0}^\istar\frac{ N_t(\ds)\beta_{a,r}^{(i)}(\ds) - \gamma_{t,r}^{(i)}(\ds)}{n^{2i+1}}\bigg)\, \bigg(1+\bo \bigg(\frac{ (k+1)^2  \log^2 n }{n^2}\bigg)\bigg),
\end{align*}
by the definition~\eqn{alphagammadef} of $\gamma_{t,r}^{(i)}(\ds)$, and using $N_t(\ds)=\sum_{b\in A_t^+(\dv)}\dg b t$.
Since $N_t(\dv)=n+O(k)$, we see that the  double summation has size $O(k\log n/n)$ by \cref{lem:series:alpha:beta:gamma}. Hence the above expression is equal to 
\[
 N_t(\ds) \bigg( 1 -\sum_{r\in F(v,\ds)} \sum_{i= 0}^\istar\frac{ \beta_{a,r}^{(i)}(\ds) - \gamma_{t,r}^{(i)}(\ds)/n}{n^{2i+1}}\bigg)\, \bigg(1+\bo \bigg(\frac{ (k+1)^2  \log^2 n }{n^2}\bigg)\bigg). 
\]
Taking the reciprocal of this produces   $\Pg{av}t(\dv)/d_{a,t}d_{v,t}$ as determined by the definition of $\Pg{av}t$ in \eqref{guessdefs}. This implies \ref{rel_Pg_edge}.\end{proof}

%We proceed to the second part of \cref{lem:rel:guess}.

\begin{proof}[Proof of \cref{lem:rel:guess}\ref{rel_Bg}]  
By the definition of the function $\cal B$ in~\eqn{guessdefs}, what we need to show is  
\begin{align}\label{eq:auxToShow01}
\sum_{v\in V} \Pg {avb} {t*}(\ds)=\frac{\dg a t \dg b *} n &+ \dg a t \left(1-\frac{\dg b *} n \right)\sum_{i = 0}^{\istar} \left(\frac{\alpha_{a,b}^{(i)}(\ds)}{n^{2i+2}}-\frac{\beta_{b,t}^{(i)}(\ds)}{n^{2i+1}}\right)
\nonumber\\ 
&+ O\left(\frac{\dg a t (k+1) \log^ 2  n}{n^2}\right).
\end{align}
We may assume that $\dg a t > 0$; otherwise this is clearly true immediately. By definition of $\Pg{avb}{t\ast}$, we have that $\sum_{v\in V} \Pg{avb}{t\ast}(\ds) = \Sigma_1 +\Sigma_2,$ where  
\begin{align*}
    \Sigma_1 &= \sum_{v\in V}\Pg {av} t(\ds) \Pg {bv} *(\ds-\ud {av} t), \text{ and }\\
    \Sigma_2 &= \sum_{v\in V}\Pg {av} t(\ds)\Big(1-\frac{d_{b}}{n}\Big)
       \sum_{i = 0}^{\istar}\sum_{s\in Q}\frac{\dg a s \dg v s\beta_{b,s}^{(i)}(\ds)}{n^{2i+2}}.
\end{align*}
Before evaluating $\Sigma_1$ and $\Sigma_2$ separately, we first note that 
\begin{align}\label{eq:auxPavt}
\Pg {av} t(\ds) = \frac{\dg a t\dg v t} {N_t(\ds)} \left(1+\bo \left( |F(v,\ds)| \frac{\log n}{n} \right)\right)
\end{align}
by the first estimate in \cref{lem:asym:guess}.

\begin{claim}\label{aux:Sigma1} Assume that $a,b\in A$ with $a\ne b$,  $t\in Q$, $k<\kstar$ and $\dv\in \dset_k$. Then 
\begin{align*}
\Sigma_1=\frac{\dg a t \dg b *} n - \dg a t\left(1-\frac {\dg b *} n\right)\sum_{i = 0}^\istar \frac{\beta_{b,t}^{(i)}(\ds)}{n^{2i+1}}+\bo\left(  \frac{\dg a t\log^2 n} {n^2}\right).
\end{align*}
\end{claim}
 \begin{proof} 
If $d_{a,t}d_{v,t}=0$ then $\Pg {av} t(\ds)=\Pg {bv} *(\ds-\ud {av} t)=0$, by convention (since $\ds-\ud {av} t$ has a negative entry). For the other terms in $\Sigma_1$, let $v\in V$ with $\dg a t \dg v t \ge 1$ and let $\ds^\prime=\ds -\ud {av} t$. Then $\ds^\prime \in\dset_{k+1}\se \dset_\kstar$ because $k<\kstar$.
 Applying \cref{lem:PgStar},  since $a\neq b$, 
we obtain
\begin{align*}
\Pg {bv} * (\ds^\prime)= \frac{\dg b *} n - \left(1-\frac {\dg b *} n\right) \sum_{r\in F(v,\ds^\prime)}\sum_{i=0}^\istar \frac{\beta_{b,r}^{(i)}(\ds^\prime)}{n^{2i+1}}
+\bo\left( \frac{(k+1)\log n+|F(v,\ds') |^2\log^2  n} {n^2}\right). 
\end{align*}
 Note that $F(v,\ds^\prime)=F(v,\ds)\cup \{t\}$. Thus, using Corollary~\ref{lem:series:alpha:beta:gamma} to bound each of the $|F(v,\ds)|$ terms of the summation with $r\ne t$, we obtain 
  \begin{align*}%\label{eq:aux926}
\Pg {bv} * (\ds^\prime)&= \frac{\dg b *} n -\left(1-\frac {\dg b *} n\right) \sum_{i= 0}^\istar  \frac{\beta_{b,t}^{(i)}(\ds^\prime)}{n^{2i+1}}\\
&\qquad +\bo\left( \frac{|F(v,\ds)| \log n } n + \frac{(k+1) \log n + (|F(v,\ds)|+1)^2\log^2n } {n^2} \right).
\end{align*}
 
Moreover,
$\beta_{b,t}^{(0)}(\dv-\ud{av}t) =\beta_{b,t}^{(0)}(\dv),$
since $a\ne b$, while \eqref{eq:weighted-perturbation} allows us to
replace $\dv-\ud{av}t$ by $\dv$ in the terms with $i\ge1$, at a total
cost of $O(\log n/n^2)$.

Using this (and recalling the case $d_{a,t}d_{v,t}=0$) and~\eqref{eq:auxPavt} we obtain that $\Sigma_1$ is equal to 
\begin{align*}
&\sum_{v\in V}\left[ \frac{d_{a,t}d_{v,t}}{N_t(\ds)}
	%\left(1+\sum_{r\in F(v,\ds)}\sum_{i=0}^\istar \frac{\beta_{a,r}^{(i)}(\ds)}{n^{2i+1}} -\frac{\gamma_{t,r}^{(i)}(\ds)}{n^{2i+2}}\right) 
	\left(\frac{d_b}{n} - \left(1-\frac{d_b}{n}\right) \sum_{i=0}^\istar \frac{\beta_{b,t}^{(i)}(\ds)}{n^{2i+1}}\right) \right] \\
	& \qquad + \bo \bigg(\frac{d_{a,t} (k+1) \log n}{n^2} 
	+ \left(\frac{d_{a,t}\log n}{n^2}+ \frac{d_{a,t}\rho \log n}{n^3}\right)\sum_{v\in V}|F(v,\ds)| \\
	& \qquad \qquad
	+ \frac{d_{a,t}\log^2 n}{n^3}\sum_{v\in V} d_{v,t} (|F(v,\ds)|+1)^2 \bigg), 
\end{align*}
where for the error terms we also use  $\dg v t \le 1$,  $\Pg {av} t (\ds)=O(\dg a t d_{v,t} /n)$ and $\Pg {bv} *(\ds-\ud {av} t)=O(\rho /n)$, by \cref{lem:asym:guess}. 
To bound the error terms, we now use  
$\sum_{v\in V} \dg v t =N_t(\ds)$, $\sum_{v\in V} |F(v,\ds)|\le k=O(\log n)$, and thus also $\sum_{v\in V} |F(v,\ds)|^2\le k^2$ from which we deduce 
$$\sum_{v\in V} d_{v,t} (1+|F(v,\ds)|)^2 \le N_t(\ds) +2k + k^2 = O(n).$$
The claim   follows.
\end{proof}
The definition of $\Sigma_2$ and~\eqref{eq:auxPavt} now imply that $\Sigma_2$ is equal to 
\begin{align}\label{eq:auxSigma2}
&\qquad \sum_{v\in V}
	\frac{\dg a t\dg v t} {N_t(\ds)} \Big(1-\frac{d_{b}}{n}\Big)
       \sum_{i = 0}^{\istar}\sum_{s\in Q}\frac{\dg a s \dg v s\beta_{b,s}^{(i)}(\ds)}{n^{2i+2}} \left(1+\bo \left( \frac{k \log n}{n} \right)\right)\nonumber\\
&=   \dg a t      \Big(1-\frac{d_{b}}{n}\Big)\sum_{i = 0}^{\istar} \sum_{s\in Q}  \left(
	\frac{\dg a s \beta_{b,s}^{(i)}(\ds)}{n^{2i+2}} \sum_{v\in V} \frac{\dg v t \dg v s}{N_t(\ds)}\right) \left(1+\bo \left( \frac{k \log n}{n} \right)\right)\nonumber\\
&=   \dg a t      \Big(1-\frac{d_{b}}{n}\Big)\sum_{i = 0}^{\istar} 
	\frac{\alpha_{b,a}^{(i)}(\ds)}{n^{2i+2}} + \bo \left( \frac{ \dg a t k \rho \log^2 n}{n^3} \right),
\end{align}
where we used $\sum_{v\in V} \dg v t \dg v s = N_t(1+O(k/n))$ by~\eqref{eq:colour-intersection}, the definition of $\alpha_{b,a}^{(i)}(\ds)$, 
and that the main term is of order $O(\dg a t \rho \log n / n^2)$ by \cref{lem:series:alpha:beta:gamma}.
Recalling the symmetry of $\alpha$ in~\eqref{eq:alpha-sym} and adding the two expressions in \cref{aux:Sigma1} and~\eqref{eq:auxSigma2}  proves~\eqref{eq:auxToShow01} and hence \cref{lem:rel:guess}\ref{rel_Bg}.
\end{proof}

% We now prove the final part of \cref{lem:rel:guess}. 
\begin{proof}[Proof of \cref{lem:rel:guess}\ref{rel_Pg_path}]
We begin with a bound on the effect of a small perturbation in the argument of $\Pg {bv} *(\ds)$.
\begin{claim}\lab{lem:Pgstar:shift:diff} Assume that $\rho = O(n/\log n)$. 
Let $0\le k\le\kstar$, $\dv\in\dset_k$, $a,b\in A$ with $a\ne b$, and
$(v,t)\in V\times Q$ with $d_{a,t}d_{v,t}>0$. Then
\begin{align*}
\Pg{bv}*(\dv)-\Pg{bv}*(\dv-\ud{av}t)
&=\left(1-\frac{d_b}{n}\right)
\sum_{i=0}^{\istar}
\frac{\beta_{b,t}^{(i)}(\dv)}{n^{2i+1}}
+O\left(\frac{(k+1)\log^2n}{n^2}\right).
\end{align*}
\end{claim}
\begin{proof}
Let $\ds^\prime=\ds -\ud {av} t$, and note that the assumptions on $d_{v,t}$ and $d_{a,t}$ imply that $\ds^\prime$ has non-negative entries. Note that $\dg v t '=0$, so $\Pg {bv} t(\ds')=0$ and then by Corollary~\ref{lem:asym:guess}
\begin{align}
\Pg {bv} t (\ds)-\Pg {bv} t (\ds^\prime)=\Pg {bv} t (\ds)=\frac{\dg b t} n +\bo\left(\frac{\dg b t k\log n} {n^2}\right). \lab{Pdiff0}
\end{align}
Moreover, for $s\neq t$  we have $N_s(\ds)=N_s(\ds')$, so we obtain 
\begin{align*}
&\Pg {bv} s (\ds)-\Pg {bv} s (\ds^\prime)\\
&=\frac{\dg b s \dg v s}{N_s(\ds)} \sum_{i=0}^\istar\left[\sum_{r\in F(v,\ds)}\left(\frac{\beta_{b,r}^{(i)}(\ds)}{n^{2i+1}}-\frac{\gamma_{s,r}^{(i)}(\ds)}{n^{2i+2}}\right)-\sum_{r\in F(v,\ds^\prime)}\left(\frac{\beta_{b,r}^{(i)}(\ds^\prime)}{n^{2i+1}}-\frac{\gamma_{s,r}^{(i)}(\ds^\prime)}{n^{2i+2}}\right)\right].
\end{align*}
Since $F(v,\ds^\prime)=F(v,\ds)\cup\{t\}$, we can use parts~\ref{l:abg:b} and~\ref{l:abg:d} of \cref{l:abg} (noting that  $d_{v,t}$ and $d_{a,t}$ are positive by this claim's assumptions) to bound the differences between corresponding terms in these two summations over $r$, with the $r=t$ term artificially added to the first one.  This shows that the above summation over $i$ equals
\begin{align*}
-\sum_{i=0}^\istar\left(\frac{\beta_{b,t}^{(i)}(\ds)}{n^{2i+1}}-\frac{\gamma_{s,t}^{(i)}(\ds)}{n^{2i+2}}\right)+\bo\left(\frac{  (k+1)\log n} {n^2}\right)
\end{align*}
which is altogether $O(\log n / n)$ by \cref{l:abg}\ref{l:abg:a}. Thus, since $N_s(\ds)=n (1+\bo((k+1)/n))$,
%, again using Lemma \ref{l:abg},
\begin{align*}
\Pg {bv} s (\ds)-\Pg {bv} s (\ds^\prime)=-\frac{\dg b s \dg v s } n \sum_{i=0}^\istar\left(\frac{\beta_{b,t}^{(i)}(\ds)}{n^{2i+1}}-\frac{\gamma_{s,t}^{(i)}(\ds)}{n^{2i+2}}\right) +\bo\left(\frac{\dg b s (k+1) \log n } {n^3}\right).
\end{align*} 
Note that 
\begin{align*}
&-\sum_{s\in Q\setminus\{t\}}\frac{\dg b s \dg v s } n \sum_{i=0}^\istar\left(\frac{\beta_{b,t}^{(i)}(\ds)}{n^{2i+1}}-\frac{\gamma_{s,t}^{(i)}(\ds)}{n^{2i+2}}\right)\\
&=-\sum_{s\in Q}\frac{\dg b s \dg v s } n \sum_{i=0}^\istar\left(\frac{\beta_{b,t}^{(i)}(\ds)}{n^{2i+1}}-\frac{\gamma_{s,t}^{(i)}(\ds)}{n^{2i+2}}\right) + \bo\left(\frac{\dg b t \log n} {n^2}\right)\\
&=-\sum_{s\in Q}\frac{\dg b s} n \sum_{i=0}^\istar\left(\frac{\beta_{b,t}^{(i)}(\ds)}{n^{2i+1}}-\frac{\gamma_{s,t}^{(i)}(\ds)}{n^{2i+2}}\right) + \bo\left(\frac{k \log^2 n} {n^2}\right)
\mbox{\quad(as $d_b=O(\rho)=O(n/\log n)$)}\\
&=\sum_{i= 1}^\istar\frac{\beta_{b,t}^{(i)}(\ds)}{n^{2i+1}}
-\frac{\dg b *} n  \sum_{i=0}^\istar\frac{\beta_{b,t}^{(i)}(\ds)}{n^{2i+1}}
+\bo\left(\frac{k \log^2 n} {n^2}\right)
\end{align*}
by definition of $\gamma_{s,t}^{(i)}(\ds)$ and the fact that $\beta_{b,t}^{(\istar+1)}(\ds)=O(1/n^2)$ by \cref{l:abg}\ref{l:abg:a}. Since $\beta_{b,t}^{(0)}(\ds)=\dg b t$, the case $s=t$ (see~\eqn{Pdiff0}) provides the missing  term $i=0$ in the second summation. The claim follows since $\sum_{s\in Q}\Pg {bv} s (\ds)-\Pg {bv} s (\ds^\prime) = \Pg {bv} * (\ds)-\Pg {bv} * (\ds^\prime)$,    $|Q|=\rho =O(n/\log n)$ and $\dg b s = O(\log n)$.
\end{proof}

 We now estimate $\Pg {avb}{**}(\ds)$ for use in \cref{lem:rel:guess}\ref{rel_Pg_path} with $\ds$ replaced by $\ds'$. 
 
\begin{claim}\lab{lem:PgStarStar}
Uniformly for   $0\le k\le\kstar$, $\dv\in\dset_k$,   $a\ne  b\in A$ and $v\in V$,
\begin{align*}
\Pg {avb}{**}(\ds)=&\Pg {av} *(\ds)\Pg {bv} * (\ds)\\
&-(1-\Pg {av} * (\ds))(1-\Pg {bv} *(\ds))\sum_{i= 0}^\istar \sum_{s\in Q}\frac{ \dg a s \dg v s\beta_{b,s}^{(i)}(\ds)} {n^{2i+2}} +\bo\left(\frac{(k+1)\log^2n}{n^2}\right).
\end{align*}
\end{claim}
\begin{proof}
For each $t\in Q$, the definition in \eqref{guessdefs} may be written as
\begin{align*}
\Pg{avb}{t*}(\dv)
&=\Pg{av}t(\dv)
\left(
\Pg{bv}*(\dv)
+\left(1-\frac{d_b}{n}\right)
 \sum_{i=0}^{\istar}\sum_{s\in Q}
 \frac{d_{a,s}d_{v,s}\beta_{b,s}^{(i)}(\dv)}{n^{2i+2}}
\right)\\
&\quad
-\Pg{av}t(\dv)
 \bigl(\Pg{bv}*(\dv)-\Pg{bv}*(\dv-\ud{av}t)\bigr).
\end{align*}
This identity also holds when $d_{a,t}d_{v,t}=0$, by the zero convention
following \eqref{guessdefs}. 
Summing the previous line over $t$ yields
\begin{align}
\Pg {avb}{**}(\ds)&=\Pg {av} * (\ds) \left(\Pg {bv} * (\ds)+\left(1-{\dg b *}/{n}\right)\sum_{i= 0}^\istar \sum_{s\in Q}\dg a s \dg v s\beta_{b,s}^{(i)}(\ds)/n^{2i+2}\right)\nonumber\\
&\quad - \sum_{t\in Q}\left(\Pg{av}t(\ds) \left(\Pg {bv} * (\ds)-\Pg {bv} * (\ds-\ud {av}t)\right)\right). 	
\label{aux:385}
\end{align}
Now  
\(\Pg {av} t (\ds) = \dg a t \dg v t/ n \left(1+\bo\left(k\log n / n \right)\right)\)
%\end{align*}
for $\ds \in \dset_k$, by \cref{lem:asym:guess}. Thus, using  \cref{lem:Pgstar:shift:diff} for $t\in Q$  with $\dg a t \dg v t\ge 1$, and noting that those $t$ with $\dg a t \dg v t = 0$ contribute a zero summand to both sides, we get 
\begin{align}
&\sum_{t\in Q}\big(\Pg{av}t(\ds) \left(\Pg {bv} * (\ds)-\Pg {bv} * (\ds-\ud {av}t)\right)\big)\nonumber\\
&=\left(1-\frac{\dg b *} n \right)\sum_{i = 0}^\istar\sum_{t\in Q}\Pg{av}t(\ds)\frac{\beta_{b,t}^{(i)}(\ds)} {n^{2i+1}} +\bo\left(\frac{(k+1) \log^2 n} {n^2}\right)\nonumber\\
&=\left(1-\frac{\dg b *} n \right)\sum_{i =0}^\istar \sum_{s\in Q}\frac{\dg a s \dg v s}{n}\cdot  \frac{\beta_{b,s}^{(i)}(\ds)} {n^{2i+1}} +\bo\left(\frac{(k+1) \log^2 n} {n^2}\right),
 \label{aux:281}
\end{align}
where in the last equality we use the above approximation of  \(\Pg {av} t (\ds)\) together with \cref{lem:series:alpha:beta:gamma}  (and a change of summation index).
Finally replace $1-d_b/n$ by $1-\Pg{bv}*(\dv)$, using
\cref{lem:asym:guess} and
\cref{lem:series:alpha:beta:gamma}, and collect terms.
\end{proof}

We now come to the heart of the proof of~\cref{lem:rel:guess}\ref{rel_Pg_path}.
Recall that $k<\kstar$ and let $\dv\in\dset_{k}$,  $a, b\in A$ be distinct, $v\in V$ and $t\in Q$. 
We have to show that 
\begin{align*} \Pg {avb} {t*}(\ds) &=  \frac{\Pg {av} t(\ds)}{1-\Pg {av} *(\ds-\ud {av} t)}\big(\Pg {bv} * (\ds-\ud {av} t)-\Pg {bva} {**}(\ds-\ud {av} t)\big)\\
&   + \bo({d_{a,t}(k+1)\log^2 n / n^3}).\end{align*} 
If $d_{a,t} d_{v,t} = 0$ then the assertion holds since $d_{a,t} d_{v,t} $ is a factor of $\Pg {av} t(\ds)$, and thus a factor of $\Pg {avb} {t*}(\ds)$ as defined in~\eqn{guessdefs}. 
So we may assume now that $d_{a,t}, d_{v,t} \ge 1,$ which implies that $\dv':= \ds-\ud {av} t\in \dset_{k+1}\se \dset_{\kstar}$. 
Thus, applying \cref{lem:PgStarStar} with $a$ and $b$ interchanged gives
\begin{align*}
&\Pg{bv}*(\dv')-\Pg{bva}{**}(\dv') \\
&\quad =(1-\Pg{av}*(\dv'))
\biggl(
\Pg{bv}*(\dv')
+(1-\Pg{bv}*(\dv'))
 \sum_{i=0}^{\istar}\sum_{s\in Q}
 \frac{d_{b,s}d'_{v,s}\beta_{a,s}^{(i)}(\dv')}{n^{2i+2}}
\biggr)\\
&\qquad
+O\biggl(\frac{(k+1)\log^2n}{n^2}\biggr).
\end{align*}
It remains to compare the last double sum with the corresponding term in
the definition of $\Pg{avb}{t*}(\dv)$. First,
$$\Pg{bv}*(\dv')=d_b/n +O\left((k+1)\log n/n\right),$$ 
by \cref{lem:asym:guess} since $a\neq b$. 
Secondly, deleting the colours forbidden at $v$ from either of the following
sums costs $O((k+1)\log^2n/n^2)$. Hence
\begin{align*}
\sum_{i=0}^{\istar}\sum_{s\in Q}
\frac{d_{b,s}d'_{v,s}\beta_{a,s}^{(i)}(\dv')}{n^{2i+2}}
&=\sum_{i=0}^{\istar}
  \frac{\alpha_{a,b}^{(i)}(\dv')}{n^{2i+2}}
  +O\left(\frac{(k+1)\log^2n}{n^2}\right)\\
&=\sum_{i=0}^{\istar}
  \frac{\alpha_{b,a}^{(i)}(\dv)}{n^{2i+2}}
  +O\left(\frac{(k+1)\log^2n}{n^2}\right)\\
&=\sum_{i=0}^{\istar}\sum_{s\in Q}
\frac{d_{a,s}d_{v,s}\beta_{b,s}^{(i)}(\dv)}{n^{2i+2}}
  +O\left(\frac{(k+1)\log^2n}{n^2}\right),
\end{align*}
where the middle equality uses \eqref{eq:alpha-sym} and
\eqref{eq:weighted-perturbation}. Multiplying the resulting error by
$\Pg{av}t(\dv)=O(d_{a,t}/n)$ proves~\ref{rel_Pg_path}.
\end{proof}

\subsection{Proof of Lemma \ref{lem:ratios}: the approximate ratio}

Now that we have established estimators $\Pg {av} t$, $\Bg {ab} t$ and $\Pg {avb} {t*}$ that admit the same recursive behavior (up to a suitably small error term) as the original parameters $\P {av} t$, $\B {ab} t$ and $\P {avb} {t*}$, it remains to show that the difference between these estimators and the original parameters is sufficiently small.
For $x,y\ge0$, define the {\em relative distance $\mathrm{rd}(x,y)$} by 
$$
\mathrm{rd}(x,y)=\max\{|1-x/y|,|1-y/x|\},
$$
with $\mathrm{rd}(0,0)=0$ and $\mathrm{rd}(x,y)=\infty$ when exactly one
of $x,y$ is zero.
For $k\ge0$, let
\begin{align*}
\Delta_n^{\edge}(k)
&=\max\bigl\{
\mathrm{rd}(\P{av}t(\dv),\Pg{av}t(\dv)):
a\in A,\ v\in V,\ t\in Q,\ \dv\in\dset_k
\bigr\},\\
\Delta_n^B(k)
&=\max\bigl\{
\mathrm{rd}(\B{ab}t(\dv),\Bg{ab}t(\dv)):
a,b\in A,\ a\ne b,\ t\in Q,\ \dv\in\dset_k
\bigr\},\\
\Delta_n^{\path}(k)
&=\max\bigl\{
\mathrm{rd}(\P{avb}{t*}(\dv),\Pg{avb}{t*}(\dv)):
a,b\in A,\ a\ne b,\ v\in V,\ t\in Q,\ \dv\in\dset_k
\bigr\}.
\end{align*}

The quantity $\Delta_n^\edge(k)$, for example, denotes the maximum relative error 
when approximating $\P{av}{t}(\ds)$ by $\Pg{av}{t}(ds)$ for $\ds\in\dset_k$. Before proceeding, we need a starting estimate of these quantities. The following rough comparison, 
proved by standard switching methods, is ample.
\begin{lemma}\lab{l:edgeprobs}
Assume that $\log^2n \ll \rho\ll n$. Then 
\[
\max\{\Delta_n^{\edge}(\kstar),
       \Delta_n^B(\kstar),
       \Delta_n^{\path}(\kstar)\}=o(1).
\]
\end{lemma}
\begin{proof}
Let $k\le \kstar$ and $\dv\in\dset_k$. We begin by estimating
$\P {av} t (\dv)$, restricting attention to the case
$d_{a,t}d_{v,t}\ge 1$ since otherwise the probability is 0. Consider any
graph $G$ with cd-sequence $\dv$ having an edge $av$ of colour $t$.
Choose two vertices $u$ and $w$ in $V$ with $u,v,w$ distinct and such
that $d_{u,t}=d_{w,t}=1$. Let $b,c\in A$ be the vertices such that
$bu,cw\in E(G)$ have colour $t$. Provided that $a$, $b$ and $c$ are all
distinct, and none of $ua$, $wb$, $vc$ is an edge of $G$, we may perform
the {\em switching} operation that consists of deleting the edges
$(av)_t$, $(bu)_t$ and $(cw)_t$ and inserting edges $(au)_t$, $(bw)_t$
and $(cv)_t$. (See Figure~\ref{f:switching}.)  I moved the lettering in the figure - don't like it so close to the objects. 
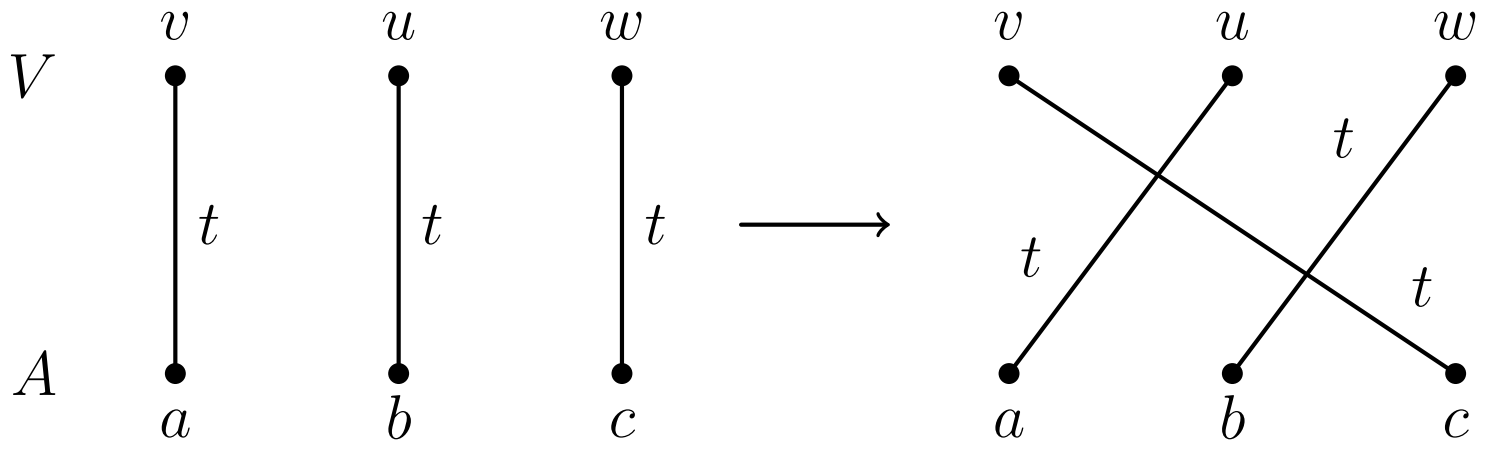
\begin{figure}[htb]
    \centering
    \resizebox{10cm}{!}{%
        \begin{tikzpicture}[
            line cap=round,
            line join=round,
            every node/.style={font=\normalsize}
        ]

        % Original configuration
        \node[left] at (-0.65,2) {$V$};
        \node[left] at (-0.65,0) {$A$};

        % Vertices
        \foreach \x in {0,1.5,3} {
            \fill (\x,0) circle (2pt);
            \fill (\x,2) circle (2pt);
        }

        % Labels
        \node[below] at (0,-0.1) {$a$};
        \node[below] at (1.5,0) {$b$};
        \node[below] at (3,-0.1) {$c$};

        \node[above] at (0,2.1) {$v$};
        \node[above] at (1.5,2.1) {$u$};
        \node[above] at (3,2.1) {$w$};

        % Original edges
        \draw[thick] (0,0) -- (0,2) node[midway,right] {$t$};
        \draw[thick] (1.5,0) -- (1.5,2) node[midway,right] {$t$};
        \draw[thick] (3,0) -- (3,2) node[midway,right] {$t$};

        % Arrow
        \draw[->, thick] (3.8,1) -- (4.8,1);

        % Switched configuration
        \begin{scope}[xshift=5.6cm]
            \foreach \x in {0,1.5,3} {
                \fill (\x,0) circle (2pt);
                \fill (\x,2) circle (2pt);
            }

            \node[below] at (0,-0.1) {$a$};
            \node[below] at (1.5,0) {$b$};
            \node[below] at (3,-0.1) {$c$};

            \node[above] at (0,2.1) {$v$};
            \node[above] at (1.5,2.1) {$u$};
            \node[above] at (3,2.1) {$w$};

            % Switched edges
            \draw[thick] (0,0) -- (1.5,2)
                node[pos=.25,above left] {$t$};

            \draw[thick] (1.5,0) -- (3,2)
                node[pos=0.65, above left] {$t$};

            \draw[thick] (3,0) -- (0,2)
                node[pos=.15,above right] {$t$};
        \end{scope}

    \end{tikzpicture}%
    }
  \caption{A switching}
  \label{f:switching}
\end{figure}
%\begin{figure}[htb]
%\centerline{
%   \includegraphics[width=10cm]{switching}
%}
%  \caption{A switching}
%  \label{f:switching}
%\end{figure}
This produces a graph $G'$ whose cd-sequence is also $\dv$, with
$av\notin E(G')$.

The number of choices for the initial selection of $u$ and $w$ as
prescribed is $(n-O(k))^2\sim n^2$. Of these choices, the number {\em not}
satisfying $a,b,c$ distinct or
$\{ua,wb,vc\}\cap E(G)=\emptyset$ is easily seen to be $o(n^2)$. This is
because specifying any one violation of these conditions reduces the
number of choices of $u$ or $w$ from $\Theta(n)$ to $O(\rho\log n)=o(n)$
since the maximum vertex degree in $G$  is $O(\rho)=O(n)$ and the maximum colour degree is $O(\log n)$. 
For example, to have $bw\in E(G)$, we can choose
$u$ in $\Theta(n)$ ways and then $b$ is determined and $w$ is a  neighbour 
of $b$. Thus, the number of switching operations that can be performed
from $G$ is asymptotic to $n^2$.

On the other hand, we may estimate the number of switching operations
that produce a given graph~$G'$, with $av\notin E(G')$, when applied to
graphs with the edge $(av)_t$ and cd-sequence $\dv$. Consider reversing
the switching, starting with $G'$ having $av\notin E(G')$. Choose
$u\in V$ such that $(au)_t\in E(G')$, for which there are $d_{a,t}$
choices, none of which is $v$ because $av\notin E(G')$. Also choose $w$
distinct from $v$ and $u$ with $t$-colour degree 1 (in $n-O(k)$ ways).
This determines $b$ as the unique neighbour of $w$ via an edge of colour
$t$, and $c$ is similarly determined from $v$. Such choices determine a
valid switching (in reverse) unless $a,b,c$ are not distinct or $E(G')$
contains $ub$ or $wc$. Arguing as in the forwards direction, these
restrictions reduce the number of choices of $w$ from $\Theta(n)$ to
$O(\rho\log n)=o(n)$.   So the number of switchings producing $G'$ is
asymptotic to $d_{a,t}n$.

It follows that of those graphs with cd-sequence $\dv$, the ratio between
the number with edge $(av)_t$ and the number with no edge $av$ is
asymptotic to $d_{a,t}/n$. Thus,
$$
\frac{\P {av} t(\dv)}{1-\P {av} *(\dv)}\sim \frac{d_{a,t}}n.
$$
 Summing this over all $t$ for which $d_{v,t}=1$, and using
$$
\sum_{t:d_{v,t}=1}d_{a,t}
=d_a-\sum_{t\in F(v,\dv)}d_{a,t}
=d_a+O(k\log n)\sim d_a,
$$
gives
$$
\frac{\P {av} *(\dv)}{1-\P {av} *(\dv)}
\sim \frac{d_a}{n}=o(1),
$$
and thus the denominator in the above relations is asymptotic to 1. This
implies
\bel{Pavtasy}
\P {av} t(\dv)\sim d_{a,t}d_{v,t}/n
\ee
and
\bel{Pavasy}
\P {av} *(\dv)\sim d_a/n.
\ee
These conclusions also hold when $d_{a,t}d_{v,t}=0$, in which case both
sides of~\eqn{Pavtasy} are zero. 
 
To estimate $\P {avx} {t*}(\dv)$, where $x\in A\setminus\{a\}$, we may
again restrict attention to the case $d_{a,t}d_{v,t}\ge1$. We consider
the probability that $(av)_t$ occurs in a uniformly random graph with
cd-sequence $\dv$, conditional upon the event $H=H(x,v,t)$ that
$xv\in E(G)$ and (for reasons that become apparent later) $xv$ does not
have colour $t$. Since $d_{x,t}=o(d_x)$,~\eqn{Pavasy}
and~\eqn{Pavtasy} imply that
$$
\pr(H)\sim d_x/n.
$$
Now we modify the switching argument leading to~\eqn{Pavtasy} by
restricting consideration to graphs $G$ satisfying $H$ in addition to
having $av$ of colour $t$, and with the additional restrictions
$x\notin\{b,c\}$ when choosing $u$ and $w$. The estimate of the number
of forward switchings is easily seen to be unchanged up to the error
terms stated, where violations now include the event that
$x\in\{b,c\}$. The same goes for the reverse direction regarding the
event that $b=x$, since this excludes $O(\log n)$ choices of $w$, and
$c=x$ is impossible because of $H$. 
Thus, we conclude that the
probability derived in~\eqn{Pavtasy} also holds in this conditional
space, i.e.\ for a uniformly random graph $G$ with cd-sequence $\dv$,
$$
\pr((av)_t\in E(G)\mid H)\sim d_{a,t}d_{v,t}/n,
$$
and hence, from the above estimate of $\pr(H)$,
$$
\pr((av)_t\in E(G)\wedge H)
\sim d_{a,t}d_{v,t}d_x/n^2.
$$
Since $d_{v,t}\le1$, the edges $av$ and $xv$ cannot both have colour
$t$. Thus, the event $\{(av)_t\in E(G)\wedge H\}$ is the same as $\{(av)_t\in E(G)\wedge xv\in E(G)\}$ 
 and hence
\bel{P2asy}
\P {avx} {t*}(\dv)\sim d_{a,t}d_{v,t}d_x/n^2.
\ee

Turning finally to $\B {ab} t(\dv)$, its
definition~\eqn{def_bad} now gives
$$
\B {ab} t(\dv)\sim d_b/n
$$
whenever $d_{a,t}>0$, since the asymptotics in~\eqn{P2asy} is uniform over
all $a$, $v$, $b$ and $t$. When $d_{a,t}=0$, both $\B{ab}t(\dv)$ and
$\Bg{ab}t(\dv)$ are zero by definition.

Comparing this,~\eqn{Pavasy} and~\eqn{P2asy} with
\cref{lem:asym:guess} establishes the lemma.
\end{proof}

In particular, the above lemma shows that the exact and approximate quantities  considered there  have  vanishing relative distance on $\dset_{\kstar}$ to start with, and we now bootstrap this rough comparison. 
\begin{lemma}\lab{lem:rec:rel:error}
Assume that $\log^2n\ll\rho\ll n/\log n$. Then for $0\le k<\kstar$ we have 
\begin{align}
\Delta_n^{\edge}(k)
&=O\left(
\frac{\rho}{n}
\bigl(\Delta_n^B(k+1)+\Delta_n^{\edge}(k+1)\bigr)
+\frac{(k+1)^2\log^2n}{n^2}
\right),
\lab{recdeltaE}\\
\Delta_n^B(k)
&=O\left(
\Delta_n^{\path}(k)
+\frac{(k+1)\log^2 n}{n\rho}
\right),
\lab{recdeltaB}\\
\Delta_n^{\path}(k)
&=O\left(
\Delta_n^{\edge}(k+1)
+\frac{\rho}{n}\Delta_n^{\path}(k+1)
+\frac{(k+1)\log^2n}{n\rho}
\right).
\lab{recdeltaP}
\end{align}
\end{lemma}
\begin{proof}
By \cref{l:realisable}, every cd-sequence $\dv\in\dset_{\kstar}$ is realisable. 
%Moreover, \cref{l:edgeprobs} shows that 
%$\max\{\Delta_n^\edge (k^*),\Delta_n^B (k^*)  , \Delta_n^\path (k^*)\} = o(1)$, and thus all the relative errors below are
% $o(1)$ and in particular finite. 
%By definition, we have 
%\begin{align*}
%\P{av}t(\dv)
%&=\Pg{av}t(\dv)\bigl(1+O(\Delta_n^\edge(k))\bigr),\\
%\B{ab}t(\dv)
%&=\Bg{ab}t(\dv)\bigl(1+O(\Delta_n^B(k))\bigr),
%\end{align*}
%and
%$$
%\P{avb}{t*}(\dv)
%=\Pg{avb}{t*}(\dv)\bigl(1+O(\Delta_n^\path(k))\bigr)
%$$
%uniformly over all applicable $a,b\in A$, $v\in V$, $t\in Q$ and
%$\dv\in\dset_k$.
%
%
 By definition, for $\dv\in\dset_{\kstar}$ and all applicable $a,b\in A$, $v\in V$, $t\in Q$ 
\begin{align*}
\P{av}t(\dv)
&=\Pg{av}t(\dv)\bigl(1+O(\Delta_n^\edge(k))\bigr),\\
\B{ab}t(\dv)
&=\Bg{ab}t(\dv)\bigl(1+O(\Delta_n^B(k))\bigr),
\end{align*}
and
$$
\P{avb}{t*}(\dv)
=\Pg{avb}{t*}(\dv)\bigl(1+O(\Delta_n^\path(k))\bigr),
$$
and  \cref{l:edgeprobs} shows that these three relative distances are each uniformly $o(1)$ over all applicable $a,b\in A$, $v\in V$, $t\in Q$ and $\dv\in\dset_k$.

 The definition of $\Pg{av}*$ and the uniform error also
imply that
$$
\P{av}*(\dv)
=\Pg{av}*(\dv)\bigl(1+O(\Delta_n^\edge(k))\bigr)
$$
uniformly over all $a,v$ and $\dv\in\dset_k$. We will also use the fact that
$\Pg{av}*(\dv)$ and every non-zero $\Bg{ab}t(\dv)$ are
$\Theta(\rho/n)$ uniformly for all $a,v,b,t$ and $\ds\in \dset_k$, by \cref{lem:asym:guess}. This implies in particular that neither of the functions $B$ or $\cal B$ is equal to 1 for such values of the parameters. 
Since the sets $\dset_k$ are
nested, each of the three error parameters is non-decreasing in $k$.

We first prove~\eqref{recdeltaE}. Let $0\le k<\kstar$, let
$\dv\in\dset_k$, and suppose that $\P{av}t(\dv)>0$. By
\cref{lem:rel:P}\ref{rel_edge},
\begin{align*}
\P{av}t(\dv)
&=d_{a,t}d_{v,t}
\left(
\sum_{b\in A_t^+(\dv)}d_{b,t}
\frac{1-\B{ba}t(\dv-\ud{av}t)}
     {1-\B{ab}t(\dv-\ud{bv}t)}
\frac{1-\P{bv}*(\dv-\ud{bv}t)}
     {1-\P{av}*(\dv-\ud{av}t)}
\right)^{-1}.
\end{align*}
The cd-sequences occurring on the right belong to $\dset_{k+1}$. Since
$\Pg{av}*$ and $\Bg{ab}t$ are $O(\rho/n)$, replacing the exact
quantities on the right by their approximating formulae gives
\begin{align*}
\P{av}t(\dv)
&=d_{a,t}d_{v,t}
\left(
\sum_{b\in A_t^+(\dv)}d_{b,t}
\frac{1-\Bg{ba}t(\dv-\ud{av}t)}
     {1-\Bg{ab}t(\dv-\ud{bv}t)}
\frac{1-\Pg{bv}*(\dv-\ud{bv}t)}
     {1-\Pg{av}*(\dv-\ud{av}t)}
\right)^{-1}\\
&\qquad\times
\left(
1+O\left(
\frac{\rho}{n}
\bigl(\Delta_n^B(k+1)+\Delta_n^\edge(k+1)\bigr)
\right)
\right)\\
&=\Pg{av}t(\dv)
\left(
1+O\left(
\frac{\rho}{n}
\bigl(\Delta_n^B(k+1)+\Delta_n^\edge(k+1)\bigr)
+\frac{(k+1)^2\log^2n}{n^2}
\right)
\right),
\end{align*}
where the last equality follows from \cref{lem:rel:guess}\ref{rel_Pg_edge}. 
The case $\P{av}t(\dv)=0$ follows from \cref{l:edgeprobs}, and hence this
proves~\eqref{recdeltaE}.

The second part~\eqref{recdeltaB} follows similarly for all $k\ge 0$ from the definition~\eqn{def_bad} of $\B{ab} t$ and \cref{lem:rel:guess}\ref{rel_Bg}. 

Finally, we prove~\eqref{recdeltaP}. Let $a,b\in A$ be distinct,
$v\in V$, $t\in Q$ and $\dv\in\dset_k$. 
The case $\P{avb}{t*}(\dv)=0$ follows from \cref{l:edgeprobs}, so we may
assume that $\P{avb}{t*}(\dv)>0$. 
Summing both sides of the equation in  \cref{lem:rel:P}\ref{rel_path} over $s\in Q$ gives 
\begin{align*}
\P{avb}{t*}(\dv)
&=\sum_{s\in Q}\P{avb}{ts}(\dv)\\
&=\sum_{s\in Q}
\frac{\P{av}t(\dv)}
     {1-\P{av}*(\dv-\ud{av}t)}
\left(
\P{bv}s(\dv-\ud{av}t)
-\P{bva}{s*}(\dv-\ud{av}t)
\right)\\
&=
\frac{\P{av}t(\dv)}
     {1-\P{av}*(\dv-\ud{av}t)}
\left(
\P{bv}*(\dv-\ud{av}t)
- \sum_{s\in Q}\P{bva}{s*}(\dv-\ud{av}t)
\right).
\end{align*}
  Now $\dv\in\dset_{k}$ implies $\dv'=\dv-\ud{av}t \in\dset_{k+1}$, 
and thus
\begin{align*}
\sum_{s\in Q}\P{bva}{s*}(\dv')
&=\sum_{s\in Q}\Pg{bva}{s*}(\dv')
 \left(1+O(\Delta_n^\path(k+1))\right)\\
&=\Pg{bva}{**}(\dv')
 \left(1+O(\Delta_n^\path(k+1))\right),
\end{align*}
by definition of 
$\Delta_n^\path(k+1)$ and of $\Pg{bva}{**}$.
Using this, and replacing the other exact quantities in the preceding expression for
$\P{avb}{t*}(\dv)$ by their guessed approximations therefore gives 
\begin{align*}
\P{avb}{t*}(\dv)
&=
\frac{\Pg{av}t(\dv)}
     {1-\Pg{av}*(\dv')}
\left(
\Pg{bv}*(\dv')
-\Pg{bva}{**}(\dv')
\right)\\
&\qquad\times
\left(
1+O\left(
\Delta_n^\edge(k+1)
+\frac{\rho}{n}\Delta_n^\path(k+1)
\right)
\right), 
\end{align*}
where we use that $\Pg{bv}*(\dv')=\Theta(\rho/n)$ and  
$\Pg{bva}{**}(\dv')=O(\rho^2/n^2)$, by \cref{lem:asym:guess,lem:PgStarStar}.
 \cref{lem:rel:guess}\ref{rel_Pg_path} then implies that 
\begin{align*}
\P{avb}{t*}(\dv)
&=
\Pg{avb}{t*}(\dv) 
\left(
1+O\left(
\Delta_n^\edge(k+1)
+\frac{\rho}{n}\Delta_n^\path(k+1)
\right)
\right) 
+O\left(\frac{d_{a,t}(k+1)\log^2n}{n^3}\right).
\end{align*}
Now by \cref{lem:asym:guess} we have
$\Pg {avb} {t \ast}(\ds)= \Theta(d_{a,t}\rho/n^2) $ (if $d_{v,t}=1$, and otherwise it is 0), which gives~\eqn{recdeltaP}.
\end{proof}

\begin{coro}\lab{lem:rel:B:Bg}
Suppose that $\log^2 n \ll \rho = \bo(n/\log^2 n)$. Then $
\Delta_n^B(0)=O\left(\log^2n/ (n\rho)\right).
$
\end{coro}
\begin{proof}
Let $0\le k \le k^*-2,$ and  let $U_k=\Delta_n^{\edge}(k)+\Delta_n^{\path}(k)$. 
Using~\eqref{recdeltaB} in~\eqref{recdeltaE} yields 
\[ \Delta_n^\edge(k) =O\left(\frac \rho n \Big(\Delta_n^\path(k+1)+\Delta_n^\edge(k+1)\Big)+\frac{(k+1)^2\log^2n}{n^2}\right).\]
Inserting this into~\eqref{recdeltaP} and realising that $\Delta_n^\path(k+1)\le \Delta_n^\path(k+2)$ (by definition and since $\dset_k\se \dset_{k+1}$), we obtain 
\[ 
\Delta_n^\path(k) = O\left(\frac \rho n \Big(\Delta_n^\path(k+2)+\Delta_n^\edge(k+2)\Big)+\frac{(k+2)^2\log^2n}{n^2}+\frac{(k+1)\log^2n}{\rho n}\right)\]
for all $k\ge 0$. 
The above two bounds imply that 
\begin{align*}
U_k &= O\left(\frac \rho n \Big(\Delta_n^\path(k+2)+\Delta_n^\edge(k+2)\Big)+\frac{(k+2)^2\log^2n}{n^2}+\frac{(k+1)\log^2n}{\rho n}\right)\\
&= O\left(\frac \rho n U_{k+2} + \frac{(k+1)\log^2n}{\rho n}\right)\\
& =O\left(\frac {U_{k+2}}{\log^2 n}+ \frac{(k+1)\log^2 n}{\rho n}\right), 
\end{align*}
where we use twice that $\rho = O(n/\log^2 n)$. 

By \cref{l:edgeprobs}, we can start  with $U_k=o(1)$ when $k=k^*-2 =\Theta(\log n)$.  
 Then iterating the recursive bound for $U_k$, we  easily obtain $U_0=O(\log^2 n/\rho n)$. The lemma then follows from~\eqn{recdeltaB}.
\end{proof}

\begin{proof}[Proof of \cref{lem:ratios}]
Let  $a,b\in A$ and $t\in Q$, and let $\ds$ be a cd-sequence   such that 
$\ds-\ud {av} t$,  $\ds-\ud {bv} t \in \dset_0$. Note that the latter implies that $\dg a t, \dg b t \geq 1$.
Recall that the aim is to show 
\begin{align*}
\Ra {ab} t (\ds) = \frac{ \dg a t}{\dg b t}\cdot\frac{ 1-(d_b -1)/n}{1- (d_a -1)/n}
	\left(1+\sum_{i=0}^\istar\frac{\beta_{b,t}^{(i)}(\ds)-\beta_{a,t}^{(i)}(\ds)}{n^{2i+1}}
		+ \bo\left(\frac{\log^2n}{n^2}\right)\right).
\end{align*}
We first note that the assertion trivially holds when $a=b$ since both sides are then equal to 1. Next, assume that $a\neq b$. 
Recall that \cref{lem:ratio:bad} yields 
\begin{align*}
\Ra {ab} t (\ds)=\frac{\dg a t} {\dg b t } \frac{1-\B {ab} t(\ds-\ud {b} t)}{1-\B {ba} t(\ds-\ud {a} t)}.
\end{align*}
Here, we need that $\B {ba} t(\ds-\ud {a} t)\neq 1$ which follows from 
$\B {ba} t = {\Bg {ba}  t}(1+O(\log^2n/n^2)) = O (\rho/n)$, by \cref{lem:rel:B:Bg} and \cref{lem:asym:guess}. Using  these estimates  as well as the versions with $a$ and $b$ swapped, we obtain 
\begin{align*}
\Ra {ab} t (\ds)=
\frac{\dg a t} {\dg b t } \frac{1-\Bg {ab} t(\ds-\ud {b} t)}{1-\Bg {ba} t(\ds-\ud {a} t)} 
\left(1+\bo\left(\frac{\log^2n}{n^2}\right)\right).
\end{align*}
Plugging in the definition of $\mathcal{B}$ in \eqref{guessdefs} yields 
\begin{align}\label{eq:aux297}
\Ra {ab} t (\ds) = 
\frac{\dg a t} {\dg b t } \, \frac{1-(d_b -1)/n}{1-(d_a-1)/n}\,  
\cdot \frac{1-X}{1-Y}
%\mathcal{H}_{ab,q}(\ds) 
\left(1+\bo\left(\frac{\log^2n}{n^2}\right)\right),
\end{align}
where  
\begin{align*}
X&=\sum_{i=0}^{\istar}
\left(
\frac{\alpha_{a,b}^{(i)}(\ds-\ud {b} t)}{n^{2i+2}}
-\frac{\beta_{b,t}^{(i)}(\ds-\ud {b} t)}{n^{2i+1}}
\right), \ 
Y=\sum_{i=0}^{\istar}
\left(
\frac{\alpha_{b,a}^{(i)}(\ds-\ud {a} t)}{n^{2i+2}}
-\frac{\beta_{a,t}^{(i)}(\ds-\ud {a} t)}{n^{2i+1}}
\right).
\end{align*}
We note that both $X$ and $Y$ satisfy $X,Y=O(\log n/n)$, by  \cref{lem:series:alpha:beta:gamma}, and hence
$$ \frac{1-X}{1-Y}=1-X+Y+O(\log^2n/n^2).$$
Using the symmetry of $\alpha$'s given in \eqref{eq:alpha-sym}, and
\eqref{eq:weighted-perturbation}, the contribution from the $\alpha$
terms is $O(\log n/n^2)$. The same perturbation estimate 
$\beta_{b,t}^{(0)}(\ds-\ud {b} t)=\beta_{b,t}^{(0)}(\ds)-1$ and
$\beta_{a,t}^{(0)}(\ds-\ud {a} t)=\beta_{a,t}^{(0)}(\ds)-1$ give
\begin{align*}
-X+Y
&=\sum_{i=0}^{\istar}
\frac{\beta_{b,t}^{(i)}(\ds)-\beta_{a,t}^{(i)}(\ds)}{n^{2i+1}}
+O\left(\frac{\log n}{n^2}\right).
\end{align*}
Substituting this into~\eqref{eq:aux297} proves the lemma.
\end{proof}

%%%%%%%%%%%%%%%%%%%%%%%%%%%%%%%%%%%%%%%%%%%%%%%%%%%%%%%%%%%%%%%%%%%

\section{Proof of the Main Result} \lab{s:mainproof}

In this section, we prove  Theorems~\ref{t:main} and~\ref{t:general}. Recall that  
\[
A=\{a_1,\ldots,a_n\},\qquad V=\{v_1,\ldots,v_n\},
\qquad Q=[\rho],
\]
where $A$ and $V$ are the two vertex classes and $Q$ is the set of
colours. We also recall that $\istar=\lceil\log n\rceil$,  
and that a cd-sequence is  a matrix $\ds=(\dg x q)_{x\in A\cup V, q\in Q}$ of 
nonnegative integers (with rows indexed by the vertices in $A\cup V$).
In this section,   all cd-sequences satisfy $\dg v q = 1$ for all $(v,q)\in V\times Q$. 
With this understanding, we henceforth drop all these elements of the matrix and refer to the cd-sequence  as the matrix $\ds=(\dg a q)_{a\in A,q\in Q}$. This is then exactly the row profile of the corresponding column-Latin rectangles. 
 We also introduce a parameter 
$$\lambda=\rho\log^2n/n$$ 
and note that under the hypothesis of \cref{t:main}, we have $\lambda\to0$.

Recall from \eqref{rel_latin:ratios} that it suffices to estimate
$\NrC(\dv)/\NrC({\bf 1})$ accurately for every
$\dv\in\dsetminus_0$. Any such $\dv$ can be transformed into ${\bf 1}$ by at
most $\rho n$ operations of the form
$-\ud a t+\ud b t$, where $a,b\in A$ and $t\in Q$.  Our plan is to evaluate the telescoping product of ratios $\NrC (\dv') / \NrC (\dv'') $ where $\dv'$ and $\dv''$ are the ``neighbouring" cd-sequences formed by these operations.  
We claim that 
\begin{align}
\frac{\NrC(\dv)}{\NrC(\dv-\ud a t+\ud b t)}
&= 
\frac{(d_{b,t}+1)(1-(d_a-1)/n)}
{d_{a,t}(1-d_b/n)} \nonumber\\ 
&\qquad \times\left(
1-\frac1n+
\sum_{i=0}^{\istar}
\frac{\beta_{a,t}^{(i)}(\dv)-\beta_{b,t}^{(i)}(\dv)}
{n^{2i+1}}
\right)\left(1+ O\Big(\frac{\log^2n}{n^2}\Big)\right).
\lab{eq:adjacent-ratio-section6}
\end{align}
 To obtain this, first apply \cref{lem:ratios} to the intermediate cd-sequence
$\dv'=\dv+\ud b t$ and the ordered pair $(b,a)$, and note that
$\Ra{ba}t(\dv') = \NrC(\dv)/\NrC(\dv-\ud a t+\ud b t).$ 
Moreover, 
$\beta_{a,t}^{(0)}(\dv')=\beta_{a,t}^{(0)}(\dv)$ and
$\beta_{b,t}^{(0)}(\dv')=\beta_{b,t}^{(0)}(\dv)+1$, which produces the
 $-1/n$ term, while \eqref{eq:weighted-perturbation} allows us to replace
$\dv'$ by $\dv$ in the remaining $\beta$-terms.

 The quantity in \eqref{eq:adjacent-ratio-section6} is the
  ``adjacent ratio"   in the probability model $\Lat{n,\rho}$ defined in Definition~\ref{def_ds}. Our next aim is to introduce  $\M(n,\rho)$, which is a  model for random sequences that approximates $\Lat{n,\rho}$ but is simpler  to analyse. Its adjacent ratio will be the first factor in the right hand side of~\eqn{eq:adjacent-ratio-section6}.

\subsection{Probability models}
We first define a  particular joint  multinomial model $\M_0(n,\rho)$. Generate
$\dsr=(D_{a,q})_{a\in A,q\in Q}$ by taking, independently for each $a\in A$,
\begin{align}
(D_{a,1},\ldots,D_{a,\rho}, X)
\inprob
\operatorname{Multi}\left(
n;\frac1n,\ldots,\frac1n,1-\frac\rho n
\right) 
\lab{multi-a}
\end{align}
(and ignoring $X$).
We then define $\dsr\inprob\M(n,\rho)$ by conditioning
$\dsr\inprob\M_0(n,\rho)$ on the event $\dsr\in\D$, that is, on
\bel{condition}
\sum_{a\in A}D_{a,q}=n
\qquad\text{for every }q\in Q.
\ee
We stress that the underlying set of $\M(n,\rho)$ is precisely $\D$. 
We write $\Prob_0$ and $\Prob$ for probabilities in $\M_0(n,\rho)$ and
$\M(n,\rho)$, respectively.
\begin{lemma}\label{lem:multi:ratio}
Let $a,b\in A$ be distinct and let $t\in Q$. If both $\dv$ and
$\dv-\ud a t+\ud b t$ belong to the support of $\M(n,\rho)$, then
\begin{align*}
\frac{\Prob(\dsr=\dv)}
{\Prob(\dsr=\dv-\ud a t+\ud b t)}
=
\frac{(d_{b,t}+1)(1-(d_a-1)/n)}
{d_{a,t}(1-d_b/n)}.
\end{align*}
\end{lemma}

\begin{proof}
For $a\in A$, write  
$ \dv|_{(a,\cdot)}=(d_{a,1},\ldots,d_{a,\rho})$. 
Using in the second step the fact that the vectors $\dsr_c$  are all mutually independent in $\M_0$  for $c\in A$, we get 
\begin{align*}
\frac{\Prob(\dsr=\dv)}
{\Prob(\dsr=\dv-\ud a t+\ud b t)}
&=
\frac{\Prob_0(\dsr=\dv)}
{\Prob_0(\dsr=\dv-\ud a t+\ud b t)}\\
&=
\frac{
\Prob_0(\dsr|_{(a,\cdot)}=\dv|_{(a,\cdot)})
\Prob_0(\dsr|_b=\dv|_b)}
{
\Prob_0(\dsr|_{(a,\cdot)}=\dv|_{(a,\cdot)}-\ud a t)
\Prob_0(\dsr|_b=\dv|_b+\ud b t)}.
\end{align*}
Substitution of the multinomial probabilities from \eqref{multi-a} gives the
assertion.
\end{proof}

We will also need the probability of a given degree sequence.

\begin{lemma}\lab{lem:Multi:Prob1}
For $\dsr\inprob\M(n,\rho)$ and $\dv\in\dset$,
\begin{align*}
\Prob(\dsr=\dv) = 
\frac{(n!)^{n+\rho}}
{\ff{n^2}{\rho n}
 \displaystyle\prod_{a\in A}(n-d_a)!
 \prod_{a\in A,\,t\in Q}d_{a,t}!}.
\end{align*}
In particular, 
\begin{align*}
\Prob(\dsr={\bf 1})
=\frac{\ff n\rho^n\,(n!)^\rho}{\ff{n^2}{\rho n}}.
\end{align*}
\end{lemma}

\begin{proof}
 Since $\dv\in\D$,
\[
\Prob(\dsr=\dv)
=\frac{\Prob_0(\dsr=\dv)}{\Prob_0(\dsr\in\D)}.
\]
The row vectors  $\dsr|_{(a,\cdot)}$ for various $a$ are independent in $\mathcal{M}_0$, and each row has the multinomial distribution specified in~\eqref{multi-a}. Therefore, 
\begin{align}
\Prob_0(\dsr=\dv)
&=
\prod_{a\in A}
\frac{n!}{(n-d_a)!\prod_{t\in Q}d_{a,t}!}
\left(\frac1n\right)^{d_a}
\left(1-\frac{\rho}{n}\right)^{n-d_a}
\nonumber\\
&=
\frac{(n!)^n}
{\displaystyle\prod_{a\in A}(n-d_a)!
 \prod_{a\in A,\,t\in Q}d_{a,t}!}
n^{-\rho n}
\left(1-\frac{\rho}{n}\right)^{n^2-\rho n},
\lab{eq:probM0d}
\end{align}
where we used $\sum_a d_a = \rho n$, since $\dv\in \dset$.  
 
The cd-sequence $\dsr$ is determined by $n^2$ independent trials, each of which
returns colour $q$ with probability $1/n$  for every $q\in Q$, and a null
outcome with probability $1-\rho/n$. Hence,  the probability that~\eqn{condition} is satisfied is the multinomial coefficient 
\begin{align*}
\Prob_0(\dsr\in\D)
=
\frac{(n^2)!}{(n!)^\rho(n^2-\rho n)!}
\left(\frac1n\right)^{\rho n}
\left(1-\frac\rho n\right)^{n^2-\rho n}.
\end{align*}
Taking the ratio proves the  first assertion, and setting all $d_{a,t} =1$, and thus $d_a = \rho$, proves the second. 
\end{proof}

\subsection{Canonical transformation sequence}

We next define a canonical sequence of degree switches that transforms any
$\dv\in\D$ into the all-1's cd-sequence ${\bf 1}$. Its length is the \emph{excess degree}
\[
\ell(\dv)
:=
\sum_{(a,t)\in A\times Q:\,d_{a,t}>1}(d_{a,t}-1).
\]

\begin{defn}\label{def:ct}
Let $\dv\in\D$ and write $\ell=\ell(\dv)$. The \emph{canonical
transformation sequence} of $\dv$, denoted by
$\ct(\dv)=(\dv^{(j)})_{0\le j\le\ell}$, is defined as follows. Set
$\dv^{(0)}=\dv$. For $0\le j<\ell$, let $t_j$ be the smallest colour for
which $d^{(j)}_{x,t_j}\ge2$ for some $x\in A$, let $x_j$ be the smallest  vertex such that $d^{(j)}_{x,t_j}\ge2$, and let $y_j$ be the smallest vertex for which
$d^{(j)}_{y_j,t_j}=0$. Then set
\[
\dv^{(j+1)}
=\dv^{(j)}-\ud{x_j}{t_j}+\ud{y_j}{t_j}.
\]
We call $x_j$ and $y_j$ the \emph{from} and \emph{to} vertices,
respectively, and $t_j$ the \emph{active colour} at step~$j$.
\end{defn}

We will sometimes view $\ct(\dv)$ as a set, by writing $\dv'\in\ct(\dv)$ to mean that $\dv'$ is one of the components of $\ct(\dv)$. 

For each colour, the sum of the colour degrees is $n$. Consequently, its total
excess above $1$ equals the number of zero entries. It follows that every step
in the definition is possible, that $\ell\le\rho n$, and that
$\dv^{(\ell)}={\bf 1}$.

We now show that a canonical sequence beginning in $\dsetminus_0$ remains in
the larger set $\dsetplus_0$, so that \cref{lem:ratios} applies at every step.
Recall the tails of the colour-degree discrepancies $T_{a,q}$ from \eqref{eq:ColourTails}.

\begin{lemma}\lab{l:staynice}
Assume that $\rho>\log n$. Let $\dv\in\dsetminus_0$, and let
$\dv'\in\ct(\dv)$. Then $\dv'\in\dsetplus_0$. More precisely, for every
$a\in A$ and $q\in Q$, 
\[
d'_{a,q}\le3\log n,
\qquad
|d'_a-\rho|\le9\sqrt{\rho\log n}.
\]
\end{lemma}
\begin{proof}
The assertion is immediate if $\dv'={\bf 1}$, so suppose that $t$ is the
active colour of~$\dv'$. It follows from the definition of $\ct(\dv)$ that for all $a\in A$, we have that $d'_{a,q}=1$ when $q<t$, that $d'_{a,q}=d_{a,q}$ when $q>t$, and that $d'_{a,t}$ lies between $d_{a,t}$ and $1$. Thus
$$
\min\{1,d_{a,q}\}\le d'_{a,q}\le\max\{1,d_{a,q}\}
$$
for all $a$ and $q$, which gives $d'_{a,q}\le3\log n$.
Furthermore, 
$$ d'_a - \rho = \sum_{q\in Q} (d'_{a,q}-1) = (d'_{a,t}-1) + \sum_{q=t+1}^\rho (d_{a,q}-1) = (d'_{a,t}-1) + T_{a,q+1}(\dv),$$
where for convenience, we set $T_{a,\rho+1}(\dv) = 0$. 
Since $\dv\in\dsetminus_0$ and $\rho>\log n$,
\[
|d'_a-\rho|
\le3\log n+6\sqrt{\rho\log n}
\le9\sqrt{\rho\log n}.
\]
This proves that $\dv'\in\dsetplus_0$.
\end{proof}

\subsection{Proof of Theorems \ref{t:main} and \ref{t:general}} \lab{s:Proof}

For $\dv\in\D$, with canonical transformation sequence
$\ct(\dv)=(\dv^{(j)})_{0\le j\le\ell}$ where $\ell=\ell(\dv)$, define
\begin{align}
H(\dv)
=
\prod_{j=0}^{\ell-1}
\left(
1-\frac1n+
\sum_{i=0}^{\istar}
\frac{
\beta_{x_j,t_j}^{(i)}(\dv^{(j)})
-\beta_{y_j,t_j}^{(i)}(\dv^{(j)})}
{n^{2i+1}}
\right).
\lab{Hdef}
\end{align}
The main probabilistic estimate is the following.

\begin{lemma}\lab{lem:H-expec}
Suppose that $\log^2n=o(\rho)$ and $\lambda=\rho\log^2n/n\to0$.   If
$\dsr\inprob\M(n,\rho)$, then
\[
\E\left[H(\dsr)\Ind_{\{\dsr\in\dsetminus_0\}}\right]
=e^{\rho/2}
\left(1+O\left(\sqrt{\lambda\log(1/\lambda)}\right)\right).
\]
\end{lemma}
We first show how this lemma implies  the two main theorems.

\begin{proof}[Proof of Theorems \ref{t:main} and \ref{t:general}]
Recall that $\NrC({\bf 1})$ is the number of Latin rectangles with $\rho$ rows
and $n$ columns and that, by \eqref{rel_latin:ratios},
\begin{align}
\NrC({\bf 1})
=
\frac{\ff n\rho^n}
{\displaystyle\sum_{\dv\in\dsetminus_0}
\NrC(\dv)/\NrC({\bf 1})}
\left(1+O(n^{-4})\right).
\lab{eq:Rof1}
\end{align}
Fix $\dv\in\dsetminus_0$. By \cref{l:staynice}, every member of
$\ct(\dv)$ lies in $\dsetplus_0$. Therefore, \eqref{eq:adjacent-ratio-section6} and
\cref{lem:multi:ratio} give
\begin{align}\label{eq:toReferToForGeneral}
\frac{\NrC(\dv)}{\NrC({\bf 1})}
&=
\prod_{j=0}^{\ell(\dv)-1}
\frac{\NrC(\dv^{(j)})}{\NrC(\dv^{(j+1)})}\nonumber \\
&=
\frac{\Prob(\dsr=\dv)}{\Prob(\dsr={\bf 1})}
H(\dv)\left(1+O(\rho \log^2 n / n)\right).
\end{align}
Here we used $\ell(\dv)\le\rho n$; the bounds from~\eqn{betabound} and \cref{l:staynice} also show that every factor in \eqref{Hdef} is
$1+O(\log n/n)$, so the errors may be multiplied in this way.
Consequently,
\begin{align}
\sum_{\dv\in\dsetminus_0}
\frac{\NrC(\dv)}{\NrC({\bf 1})}
&=
\frac{
\E\left[H(\dsr)\Ind_{\{\dsr\in\dsetminus_0\}}\right]}
{\Prob(\dsr={\bf 1})}
\left(1+O(\rho \log^2 n/n)\right).
\lab{aux007}
\end{align}
Substituting \eqref{aux007} into \eqref{eq:Rof1}, and then applying
\cref{lem:Multi:Prob1,lem:H-expec}, yields 
\begin{align}\label{eq:toReferToAsWell}
\NrC({\bf 1})
&=
\frac{\ff n\rho^n\Prob(\dsr={\bf 1})}
{\E\left[H(\dsr)\Ind_{\{\dsr\in\dsetminus_0\}}\right]}
\left(1+O( \rho \log^2 n/n)\right)\\
&=
\left(\frac{n!}{\sqrt e}\right)^\rho
\frac{\ff n\rho^{2n}}{\ff{n^2}{\rho n}}
\left(
1+O\left( \lambda+\sqrt{\lambda\log(1/\lambda)}
\right)
\right),\nonumber
\end{align}
 which proves  \cref{t:main}.

The estimate of the number of column-Latin rectangles with row profile $\ds$ in \cref{t:general} now follows by combining~\eqref{eq:toReferToForGeneral} and~\eqref{eq:toReferToAsWell} to obtain  
\begin{align*}
\NrC(\dv) &= \frac{(n)_{\rho}^n\, \Prob(\dsr=\dv) }
	{\E\left[H(\dsr)\Ind_{\{\dsr\in\dsetminus_0\}}\right]} \, 
	H(\dv) 
	\left(1+O( \rho \log^2 n/n)\right)\\ 
&= \frac{(n!)^{2n+\rho}\, H(\dv) 
	\left(1+O( \lambda+\rho \log^2 n/n)\right)}{e^{\rho/2} (n^2)_{\rho n} (n-\rho)!^n 
	 \prod_{a\in A}\Big( (n-d_a)! \prod_{ t\in Q} d_{a,t}! \Big)}, 
\end{align*}
where the last step uses  Lemmas \ref{lem:Multi:Prob1} and \ref{lem:H-expec}.

To deduce the last claim in \cref{t:general}, recall that (see the comment after \cref{def_ds}) $\Lat{n,\rho}$ corresponds to the space of uniformly random $\rho\times n$ column-Latin rectangles. Thus, the claim follows immediately from \cref{l:D0conc:graphs}.
 \end{proof}

It remains to prove \cref{lem:H-expec}. We first give a  random injection 
representation of $\M(n,\rho)$ that will enable easier analysis via a product space of  random variables. We then  establish concentration for a suitably
truncated logarithm of $H$, and finally determine its expectation.

\subsection{The injection  model for conditional multinomials}
\lab{s:permmodel}

To make the conditional space $\M(n,\rho)$  amenable, we will first introduce an alternative direct model for it. The direct graph model used in the proof of \cref{l:D0conc:graphs} is not sufficient for our most difficult concentration result. (For aficionados of the method,  the problem is that if we use a martingale product-space type theorem for independent variables, the earlier model essentially involves $n$ variables, each one determining all the edges from a vertex in $V$  and hence affecting $\rho$ colour degrees. The new model will involve $\rho n$ variables, each affecting a bounded number of colour degrees. In the present argument, this reduces  the martingale differences and the length of the martingale each by a factor $\rho$, so we can expect errors to be reduced roughly by a factor $\sqrt \rho$.) It is possible to modify the direct graph model along the lines of the idea of the new model, but the new model is cleaner in some ways.

 Recall that  $\Dv\in \M(n,\rho)$  is generated by a sequence of random vectors $(D_{a,t})_{t\in Q}$, which are mutually independent   independent  for each $a\in A$,    conditioned on $\sum_a D_{a,t}=n$ for all $t\in Q$.  Hence, for $\ds\in\dset$,  
\bel{Mprob}
\Prob(\Dv  =\ds)\propto  \prod_{a\in A}{n\choose d_{a,1},\ldots,d_{a,\rho},n-d_a}. 
\ee
We now describe an equivalent way of generating such a random sequence $\Dv$ that will enable easier analysis via a product space of  random variables.

For $a=a_i\in A$, let
\[
A_a=[(i-1)n+1,in]\subseteq[n^2],
\]
and, for $t\in Q$, let
\[
Q_t=[(t-1)n+1,tn]\subseteq[\rho n].
\]
We regard $Q_t$ as a set of  $n$ pebbles of colour $t$ and $A_a$ as  a  ``degree box" corresponding to~$a$. 

Let $\pi:[\rho n]\to[n^2]$ be an injection and define
\[
X_{a,t}(\pi) =|\pi(Q_t)\cap A_a| 
\]
 and 
\[
\dFun(\pi)=(X_{a,t}(\pi))_{a\in A,t\in Q}.
\]
 By these definitions,  $\dFun(\pi)\in\D$.

\begin{lemma}\lab{l:piToDprime}
If $\pi:[\rho n]\to[n^2]$ is an injection chosen uniformly at random, then
$\dFun(\pi)$ has  the same distribution as  $\Dv\inprob \M(n,\rho)$.
\end{lemma}

\begin{proof}
For a fixed $\dv\in\D$, the number of injections $\pi$ for which
$\dFun(\pi)=\dv$ is
\[
(n!)^\rho
\prod_{a\in A}
{n\choose d_{a,1},\ldots,d_{a,\rho},n-d_a},
\]
where for each $a$, the multinomial coefficient chooses the subsets
$\pi(Q_t)\cap A_a$  inside the various degree boxes, while the factor $(n!)^\rho$ assigns the labelled pebbles
to  those  chosen locations.  Comparing with~\eqn{Mprob} gives the lemma.
\end{proof}

We use this equivalence between models to deduce a few immediate properties for $\dsr\inprob \M(n,\rho)$. 
First, note that if a random injection $f:A\to B\supseteq A$ is restricted to the domain $C\subseteq A$, what results is a random injection $C\to B$. We will use this simple observation several times here and in later subsections without special mention. 

%We record two consequences. The second one uses the full definition of
%$\dsetminus_0$, including its colour-tail conditions.
\begin{lemma}\lab{l:ImmediatePropertiesMultinomial}
For $\dsr\inprob\M(n,\rho)$ we have 
\begin{enumerate}[label=(\roman*)]
\item \lab{c:secondmoment}
$\E D_{a,t}^2=2+O(1/n)$ for every $a\in A$ and $t\in Q$;
\item \lab{l:D0cond:perms}
if $\rho>\log n$, then
$\Pr(\Dv\in\dsetminus_0)=1-o(n^{-2})$.
\end{enumerate}
\end{lemma}

\begin{proof}
By \cref{l:piToDprime}, $D_{a,t}$ is hypergeometric with population size
$n^2$, $n$ marked points, and sample size $n$. Hence
\[
\E D_{a,t}=1,
\qquad
\operatorname{Var}(D_{a,t})=\frac{n-1}{n+1},
\]
which proves \ref{c:secondmoment}.

For \ref{l:D0cond:perms}, the same hypergeometric description and \eqref{chernoff} give,
uniformly over $a\in A$ and $t\in Q$,
\[
\Pr(D_{a,t}>3\log n)=o(n^{-5}).
\]
For $a\in A$ and $t\in Q$, set
\[
Y_{a,t}=\sum_{r=t}^{\rho}D_{a,r}.
\]
Then $Y_{a,t}$ is hypergeometric with mean $\rho-t+1$, and
\[
T_{a,t}(\Dv)=Y_{a,t}-(\rho-t+1).
\]
Applying \eqref{chernoff} with
$x=6\sqrt{\rho\log n}$, and using $\rho>\log n$, gives
\[
\Pr\left(|T_{a,t}(\Dv)|>6\sqrt{\rho\log n}\right)
\le2n^{-6}.
\]
A union bound over the fewer than $2n^2$ choices involved in the two types of
condition proves~\ref{l:D0cond:perms}.
\end{proof}

\subsection{Concentration of functions of  random injections}

We first recall a convenient construction of a uniformly random injection using independent random variables, called the Fisher-Yates shuffle.
Let $S\subseteq[N]$, with $|S|=s$. After relabelling, we may take $S=[s]$.
A function $\tau:[s]\to[N]$ is called \emph{superidentity} if
$\tau(i)\ge i$ for every $i\in[s]$. Starting with the identity permutation,
successively apply the transpositions $(i,\tau(i))$, for $1\le i\le s$, and
then restrict the resulting permutation to $[s]$. Denote the resulting
injection by $\ttau$.
 
\begin{lemma}\lab{l:tauToTilde}
If $\tau$ is chosen uniformly from the set of superidentity functions
$[s]\to[N]$, then $\ttau$ is a uniformly random injection $[s]\to[N]$.
\end{lemma}

\begin{proof}
This follows immediately by induction on $s$.
\end{proof}

We use the following general result on concentration of functions of random injections. We are not aware of its explicit statement anywhere, though it is implied for example in the discussion in~\cite{McD} at and around Example 7.3.  The proof we give here is simpler  in the sense that we use only a product space of {\em independent} random variables.

\begin{prop}\lab{p:partials}
For an integer $N$, let $\Pi$ be the set of injections $S\to[N]$, where $S\subseteq[N]$.
Suppose that $C_0>0$ is such that $f:\Pi\to\R$ satisfies
$$
|f(\pi)-f(\pi')|\le C_0
$$
whenever $\pi'$ can be obtained by post-multiplying  $\pi$ by a permutation with at least $N-3$ fixed points. 
Then for every $\phi>0$, if $\pi$ is uniformly random in $\Pi$, 
$$
\Pr\bigl(|f(\pi)-\E f(\pi)|\ge\phi\bigr)
\le
2\exp\left(-\frac{2\phi^2}{|S|C_0^2}\right).
$$
Moreover, the same conclusion holds if the hypothesis is replaced by
$|f(\pi)-f(\pi')|\le C_0/2$ whenever $\pi'$ is obtained by post-multiplying $\pi$ by a
transposition.
\end{prop}

\begin{proof}
Let  $s=|S|$. Without loss of generality, we may assume that $S=[s]$. From \cref{l:tauToTilde}, we may take $\pi$ to be $\ttau$, where $\tau:S\to [N]$ is a uniformly random superidentity function. Then $(\tau(1),\ldots,\tau(s))$  is   distributed uniformly at random in $ \prod_{i=1}^{s}([N]\setminus[i-1])$, i.e.\ a product space of $s$ independent random variables. With this setting, we can use
  McDiarmid's   well-known concentration inequality~\cite[Lemma 1.2]{McD}. This asserts sharp concentration of $g(\tau)$ in terms of  the maximum absolute difference   $|g(\tau_1)) -  g(\tau_2)|$ for two functions $\tau_1$ and $\tau_2$ differing only at one value, i.e.\ where some $i$ exists such that  $\tau_1(j)=\tau_2(j)$ for all $j\ne i$. Note that in this case, $\ttau_1 $ and $\ttau_2 $ satisfy the condition required of $\pi$ and $\pi'$ in the hypothesis, since permuting $i$, $\tau_1(i)$ and $\tau_2(i)$  before   applying a permutation $\sigma$ is equivalent to permuting the images of those elements afterwards. Hence, setting $g(\tau)=f(\ttau)$, we have $|g(\tau_1)-g(\tau_2)|\le  C_0$  by the theorem's hypothesis, and McDiarmid's inequality gives the main statement of the theorem directly.

The final statement then follows as well, because any permutation of three elements can be written using at most two transpositions.
\end{proof}

\subsection{Concentration in $\M(n,\rho)$}

Call $\dv,\dv'\in\D$ \emph{permutation neighbours} if there are distinct
vertices $a,b\in A$ and a colour $t\in Q$ such that
\[
d'_{a,t}=d_{a,t}\pm1,
\qquad
d'_{b,t}=d_{b,t}\mp1,
\]
and, possibly, a second colour $s\in Q\setminus\{t\}$ for which
\[
d'_{a,s}=d_{a,s}\mp1,
\qquad
d'_{b,s}=d_{b,s}\pm1,
\]
with all other entries unchanged. (Here by $x\pm 1$ we mean either $x+1$ or $x-1$, and $y\mp 1$ in the same display means the corresponding opposite choice.) 

For $t\in Q$, write
\[
 \dv|_{(\cdot,t)}  =(d_{a,t})_{a\in A},
\]
which we call the {\em $t$-colour profile}.

\begin{coro}\lab{c:partials}
Suppose that $g:\D\to\R$ satisfies
$|g(\dv)-g(\dv')|\le C_0$ whenever $\dv$ and $\dv'$ are permutation
neighbours, and let $\Dv\inprob\M(n,\rho)$.
\begin{enumerate}[label=(\roman*)]
\item \lab{c:1} For every $\phi>0$,
\[
\Pr\bigl(|g(\Dv)-\E g(\Dv)|\ge\phi\bigr)
\le2\exp\left(-\frac{\phi^2}{2\rho nC_0^2}\right).
\]

\item \lab{c:2}If $g(\dv)$ is determined by $\dv|_{(\cdot,r)}$ for some $r\in Q$, then for every $\phi>0$, 
\[
\Pr\bigl(|g(\Dv)-\E g(\Dv)|\ge\phi\bigr)
\le2\exp\left(-\frac{\phi^2}{2nC_0^2}\right).
\]

\item \lab{c:3} Let $R\subseteq Q$ be non-empty, let $t\in Q\setminus R$, and suppose that
$g(\dv)$ is determined by
$(d_{a,r})_{a\in A,\,r\in R\cup\{t\}}$. Then, for every feasible  $t$-colour  profile
$\dv|_{(\cdot,t)}$,
\begin{align*}
&\Pr\Big(
\left|g(\Dv)-
\E\left[g(\Dv)\mid\Dv|_{(\cdot,t)}=\dv|_{(\cdot,t)}\right]
\right|\ge\phi
\ \Big|\ 
\Dv|_{(\cdot,t)}=\dv|_{(\cdot,t)}
\Big)
\\
&\qquad\qquad\le
2\exp\left(-\frac{\phi^2}{2n|R|C_0^2}\right).
\end{align*}
\end{enumerate}
\end{coro}

\begin{proof}
By \cref{l:piToDprime}, we may write $\Dv=\dFun(\pi)$ for a uniformly random
injection $\pi:[\rho n]\to[n^2]$.  Post-multiplying $\pi$ by a transposition
    either leaves $\dFun(\pi)$ unchanged (when the transposition swaps two numbers that are not in the image of $\pi$, or two numbers in $\pi(Q_t)$ for the same $t\in Q$) or changes it to a permutation
neighbour. (The case that only one colour is involved arises when  the transposition affects    just one number not in the image of $\pi$.)   Thus, by hypothesis, if $\pi'$ comes  from $\pi$ via a transposition, $| g(\dFun(\pi))-g(\dFun(\pi'))| \le   C_0$. With this observation in mind, for each part of the corollary  we will apply the final conclusion of \cref{p:partials}   with $f(\pi')=g(\dFun(\pi'))$ for an injection $\pi'$, and with $C_0$ replaced by $C_0/2$.

To obtain (i), take $S=[\rho n]$ and $f(\pi)=g(\dFun(\pi))$.
 To obtain (ii),  let $S=Q_r$ and apply the proposition with $\pi$ redefined as the restriction of $\pi$ to $Q_r$. This is a
uniformly random injection of $Q_r$, where $|Q_r|=n$, into $[n^2]$.

For (iii), let $\dv|_{(\cdot,t)}$ be a feasible profile and note that $\pi(Q_t)$ determines $\dv|_{(\cdot,t)}$. Fix $U\subseteq [n^2]$ such that  $\Dv|_{(\cdot,t)}=\dv|_{(\cdot,t)}$ whenever $\pi(Q_t)=U$.
 Conditional on $\pi(Q_t)=U$, the restriction of $\pi$ to
$S:=\bigcup_{r\in R}Q_r$ is a uniformly random injection into
$[n^2]\setminus U$.
With $\pi$ redefined as this restriction, applying the proposition with $|S|=n|R|$ gives the result of (iii) under the additional condition $\pi(Q_t)=U$. The conclusion of (iii) now follows by applying the law of total probability for all choices of $U$.\end{proof}

\subsection{Approximating $\log H$}

It is inconvenient that for $f(\dv)=H(\dv)$ or $f(\dv)=\log H(\dv)$ the appropriate constant $C_0$ must be too large for our purposes, due amongst other things to cases of $\dv\notin \dset_0$ where some of the colour degrees are very large. 
%However, just like the probability space $\Lat{n,\rho}$ treated in \cref{l:D0conc:graphs}, 
 We have already seen in   \cref{l:ImmediatePropertiesMultinomial} that~$\dsetminus_0$ has probability very close to~1 in $\M(n,\rho)$. 
%, and we will show this next. 
%(Indeed, we need a quite accurate estimate of this probability   in order to estimate   $\E H$.)  
Hence, these annoying  cases of~$\dv$, that would cause $C_0$ to be large, are rare. In such a situation, a common way to proceed is to use the ``method of typical bounded differences'' (see Warnke~\cite{Lutz} for example), where the annoying cases are dealt with separately using a larger bound on their differences. Instead, since we are only interested in the value of $H$ on the ``good'' set $\dsetminus_0$, we find it easier and better (in terms of the resulting large deviation bound) to modify the function $H$ to one that is so well behaved outside $\dsetminus_0$ that a  suitable small bound holds uniformly.

For $\dv\in\D$, define
\begin{align}
L(\dv)
=
-\frac{\ell(\dv)}n
+\sum_{j=0}^{\ell(\dv)-1}
\sum_{i=0}^{\istar}
\frac{
\beta_{x_j,t_j}^{(i)}(\dv^{(j)})
-\beta_{y_j,t_j}^{(i)}(\dv^{(j)})}
{n^{2i+1}},
\lab{Ldef}
\end{align}
where $\ct(\dv) = (\dv^{(0)},\ldots,\dv^{(\ell)})$ is the canonical transformation sequence of $\dv$, with the corresponding variables $ x_j$, $t_j$ and $y_j$.
 Note that $L$ arises from the definition~\eqn{Hdef} of $H$ by taking a  first-order approximation of each term in $\log H$.    To obtain a function  related to $L$ but with a convenient uniform  bound on its differences  even for $\dv\notin\dsetminus_0$, as needed for \cref{c:partials}, set
$$
\td_{a,q}=\min\{d_{a,q},\lfloor 3\log n\rfloor\},
\qquad
\tdv=(\td_{a,q})_{a\in A,q\in Q},
$$
and define
$$
\tbeta_{a,q}^{(i)}(\dv)
=
\min\left\{
\beta_{a,q}^{(i)}(\tdv),
3(5\rho n)^i\log n
\right\}.
$$
Finally, let
\begin{align}
\Ltilde(\dv)
=
-\frac{\ell(\dv)}n
+\sum_{j=0}^{\ell(\dv)-1}
\sum_{i=0}^{\istar}
\frac{
\tbeta_{x_j,t_j}^{(i)}(\dv^{(j)})
-\tbeta_{y_j,t_j}^{(i)}(\dv^{(j)})}
{n^{2i+1}}.
\lab{Lstardef}
\end{align}
 Note that $\wtdvp$ is the result of applying the above truncation adjustment to  $\dv'$,  i.e.\ $\wtdvp= \tilde {\bf f}$ where ${\bf f}=\dv'$, and similarly with its coordinates $\wtdp$.  We have no need to consider $(\tilde \dv)'$.

We first observe that $L$ and $\Ltilde$ agree on $\dsetminus_0$.

\begin{rem}\lab{r:betatilde}
Assume that $\log n = o(\rho)$. If $\dv\in\dsetminus_0$ and $\dv'\in\ct(\dv)$, then
$\wtdvp=\dv'$ by \cref{l:staynice}. Moreover, for all sufficiently large
$n$, that lemma gives $d'_a\le2\rho$, and hence~\eqn{betabound}  gives
\[
\beta_{a,q}^{(i)}(\dv') 
\le3(2\rho n)^i\log n.
\]
Thus no truncation is active along $\ct(\dv)$, and thus 
\[
\Ltilde(\dv)=L(\dv)
\qquad\text{for every }\dv\in\dsetminus_0.
\]
\end{rem}

The aim of this section is to establish  sharp concentration of $\Ltilde(\dv)$. 

\begin{lemma}\lab{l:Lstarconc}
Suppose that $\rho=o(n/\log^2n)$. There is an absolute constant
$C_1>0$ such that for every $\phi>0$ and $\dsr\inprob\M(n,\rho)$, 
\[
\Pr\left(
|\Ltilde(\Dv)-\E\Ltilde(\Dv)|\ge\phi
\right)
\le
2\exp\big(
- \phi^2n / (2C_1^2\rho\log^2n)
\big).
\]
\end{lemma}

Before proving this lemma we need to bound the possible change in   $\beta(\dv)$ when the degree sequence $\dv$ is altered slightly.%
\begin{lemma}\lab{l:betadiffs}
Let $i\ge 1$ and   $c\in A$. Assume that $\dv,\dv'\in\D$ with  $|| \dv-\dv'||_1 =O(1)$, and $d_{c,t}=   d'_{c,t}$ for all $t\in Q$. Then for all   $r\in Q$,
$$
 |\beta_{c,r}^{(i)}(\tdv) - \beta_{c,r}^{(i)}(\wtdvp)| =O\big((\rho n)^{i-1}(3 \log n)^{2i}\big)\Big(i +\rho\sum_{c_i\in A}(d_{c_i,r}- d'_{c_i,r})\Big).
$$ 
 \end{lemma} 
 \begin{proof} By the triangle inequality, without loss of generality  we may  assume that $\dv'=\dv\pm \ud a t$   for some given $a\in A$ and $t\in Q$, where $a\ne c$.
 Note that~\eqn{altbeta} can be rewritten as
\bel{betaexpanded}
\beta_{c,r}^{(i)}(\tdv) = 
	\sum_{c_1,\ldots,c_i\in A}\ 
	\sum_{r_1,\ldots,r_i\in Q}
	\td_{c,r_1} \td_{c_i,r}
	\prod_{m=1}^i  \td_{c_m,r_m}
	\prod_{m=1}^{i-1} \td_{c_m,r_{m+1}}.
\ee 
Any summands that do not contain $\td_{a,t}$ as a factor will cancel in taking the difference $\beta_{c,r}^{(i)}(\tdv) - \beta_{c,r}^{(i)}(\wtdvp)$. We call each pair $(c_m,r_m)$ and $(c_m,r_{m+1})$ in the two product functions  an {\em internal pair}.  
A given   $(a,t)$ can have  at most $ (2i-1)  (\rho n)^{i-1}$ occurrences as an internal pair among the summands  in~\eqn{betaexpanded}, since there are $(2i-1)$ factors in each summand  relating to internal pairs, and specifying $(a,t)$ as a given internal pair determines one of $c_1,\ldots, c_i$ and one of $r_1,\ldots, r_i$. 
 Since  $(c,r_1)\ne (a,t)$  (because  $a\ne c$), the only other summands that contribute to $\beta_{c,r}^{(i)}(\tdv) - \beta_{c,r}^{(i)}(\wtdvp)$ are those with $\td_{c_i,r}\ne \wtdp_{c_i,r}$. This requires  $d_{c_i,r}\ne d'_{c_i,r}$ and hence $c_i=a$, which leaves $ \rho ^in^{i-1}$ choices of the other summands in~\eqn{betaexpanded}. The lemma now follows from the fact that adding $\pm 1$ to any one factor $d_{c,r}$  in any of the summands    alters the value of  the summand  by at most  $(3\log n)^{2i}$ since, by truncation, $||\tdv||_\infty \le 3 \log n$.  
\end{proof}

\begin{proof}[Proof of \cref{l:Lstarconc}]
To use \cref{c:partials}, we need to bound $|\Ltilde(\dv)-\Ltilde(\dv')|$ for  two permutation neighbours $\dv$ and $\dv'$. 
 It suffices to consider the case that 
there are two vertices $a$ and $b$ and a colour $t$ such that $d'_{a,t}=d_{a,t}-1$ and $d'_{b,t}=d_{b,t}+ 1$, and all other colour degrees are equal, and multiplying the bound so obtained by 2 to account for a (possible) second switch in another colour $s$. Without loss of generality, if necessary swapping $\dv$ with $\dv'$, we assume that $a<b$. 
 
To rewrite~\eqn{Lstardef} more conveniently, define  
\bel{Fdefs}
F^{(i)}_1(\dv) = \sum_{j=0}^{ \ell(\dv)  -1}\tbeta_{x_j,t_j}^{(i)}(\dv^{(j)}),\qquad 
F^{(i)}_2(\dv)= \sum_{j=0}^{ \ell(\dv) -1}\tbeta_{y_j,t_j}^{(i)}(\dv^{(j)})
\ee 
 so that 
 \bel{Lstarnew}
 \Ltilde (\dv) =  -\frac{ \ell(\dv)}{n}+ \sum_{k=1}^2\sum_{i=0}^\istar  F^{(i)}_k(\dv)/n^{2i+1}.
\ee
In order to bound $\Ltilde (\dv)-\Ltilde (\dv')$, we will show that uniformly for each $i \le \istar$, and for $k=1$ and 2,
 \bel{Fdiff}
|F^{(i)}_k(\dv)-F^{(i)}_k(\dv')| = 
\left\{
\begin{array}{rl}
O(i(9\rho n \log^2n)^i)& i\ge 1\\ 
O(\log n)& i=0.
\end{array}
\right.
\ee
Note that in these  expressions, 
the canonical sequences of $\dv$ and $\dv'$ differ, and their lengths $\ell$ and $\ell'$ can also differ (but by at most 2). For instance, if  $d_{a,t}>1$ and  $d_{b,t}=0$ then $\dv'$ will require one less ``equalising step'' than $\dv$  to bring the colour degrees all to 1 (since the length of the sequence is the number of colour degrees that are 0). 
The following shows an example  of the transitions in the $t$-colour degrees for two such  permutation-neighbour canonical sequences:    $d_{a,t}^{(j)}$ and   ${d'}_{c,t}^{(j)}$ for $1\le c\le 8$,  in which $d'_{1,t}=d_{1,t}-1$ and $d'_{6,t}=d_{6,t}+1$ (and hence $a=1$ and $b=6$)  with ``from'' and ``to'' vertices marked  by suffixes $f$ and $t$ respectively. 
\vspace{-5mm}
$$
\begin{array}{l l l l l l l l l}
\phantom{ 2_f } &\phantom{ 2_f } & \phantom{ 2_f }& \phantom{ 2_f }& \phantom{ 2_f }& \phantom{ 2_f }& \phantom{ 2_f }& \phantom{ 2_f }& \phantom{ 2_f } \\
\dv:\ &2_f&0_t&1 &0&1&0&2&2\\
 &1 &1 &1&0_t&1&0&2_f&2\\
&1 &1 &1&1&1&0_t&1&2_f\\
& 1 &1 &1&1&1&1&1&1\\
 \\
\dv':\ & 1&0_t&1 &0&1&1&2_f&2\\
& 1 &1 &1&0_t&1&1&1&2_f\\
& 1 &1 &1&1&1&1&1&1\\
\end{array}
$$
  
We consider the expression $|F^{(i)}_1(\dv)-F^{(i)}_1(\dv')|$ first. Note that its value depends   on the ``from'' vertices $x_j$ for $ \dv^{(j)}$ and $x_j'$ for $ \dv'^{(j)}$, whereas the ``to" vertices are irrelevant (as they only appear in $F^{(i)}_2$). We will judiciously delete elements of  the canonical sequences $\ct(\dv)$ and $\ct(\dv')$ slightly, to obtain two sequences $^*\ct(\dv)$ and $^*\ct(\dv')$ of equal length in which the sequences of ``from" vertices become identical. 
Note that  in general, reducing $d_{a,t}$   and increasing $d_{b,t}$, increases the length of the canonical transformation sequence by $-\Ind_{d_{a,t}\ge 2}+ \Ind_{d'_{b,t}\ge 2}$. We will force $^*\ct(\dv)$ and $^*\ct(\dv')$ to have equal lengths by deleting an entry from $ \ct(\dv)$ if $ d_{a,t} \ge 2$ and deleting an entry from $ \ct(\dv')$ if $ d_{b,t} \ge 2$.

If $d_{a,t}\ge 2$, let  $j$ be minimal such that  $x_j=a$ and $t$ is the active colour for $\dv^{(j)}$; then the next step in the canonical transformation is the first one in which the $t$-colour degree of $a$ is reduced, and
$
d^{(j+1)}_{a,t}=d^{(j)}_{a,t}-1= d'^{(j)}_{a,t}.
$
Define a sequence of degree sequences $ \ctstar(\dv)= (^*\dv^{(1)}, ^*\dv^{(2)}\ldots)$ from $\ct(\dv)$ by deleting $\dv^{(j)}$ and shifting the later ones to fill in the gap. That is,   
$$
^*\dv^{(i)} = \left\{
\begin{array}{rl}
  \dv^{(i)} & \mbox{for } 1\le i\le j-1, \\
  \dv^{(i+1)} & \mbox{for }j+1\le  i \le \ell-1.
 \end{array}
 \right.  
 $$
 Simultaneously, make the same delete-and-shift adjustment to the associated sequence defined as the ``from" vertices, to obtain a sequence $(\xstar_j)$, and define the adjusted sequence  $(\tstar_j)$ accordingly. 
 
On the other hand, if $d_{a,t}=1$ (its minimum possible value, since   $d'_{a,t}=d_{a,t}-1$), make no change and set $\ctstar(\dv)=\ct(\dv)$ and $(\xstar_j)=(x_j)$ etc. This vertex $a$ will not be a ``from" vertex for colour $t$.
   
If $d'_{b,t}\ge 2$,  perform a similar adjustment to $\ct(\dv')$  by deleting $\dv'^{(j+1)}$   to obtain the corresponding $\ctstar(\dv')$, and the corresponding deletions to obtain $(\xstar'_j)$  and  $(\tstar'_j)$ from $(x'_j)$   and $(t'_j)$.   If $d_{b,t}=1$  then  $d_{b,t}=0$ and we set $\ctstar(\dv')=\ct(\dv')$ and $(\xstar_j)=(x_j)$ etc. 

 In the example above, these modifications delete  the first sequence from the list in $^*\ct(\dv)$ and leave $^*\ct(\dv')$ unchanged.  As observed above, these deletions ensure that the two sequences $\ctstar(\dv)$ and $\ctstar(\dv')$ will have equal length, which we denote by $\ellstar$. 
Denote the $j$'th   degree sequence  in $\ctstar(\dv)$ by $\dvstar^{(j)}$, and that in $\ctstar(\dv')$ by $\dvstar'^{(j)}$. 

Next observe that  $\xstar'_j=\xstar_j$  for all $j$, because the first time $j$ that  $a$   becomes the ``from" vertex $x_j$ (if ever) with colour $t$ active, that sequence is deleted.   Before that point $d'_{a,t}=d_{a,t}-1$, and afterwards $d'_{a,t}=d_{a,t}$. A similar statement holds for the vertex $b$ in $\ct(\dv)$. From this we see that 
\bel{xandd}
^*x'_j= {^*}x_j,\quad   ^*t'_j= {^*}t_j, \quad \dstar'^{(j)}_{\xstar'_j,\tstar'_j} = \dstar^{(j)}_{\xstar_j,\tstar_j}   
\ee
for all $j$. In view of this and the assumption that $\dv$ and $\dv'$ only differ in colour $t$, we see that   
\bel{onlyt}
\dstar'^{(j)}_{c,r} = \dstar^{(j)}_{c,r} \quad\mbox{for all $c\in A$ and $r\ne t$}.
\ee

We now claim that 
\bel{ddiff}
|| \dvstar^{(j)}-\dvstar'^{(j)}||_1 =O(1)\quad\mbox{uniformly for all $j$}.
\ee
As a consequence of~\eqn{xandd} and~\eqn{onlyt},   the colours other than $t$ make zero contribution to $|| \dvstar^{(j)}-\dvstar'^{(j)}||_1$. The same goes for any vertex $c$ with $d_{c,t}\ge 2$ apart from $a$ and $b$. Also, the contribution from $a$ and $b$ is at most 2 for any $j$.   Vertices $c$ with $d_{c,t}=1$ also contribute nothing, as these colour degrees stay fixed in all these canonical sequences. Finally, the ``to" vertices in each phase have colour degree 0 and are processed in increasing order of index. Changing the degrees of $a$ and $b$ affects at most one of these, and making the delete-and-shift adjustment described above affects only a bounded number (actually at most one) of these.  Now~\eqn{ddiff} follows.

We are   ready to bound the difference $F^{(i)}_1(\dv)- F^{(i)}_1(\dv')$. Since  $^*\ct(\dv)$ contains the same sequences as $\ct(\dv)$ (except for possibly one omission), we have
\bel{Fdiff-form}
F^{(i)}_1(\dv)- F^{(i)}_1(\dv') = \xi + \sum_{j=0}^{\ellstar -1}  
\tbeta_{\xstar_j,\tstar_j}^{(i)}(\dvstar^{(j)})-\tbeta_{\xstar_j,\tstar_j}^{(i)}(\dvstar'^{(j)})  
\ee
where $\xi$ accounts for the terms  in the summation defining $F_1$   in~\eqn{Fdefs} that are absent due to those (possible)  omissions from $\ct(\dv)$ and $\ct(\dv')$. Recalling that $\tbeta_{\xstar_j,\tstar_j}^{(i)} =   (O (  \rho n  ))^i\log n$ by truncation, we have  that
\bel{xibound}
\xi = (O (  \rho n  ))^i\log n.
\ee

For simplicity of notation, we temporarily define  $(c,r)=  (\xstar_j,\tstar_j)$. By definition of $\tbeta$  (and noting that $\tbeta_{c,r}^{(i)}(\dv)= \tbeta_{c,r}^{(i)}(\tdv)$),
 \begin{align*}
 |\tbeta_{c,r}^{(i)}(\dvstar^{(j)})-\tbeta_{c,r}^{(i)}(\dvstarp^{(j)})   |
  \le |\beta_{c,r}^{(i)}(^*\tdv ^{(j)})-\beta_{c,r}^{(i)}(\dvstarp^{(j)})| 
\end{align*}
and we henceforth use this to bound the summand in~\eqn{Fdiff-form}.

First consider $i=0$.  Recalling that
 $
\beta^{(0)}_{c,r}(\hat\dv ) =  \hat d_{c,r} 
$
 for $\hat\dv $ in general, 
we have
$$
\beta_{c,r}^{(0)}(^*\tdv ^{(j)})-\beta_{c,r}^{(0)}(^*\tdv '^{(j)})={^*}\td_{c,r}^{(j)}-{^*}\wtdp^{(j)}_{c,r}=0 
$$
by the last equation in~\eqn{xandd}. Hence the only contribution to~\eqn{Fdiff-form} is from $\xi$, and~\eqn{Fdiff} follows from~\eqn{xibound} for $(i,k)=(0,1)$.

Now consider $i\ge 1$. By~\eqn{xandd},    
$
\dstar'^{(j)}_{c,r} = \dstar^{(j)}_{c,r},
$
so we may apply  Lemma~\ref{l:betadiffs} using~\eqn{ddiff} to obtain
\begin{align}
&|\tbeta_{c,r}^{(i)}(\dvstar^{(j)})-\tbeta_{c,r}^{(i)}(\dvstar'^{(j)})   |
   \nonumber\\ 
&\qquad=O\big((\rho n)^{i-1}(3 \log n)^{2i}\big)\Big(i+ \rho\sum_{c_i\in A}(\dstar^{(j)}_{c_i,r}-\dstar'^{(j)}_{c_i,r})\Big).\lab{betadiffnew}
\end{align}
  We next use this bound in~\eqn{Fdiff-form}. The number of terms in the summation in~\eqn{Fdiff-form} is  $\ellstar\le \ell\le \rho n$. The summation in~\eqn{betadiffnew} is 0 by~\eqn{onlyt}  unless $r (=\tstar_j) = t$, and it is $O(1)$ in any case by~\eqref{ddiff}. Since the $t$-phase of a canonical degree sequence has length at most $n$,  this term contributes to~\eqn{Fdiff-form} for at most $n$  values of $j$. Hence, for $i\ge 1$,
$$
F^{(i)}_1(\dv)- F^{(i)}_1(\dv') = O(i\rho^in^{i }   (3\log n)^{2i}),
$$
which establishes~\eqn{Fdiff} for $i\ge 1$ and hence all cases when $k=1$.

To treat $k=2$, we redefine $^*\ct(\dv)$ and $^*\ct(\dv')$ so that the ``to" vertices line up.   Recall  that   $\dv$ and $\dv'$ only differ (by 1) at their $(a,t)$ and $(b,t)$ entries, and that the sequence of ``to" vertices in $\ct(\dv)$ is simply the sequence of vertices $c$ such that $d_{c,t}=0$. So define  $^*\ct(\dv)$ by deleting the first sequence $\dv^{(j)}$ from $\ct(\dv)$ in which $a$ or $b$ is the ``to" vertex.  Arguing as before, we obtain the analogues of~(\ref{xandd}--\ref{Fdiff-form}) with each $\xstar$ replaced by $\ystar$. 

Of course, the sequences that were removed in the adjustment step contribute $\xi' = O(( \rho n  )^i\log n)$ to $F^{(0)}_2(\dv)- F^{(0)}_2(\dv')$ for each $i$. In the case of $i=0$,     $\tdv_{\ystar_j,\tstar_j}$ is always 0  due to the definition of ``to" vertices, and~\eqn{Fdiff} follows as a result.  For $i\ge 1$, the above argument for $k=1$ applies exactly with the ``from" vertices replaced by the ``to" vertices. In particular, we have $\dstar^{(j)}_{\ystar_j,\tstar_j}= \dstar'^{(j)}_{\ystar'_j,\tstar'_j} $ (and actually in this case, both are 0). In this way,  we determine that  $F^{(i)}_2(\dv)- F^{(i)}_2(\dv')$ satisfies the same bound as $F^{(i)}_1(\dv)- F^{(i)}_1(\dv')$ given in~\eqn{Fdiff} for $i\ge 1$.
 This completes the proof of~\eqn{Fdiff}.

We now conclude via~\eqn{Lstarnew} and using $\rho=o(n/\log^2n)$ that, whenever $\dv$ and $\dv'$ are permutation neighbours,
$$
| \Ltilde (\dv)-\Ltilde (\dv')| = O(\log n / n) + \sum_{i\ge 1} n^{-2i-1}O(i\rho^in^{i }   (3\log n)^{2i}) 
=O(\log n / n).
$$ 
  \cref{c:partials}\ref{c:1} now implies the lemma.
 \end{proof}

\subsection{Proof of \cref{lem:H-expec}: estimating $H$ on $\dset_0$} \lab{s:proof4.5}

As shown in \cref{s:Proof}, our results are all implied once we show \cref{lem:H-expec}.
Our estimate of $\E\left[H(\dsr) \Ind_{\{\dsr\in\dset_0\}}\right]\approx 
\E\left[\exp(L(\dsr)) \Ind_{\{\dsr\in\dset_0\}}\right]$ in that lemma 
relies on the following approximation of the expectation of $\Ltilde$.

\begin{lemma}\lab{c:ELstar} 
%\nkm{I made a note in the intro to define $\ll$. I'm fine with using it in this situation (but prefer to rewrite $a\ll b$ as $a=o(b)$ when single relation is given). agc{Ok.}} 
Suppose that $\log^2n\ll \rho\ll n/\log^2n$. If
$\dsr\inprob\M(n,\rho)$, then
$$
\E \Ltilde (\dsr) = \rho/2 +O(   \rho \log^2n/n).  
$$
\end{lemma}
The proof is technical and needs an extension of the  injection model. 
 So we defer it to the next subsection and prove \cref{lem:H-expec} first, assuming \cref{c:ELstar}.   The strategy of this proof is to show that restricting to $\dsr\in\dset_0$ has negligible effect, and even the influence of taking the exponential is overpowered by the very sharp concentration of $\Ltilde (\dsr)$ shown in the previous section (\cref{l:Lstarconc}). 

\begin{proof}[Proof of \cref{lem:H-expec}]
Recall that $\lambda = \rho\log^2n/n$ and that we assume that $\lambda\to 0$. 
We first show that, uniformly for $\dv\in\dsetminus_0$,
\begin{align}
\log H(\dv)=L(\dv)+O(\lambda).
\lab{l:Lapprox}
\end{align}
Indeed, by \cref{l:staynice}  and~\eqn{betabound}, for every
$\dv'\in\ct(\dv)$, $a,b\in A$, $s,t\in Q$, and
$0\le i_1,i_2\le\istar$,
\begin{align*}
\frac1n\cdot
\frac{\beta_{a,t}^{(i_1)}(\dv')}{n^{2i_1+1}}
&=
O\left(
\frac{(3\rho/n)^{i_1}\log n}{n^{i_1+2}}
\right),\\
\frac{\beta_{a,t}^{(i_1)}(\dv')}{n^{2i_1+1}} \cdot 
\frac{\beta_{b,s}^{(i_2)}(\dv')}{n^{2i_2+1}}
&=
O\left(
\frac{(3\rho/n)^{i_1+i_2}\log^2n}
{n^{i_1+i_2+2}}
\right).
\end{align*}
 Summing the first bound over $i_1\ge 0$ gives $O(n^{-2}\log n)$ since $\rho=o(n)$, and summing the second bound over $i_1, i_2\ge 0$ gives $O(n^{-2}\log^2n)$. Thus, if $X_j$ denotes
the $j$'th factor in \eqref{Hdef}  (definition of $H$), then
\begin{align*}
\log X_j
=
-\frac1n
+\sum_{i=0}^{\istar}
\frac{
\beta_{x_j,t_j}^{(i)}(\dv^{(j)})
-\beta_{y_j,t_j}^{(i)}(\dv^{(j)})}
{n^{2i+1}}
+O(n^{-2}\log^2n).
\end{align*}
Since $\log H(\dv) =\sum_{j=0}^{\ell-1} \log X_j$ and $\ell(\dv)\le\rho n$, equation
\eqref{l:Lapprox} follows from~\eqn{Ldef}. 

 We next examine the left hand side of the main equation in \cref{lem:H-expec}.  Let $\Dv\inprob\M(n,\rho)$. Then by \eqref{l:Lapprox},
\begin{align*}
\E\left[H(\Dv)\Ind_{\{\Dv\in\dsetminus_0\}}\right]
&=
(1+O(\lambda))
\E\left[e^{L(\Dv)}\Ind_{\{\Dv\in\dsetminus_0\}}\right]\\
&=
(1+O(\lambda))
\Pr(\Dv\in\dsetminus_0)
\E\left[e^{L(\Dv)}\mid\Dv\in\dsetminus_0\right]\\
&=
(1+O(\lambda))
\E\left[e^{L(\Dv)}\mid\Dv\in\dsetminus_0\right], 
\end{align*}
where in the last step we used
$\Pr(\Dv\in\dsetminus_0)=1-o(n^{-2})=1+O(\lambda)$, by 
\cref{l:ImmediatePropertiesMultinomial}\ref{l:D0cond:perms}.
Since $\la=O(\sqrt{\lambda\log(1/\lambda))}$, to deduce \cref{lem:H-expec},
it remains to prove 
\begin{align}
\E\left[e^{L(\Dv)}\mid\Dv\in\dsetminus_0\right]
=e^{\rho/2}
\left(1+O\left(\sqrt{\lambda\log(1/\lambda)}\right)\right).
\lab{eq:EexpL}
\end{align}

Let
$\xi=\widehat C\sqrt{\lambda\log(1/\lambda)}$ for a sufficiently large positive constant $\widehat C$, and for simplicity set
$\mu=\E\Ltilde(\Dv)$. Then $\xi=o(1)$,
$\xi^2/\lambda\to\infty$, and $\mu=\rho/2+O(\lambda)=\rho/2+O(\xi)$, by \cref{c:ELstar}.  
Moreover, for all $j\ge 1$, Lemma~\ref{l:Lstarconc} with $\phi=2^{j-1}\xi$ implies that 
$$
\Pr\left(
|\Ltilde(\Dv)-\mu|\ge2^{j-1}\xi
\right)
\le
2\exp\left(-c\, 2^{2j}\xi^2/\lambda \right)
$$
for a suitable absolute constant $c>0$. Since
$\Pr(\Dv\in\dsetminus_0)=1-o(n^{-2})$, the same bound, with the leading
constant $2$ replaced by $3$, holds conditionally on
$\Dv\in\dsetminus_0$ for all sufficiently large $n$.

Partitioning according to the   intervals
$2^{j-1}\xi<|\Ltilde-\mu|\le2^j\xi$ gives
\begin{align*}
\E\left[e^{\Ltilde(\Dv)}\mid\Dv\in\dsetminus_0\right]
&=    e^{\mu+O(\xi)} 
          \pr\big(|\Ltilde(\Dv)-\mu|\le \xi\mid\dsetminus_0 \big)\\
          &\qquad +\sum_{j=1}^\infty
           e^{\mu +O(2^j\xi)}\pr\big(2^{j-1} \xi 
           < |\Ltilde(\Dv)-\mu|\le 2^j\xi\mid\dsetminus_0 \big)\\
& =     e^{\mu}(1+O(\xi))\big(1- 
          O\big( \exp(- 4c \xi^2/\la)\big))\\
          &\qquad +e^{\mu}\sum_{j=1}^\infty
            e^{O(2^j\xi)}\cdot 3 \exp(- c 2^{2j}\xi^2/\la)\\
&=
e^\mu
\big(
1+O\big(\xi + e^{-\Omega(\xi^2/\lambda)}+ 
	\sum_{j=1}^\infty e^{O(2^j\xi +1) - c 2^{2j}\xi^2/\la}\big).
\end{align*}
Since $ \xi^2/\la\to\infty  $, the summation here is $O( e^{-\Omega(\xi^2/ \la )})$, and recalling that $\mu = \rho/2+O(\xi)$ 
we get
 $$
 \E[e^{\Ltilde(\Dv)}\mid\dsetminus_0] =
  e^{\rho/2}\big(1+O(\xi+e^{-\Omega(\xi^2/\la )})  \big).
 $$
Since $\xi=\widehat C\sqrt{-\la\log \la}$ for a sufficiently large positive constant $\widehat C$, the error term becomes $O(\xi+\la)=O(\xi)$. This gives the desired result for $\Ltilde$, and since $L=\Ltilde$ on $\dset_0$ by \cref{r:betatilde}, 
\eqref{eq:EexpL} follows. 
This proves \cref{lem:H-expec}. 
\end{proof}

\subsection{Proof of~\cref{c:ELstar}: the expectation of $\Ltilde$}\lab{s:last}

 As we saw in the previous section, to complete the proof of the main theorems, it is only required to verify~\cref{c:ELstar}, which estimates $\E \Ltilde (\dsr)$ for $\dsr\inprob\M(n,\rho)$.  We first determine the expectation of the  unmodified function $L$, after which it is an easy jump to deduce~\cref{c:ELstar}.

\begin{lemma}\lab{c:EL}
Suppose that $\log^2n\ll \rho\ll n/\log^2n$. If
$\Dv\inprob\M(n,\rho)$, then
$$
\E L(\Dv)
=\rho/2+O\left(\rho\log^2n/n\right).
$$
\end{lemma}
 {Proving \cref{c:EL} requires a rather intricate analysis of how the $\beta$ functions behave throughout the canonical transformation sequence. For this, we take advantage of the residual randomness in the random injection model when the part pertaining to the first $t$ colours has been exposed. The proof is divided into several pieces which are assembled after \cref{cl:ES2}. 

Recall from \eqref{Ldef} that
\begin{align}
L(\dv)
=
-\frac{\ell}n
+\sum_{i=0}^{\istar}\sum_{j=0}^{\ell-1}
\frac{
\beta_{x_j,t_j}^{(i)}(\dv^{(j)})
-\beta_{y_j,t_j}^{(i)}(\dv^{(j)})}
{n^{2i+1}},
\lab{Lagain}
\end{align}
where $\ell=\ell(\dv)$. 
We first show that the term $-\ell/n$ and those with $i=0$ in $L(\dv)$ combine deterministically nicely as follows.

\begin{lemma}\lab{l:wasH0}
For every $\dv\in\D$,
\begin{align*}
-\ell
+\sum_{j=0}^{\ell-1}
\left(
\beta_{x_j,t_j}^{(0)}(\dv^{(j)})
-\beta_{y_j,t_j}^{(0)}(\dv^{(j)})
\right)
=
-\rho n
+\sum_{(a,t)\in A\times Q}{d_{a,t}+1\choose2}.
\end{align*}
\end{lemma}

\begin{proof}
To see this, recall that $\beta_{x, q }^{(0)}(\ds)=d_{x,q}$ and note that $d^{(j)}_{y_j,t_j} =0$ for all $j$; see~\eqref{betadef} and Definition~\ref{def:ct}. 
It remains to evaluate
\bel{remains}
-\ell+\sum_{j=0}^{\ell-1}d^{(j)}_{x_j,t_j}.
\ee
For each $(a,t)$ with $d_{a,t}\ge2$, the terms
$d^{(j)}_{x_j,t_j}$ for which $(x_j,t_j)=(a,t)$ take each value in
$\{2,\ldots,d_{a,t}\}$ exactly once. (No such term is  less than 2 by definition of $\ct(\dv)$.) Hence
$$
\sum_{j=0}^{\ell-1}d^{(j)}_{x_j,t_j}
=
\sum_{(a,t):\,d_{a,t}\ge2}
\left({d_{a,t}+1\choose2}-1\right).
$$
Also, $\ell$ is the number of zero entries of $\dv$, so
\[
-\ell
=
\sum_{(a,t):\,d_{a,t}=0}
\left({d_{a,t}+1\choose2}-1\right).
\]
 Finally, $0= \sum_{(a,t):\,d_{a,t}=1}
\left({d_{a,t}+1\choose2}-1\right)$. Adding this to the two previous equations shows that~\eqn{remains} evaluates to the right hand side of the lemma's equation, as required.
\end{proof}

\begin{coro}\lab{c:izero}
If $\Dv\inprob\M(n,\rho)$, then
\begin{align*}
\E\left[
-\ell
+\sum_{j=0}^{\ell-1}
\left(
\beta_{x_j,t_j}^{(0)}(\Dv^{(j)})
-\beta_{y_j,t_j}^{(0)}(\Dv^{(j)})
\right)
\right]
=\frac{\rho n}{2}+O(\rho).
\end{align*}
\end{coro}

\begin{proof}
Note that for each $t\in Q$,  with probability 1 we have 
$$
\sum_{a\in A}{D_{a,t}+1\choose2}
=\frac12\sum_{a\in A}D_{a,t}^2
+\frac12\sum_{a\in A}D_{a,t}.
$$
The expected value of the first sum is $n+O(1)$ by
\cref{l:ImmediatePropertiesMultinomial}\ref{c:secondmoment}, while the second
sum is deterministically $n/2$. Summing over $t$ and applying
\cref{l:wasH0} proves the corollary.
\end{proof}

It remains to estimate the expected value of those terms in~\eqn{Lagain} for which $i\ge 1$. For this step, we find it  useful  to split the canonical sequence into phases according to the active colour. 
For $t\in Q$, let
$$
J_t(\dv) =\{j\in\{0,\ldots,\ell(\dv)-1\}:t_j=t\},
\qquad
m_t(\dv)=|J_t(\dv)|.
$$
By the definition of $\ct(\dv)$, the sets $J_t(\dv)$ partition $\{0,\ldots,\ell(\dv)-1\}$, and each is an
interval, possibly empty.  The contribution of $\beta^{(i)}$   to   $L$     during the $t$-phase, i.e.~when $t$ is the active colour, is 
\bel{Kdef}
K_{i,t}(\dv)
:=
\sum_{j\in J_t(\dv)}
\left(
\beta_{x_j,t}^{(i)}(\dv^{(j)})
-\beta_{y_j,t}^{(i)}(\dv^{(j)})
\right).
\ee
 Hence the  contribution to \eqref{Lagain} from $i\ge1$ is simply
$$
\sum_{i=1}^{\istar}\sum_{t\in Q}
\frac{K_{i,t}(\dv)}{n^{2i+1}}.
$$
 
 Below, in Lemma~\ref{l:EH1}, we will bound the expected value of $K_{i,t}(\Dv)$ for $\Dv\in \M(n,\rho)$. To facilitate notation within a $t$-phase, we enumerate $J_t$ locally. When $m_t>0$, let $j_t(k)$ be the $k$th element of $J_t$, for
$1\le k\le m_t$, and write
$$
\dv^{(t,k)}=\dv^{(j_t(k))},
\qquad
x_{t,k}=x_{j_t(k)},
\qquad
y_{t,k}=y_{j_t(k)}.
$$
With this notation we may rewrite $K_{i,t}(\dv)$ as 
\begin{align} \label{eq:Kit:ChangedNotation}
K_{i,t}(\dv)
& =
 \sum_{k=0}^{m_t-1}
 \big(
 \beta_{x_{t,k},t}^{(i)}(\Dv^{(t,k)})
 -
 \beta_{y_{t,k},t}^{(i)}(\Dv^{(t,k)})
 \big).
\end{align}

The essential deterministic facts about the evolution of the colour degrees along the canonical transformation sequence are captured by the following.
\begin{obs}\lab{obs:degreesDuringPhase}
For every $\dv\in\D$ and $t\in Q$,
\[
m_t=|\{a\in A:d_{a,t}=0\}|\le n,
\]
and $y_{t,1},\ldots,y_{t,m_t}$ are precisely the vertices $a\in A$ with initial
$t$-degree $d_{a,t}=0$, listed in their order on~$A$. Immediately before the $k$th step of
the $t$-phase,
\[
d^{(t,k)}_{a,r}
=
\begin{cases}
1,&r<t,\\
d_{a,t}+\displaystyle\sum_{h<k}
\bigl(\Ind_{\{y_{t,h}\}}(a)-\Ind_{\{x_{t,h}\}}(a)\bigr),&r=t,\\
d_{a,r},&r>t.
\end{cases}
\]
This is since each colour  $r<t$ has been treated before $t$ becomes active, none of the colours  $r>t$ has been altered before ``fixing'' colour $t$, and the $t$-colour degrees during the $t$-phase are determined from the definition of the canonical transformation sequence, where  in step $h$ the  $t$-colour degree of $x_{t,h}$ is reduced by 1 and that of $y_{t,h}$ is increased by 1. 
% \nkc{removed statememnt about every degree array appearing in the $t$-phase is determined by the canonical rule. Not only obvious from the definition, but I think it   follows from the very previous sentence. \agc{Ok.}}
\end{obs}

To estimate $\E  K_{i,t}(\Dv)$ for $\dsr \inprob \M(n,\rho)$, we may assume that $\Dv=\dFun(\pi)$ for a random injection $\pi : [\rho n]\to [n^2]$, by \cref{l:piToDprime}. 
We will estimate the expectations in question conditional on the set  $\pi(Q_t)$  (see Claim~\ref{cl:ES1}), rather than just the $t$-colour profile.  
An important feature of this conditioning is that it does not affect   colours other than $t$; the other colours are  determined by a uniformly random injection. 
Before imposing the  conditioning, we derive some typical properties of $\pi(Q_t)$.
 
For a set $U\subseteq[n^2]$ and $a\in A$, let 
$$
\theta_a(U)=|U\cap A_a|,
\qquad
\btheta(U)=(\theta_a(U))_{a\in A}.
$$
Thus, if  $\pi(Q_t)=U$, the $t$-colour degrees of $\dsr$ are given by $D_{a,t}=\theta_a(U)$. 
We call a vector $\mathbf u=(u_a)_{a\in A}$ a \emph{typical colour profile} if
$$
\sum_{a\in A}u_a=n,
\qquad
\max_{a\in A}u_a\le2\log^2n,
\qquad
\sum_{a\in A}u_a^2\le4n.
$$
Let
\[
\Ucal
=
\left\{
U\in{[n^2]\choose n}:\btheta(U)
\text{ is a typical colour profile}
\right\}.
\] 

 We next show that the $t$-colour profile is very likely to belong to $\Ucal$. 

\begin{lemma}\label{lem:colourDegreeConcentration}
Let \(\pi:[\rho n]\to[n^2]\) be a uniformly random injection,
let \(\Dv=\dFun(\pi)\), and, for \(t\in Q\), let $U_t=\pi(Q_t).$ 
Uniformly over $t\in Q$,
\(
\Pr(U_t\notin\Ucal)=o(n^{-2\log n}).
\)
Moreover, if $U_t=U\in\Ucal$, then, deterministically, for every
$1\le k\le m_t$,  
\[
\max_{a\in A}D^{(t,k)}_{a,t}\le2\log^2n,
\qquad
\sum_{a\in A}\big(D^{(t,k)}_{a,t}\big)^2\le4n.
\]
\end{lemma}

\begin{proof}
The set $U_t$ is a uniformly random $n$-subset of $[n^2]$. 
 For fixed $a\in A$ and positive integer $k$, 
 $$
\pr(\theta_a(U_t)\ge k) \le {n\choose k} n^{-k}\le \frac{1}{k!}=o(e^{-2k}).
$$
The union bound over $a$ now gives
$
\Pr\left(\max_a\theta_a(U_t)>2\log^2n\right)
=o(n^{-3\log n}).
$

To control the second moment, we repeat the truncation trick from the proof of \cref{l:Lstarconc} and define 
$$
F_t = F_t(\dsr)=\sum_{a\in A}\min\{D_{a,t}, 2\log^2n\}^2.
$$ 
It follows from this truncation, together with \cref{l:ImmediatePropertiesMultinomial}\ref{c:secondmoment}
that 
$$ \textstyle \E F_t \le \E \left[ \sum_{a\in A}D_{a,t}^2\right] = 2n + O(1).$$
Moreover, changing the injection $\pi$ to a permutation neighbour changes $F_t$ 
by $O(\log^2n)$.
Hence \cref{c:partials}\ref{c:2}, with deviation $\phi= n$, gives
$$
\Pr(F_t>4n)
\le2\exp\big(-\Omega\big(n/\log^4n\big)\big)
=o(n^{-3\log n}).
$$
The preceding  probabilistic upper bound on $\max_a\theta_a(U_t)$ implies that 
$F_t  = \sum_{a\in A}D_{a,t}^2$ with probability $1-o(n^{-3\log n})$. 
Thus, it follows that 
$\Pr(U_t\notin\Ucal)=o(n^{-2\log n}).$

During the $t$-phase of the canonical transformation sequence $\ct(\dsr)$, each  step  replaces a pair of $t$-degrees $(x,0)$,
where $x\ge2$, by $(x-1,1)$. Neither the maximum $t$-degree nor the sum of
the squares of the $t$-degrees can increase. The deterministic assertion
follows.
\end{proof}

We now estimate the expectation of the $K_{i,t}$. Recall from 
\eqref{eq:Kit:ChangedNotation} that 
$$ K_{i,t}(\dv)
 =
 \sum_{k=0}^{m_t-1}
 \big(
 \beta_{x_{t,k},t}^{(i)}(\Dv^{(t,k)})
 -
 \beta_{y_{t,k},t}^{(i)}(\Dv^{(t,k)})
 \big).$$ 

%\nic{The following might change given the change to Claim~\ref{cl:ES1}? Check later.}
\begin{lemma}\lab{l:EH1}
Suppose that $\log^2n\ll \rho\ll n/\log^2n$, and let
$\Dv\inprob\M(n,\rho)$. 
Then uniformly over $t\in Q$ and
$1\le i\le\istar$,
$$ |\E K_{i,t}(\Dv)|= O(n)^i\Big(
\rho^{i-1}n \log^2n
+(i-1)\rho^{i-2}n^{ 2}
\Big).
$$  
%\begin{align*}
%|\E K_{i,t}(\Dv)|
%& \le C^i\Big(
%\rho^{i-1}n^{i+1}\log^2n
%+(i-1)\rho^{i-2}n^{i+2}
%\Big)
%+O(n^{2i+2}\xi_n).
%\end{align*}
Consequently,  
\[
\sum_{t\in Q}\sum_{i=1}^{\istar}
\frac{|\E K_{i,t}(\Dv)|}{n^{2i+1}}
=O\left(\frac{\rho\log^2n}{n}\right).
\]
\end{lemma}

\begin{proof}
Fix $t\in Q$, $1\le i\le\istar$, and $a\in A$. Let $\pi:[\rho n]\to[n^2]$ be a uniformly random
injection, and set $\Dv=\dFun(\pi)$, so that
$\Dv\inprob\M(n,\rho)$ by \cref{l:piToDprime}.  Recall that  $U_t=\pi(Q_t)$.

For $1\le k\le m_t$, let $\Sigma_1(a,t,i;\Dv^{(t,k)})$ be the contribution
to the expansion \eqref{altbeta} of
$\beta_{a,t}^{(i)}(\Dv^{(t,k)})$ from those terms for which none of
$r_1,\ldots,r_i$ equals $t$. Thus
\begin{align}
\Sigma_1(a,t,i;\Dv^{(t,k)})
=
\sum_{r_1,\ldots,r_i\in Q\setminus\{t\}}
\sum_{c_1,\ldots,c_i\in A}
&D^{(t,k)}_{a,r_1}D^{(t,k)}_{c_i,t}
\prod_{h=1}^iD^{(t,k)}_{c_h,r_h}
\prod_{h=1}^{i-1}D^{(t,k)}_{c_h,r_{h+1}}.
\lab{eq:Sigma1-0}
\end{align}

\begin{claim}\lab{cl:ES1}
 Uniformly 
 for all $U\in\Ucal$, $1\le k\le m_t$, $a\in A$, and
$1\le i\le\istar$, 
\begin{align*}
\left|
\E\left[
\Sigma_1(a,t,i;\Dv^{(t,k)})
\,\middle|\,U_t=U
\right]
-((\rho-1)n)^i
\right|
=O\big( \rho^{i-1}n^{i }\log^2 n\big).
\end{align*}
\end{claim}
\begin{figure}[h]
    \centering
    \begin{tikzpicture}%[width=10cm, line cap=round, line join=round]
        \draw[thick]
            (0,0) -- (1.25,1.65)
            (1.65,1.65) -- (2.9,0)
            (3.45,0) -- (4.8,1.65)
            (5.2,1.65) -- (6.45,0)
            (6.9,0) -- (8.25,1.65);

        \node[below] at (0,-0.05) {$a=c_0$};
        \node[below] at (3.2,-0.05) {$c_1$};
        \node[below] at (6.75,-0.05) {$c_2$};

        \node[above] at (1.45,1.7) {$r_1$};
        \node[above] at (5,1.7) {$r_2$};
        \node[above] at (8.55,1.7) {$r_3=t$};

    \end{tikzpicture}
  \caption{A walk $W$ for $i=2$ representing a term in the product in~\eqn{altbeta}  for $i=2$.}
  \lab{f:zigzag0}
\end{figure}
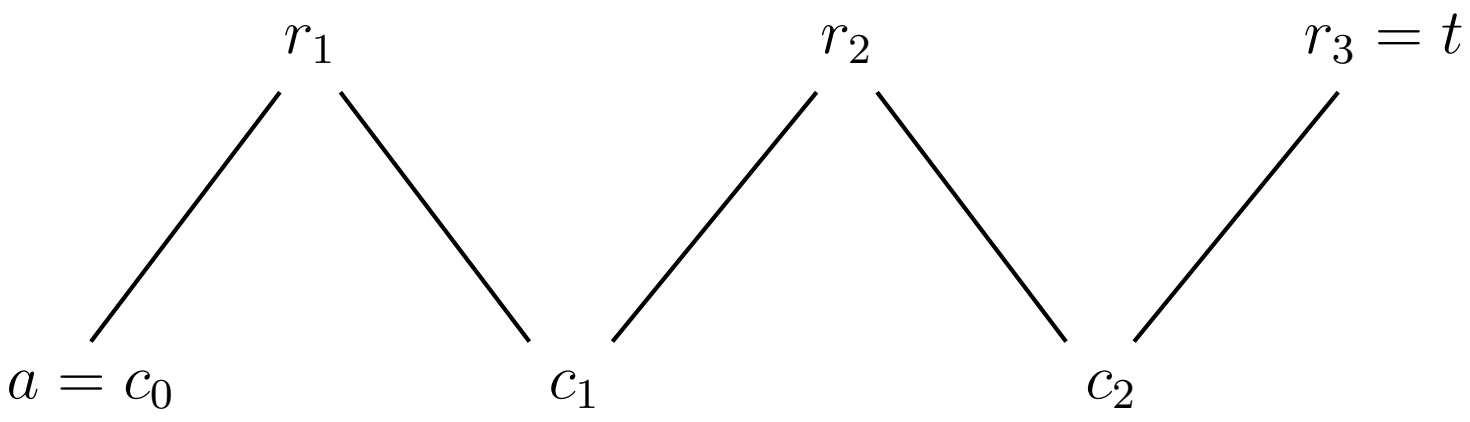
\begin{proof}
Fix $U\in\Ucal$ and $1\le k\le m_t$.
 It is useful to regard the degree factors in a summand of
\eqref{eq:Sigma1-0} as the edge weights of 
an  auxiliary alternating  walk 
\[
 W=W(\mathbf r,\mathbf c)
=(a,r_1,c_1,r_2,c_2,\ldots,r_i,c_i,t) 
\]
of length $2i+1$. (See \cref{f:zigzag0}.) It is important to note that   the same pair $\{c,r\}$ may possibly be used several times by $W$ (possibly in different directions); for an edge $e$ of $W$ we write  $c(e)$ and $r(e)$ for its endpoints in $A$ and $Q$ respectively.   By \cref{obs:degreesDuringPhase}, if $r(e)<t$ then $e$ has weight 1,   so we only need to take the product in~\eqn{eq:Sigma1-0} over elements of the sequence  $\cE_+ =\cE_+(\mathbf r,\mathbf c)$ corresponding to   those edges $e$  of $W$
for which $r(e)>t$. (The order in $\cE_+$ is the same as in $W$, starting from $(a,r_1)$.)   Thus
\begin{align*}
\Sigma_1(a,t,i;\Dv^{(t,k)})
=
\sum_{\mathbf r\in(Q\setminus\{t\})^i}
\sum_{\mathbf c\in A^i}
D^{(t,k)}_{c_i,t}
\prod_{e\in\cE_+} 
D^{(t,k)}_{c(e),r(e)}.
\end{align*}
For $z\in [\rho n]$ and $c\in A$, let $X_{z,c}$ be the indicator of the event
$\{\pi(z)\in A_c\}$. Also recall by \cref{obs:degreesDuringPhase} that $D^{(t,k)}_{c,r}=D_{c,r}$ for all $r>t$.
Thus, introducing a new variable $z_e$ for each edge $ e\in\cE_+$,    we may  substitute
\[
D^{(t,k)}_{c(e),r(e)}=\sum_{z_e\in Q_{r(e)}}X_{z_e,c(e)}
\]
 into the equation above and expand the product  to obtain  
\begin{align}
\Sigma_1(a,t,i;\Dv^{(t,k)})
=
\sum_{\mathbf r\in(Q\setminus\{t\})^i}
\sum_{\mathbf c\in A^i}
D^{(t,k)}_{c_i,t}
\sum_ {(z_e)_{e \in\cE_+} }
\prod_{e  \in\cE_+}X_{z_e,c(e)} 
\lab{eq:Sigma1}
\end{align}
%\nkc{You wrote that you thought the problem of summing over $e$ twice was still here in the above. But I don't see it since $(z_e)_{e \in\cE_+}$ is shorthand for the sequence
%$(z_{e_1}, \ldots, z_{e_j})$ where $(e_1,\ldots, e_j)$ is the sequence $\cE_+$.  I don't think it can be so easily construed as summing  over $e$.}
where the third summation is over all sequences of variables $z_e$, one for each $e\in \cE_+$.
Recall that we refer to elements $z\in Q_r$ as {\em pebbles of colour $r$}. In the case that  two   edges of $W$   have the same values of $c$ and $r$,   the pebbles used by the two edges can be the same, or they can be   different. We 
  split the above  sum as 
  \[
\Sigma_1=\Sigma_1^{\mathrm{dis}}+\Sigma_1^{\mathrm{rep}}
\]
according to whether the selected pebbles $z_e$ are all
distinct elements of $[\rho n]$ in a given term ($\Sigma_1^{\mathrm{dis}}$), or some pebble is repeated ($\Sigma_1^{\mathrm{rep}}$).

We also write  $\zeta=\zeta(\mathbf r,\mathbf c)= |\cE_+|\le2i$, where the last inequality holds because the final edge of $W$ uses colour $t$. For the analysis in the following two cases, recall that these $\zeta$ edges of $W$ refer to colours greater than $t$, and that  the restriction of $\pi$ to $\bigcup_{r>t} Q_r$ is a uniformly random injection.

  \smallskip

\noindent
{\bf Case 1. Distinct pebbles.}

Here we  estimate the expected value of $\Sigma_1^{\mathrm{dis}}$  conditional upon $U_t=U$. 
Fix the colours ${\bf r} = (r_1,\ldots,r_i)$, the vertices ${\bf c}=(c_1,\ldots,c_i)$, which determine the sequence $\cE_+$. Also fix a choice of distinct pebbles for each of the edges in $\cE_+$, whose vertex endpoints are, say, $b_1,\ldots,b_\zeta\in A$. Then there are $n-\theta_{b_j}(U)-O(\zeta)$ choices for the $j$'th pebble $z_j$ to maintain distinctness, and thus  
$$
\Prob\Big(
 \bigcap_{j=1}^{\zeta}\{\pi(z_j)\in A_{b_j}\}
 \, \big| \,U_t = U
\Big)
=
\prod_{j=1}^{\zeta}
\frac{n-\theta_{b_j}(U)- O(\zeta)}
     {n^2-n-j+1}.
$$
Since $\theta_b(U)\le 2\log^2n$ for all $b\in A$ (as $U\in \Ucal$) and $\zeta\le2i$, this equals $n^{-\zeta}
\big(
1+O\big( (i\log^2n+i^2)/n\big)
\big).
$
If we let $y_r$ be the number of edges of $\cE_+$  that are incident with colour $r$,
then the number of ways to choose the distinct pebbles is
$ \prod_{r>t}(n)_{y_r} =n^\zeta\left(1+O(i^2/n)\right).$ 
Consequently, for each fixed choice ${\bf r}$ of the colours and ${\bf c}$ of the boxes, the
%distinct-pebble contribution to~\eqref{eq:Sigma1}
contribution to $\E( \Sigma_1^{\mathrm{dis}} \, |\,U_t=U)$ is
\bel{fromPebbles}
D^{(t,k)}_{c_i,t}
\Big(
1+O\Big(\frac{i \log^2n+i^2}{n}\Big)
\big) = D^{(t,k)}_{c_i,t}
\Big(
1+O\Big(\frac{i \log^2n}{n}\Big)
\Big)
\ee
since $i\le \istar =O(\log n).$  
There are $(\rho-1)^i$  choices for $\mathbf r\in(Q\setminus\{t\})^i$, while
\bel{cisum}
  \sum_{\mathbf c\in A^i}D^{(t,k)}_{c_i,t}
=n^{i-1}\sum_{c_i\in A}D^{(t,k)}_{c_i,t}
=n^i.
\ee
It follows that 
\begin{align}
\E\left[\Sigma_1^{\mathrm{dis}}\mid U_t=U\right]
=((\rho-1)n)^i
+O\Big(i(\rho n)^i\frac{\log^2n}{n}\Big).
\lab{eq:ES1-dis}
\end{align}

\smallskip
\noindent
{\bf Case 2. Repeated pebbles.}
 
 As in Case 1, start by fixing the colours ${\bf r} = (r_1,\ldots,r_i)$ and the  vertices   ${\bf c}=(c_1,\ldots,c_i)$,  determining  the subsequence $\cE_+$, which we denote by   $(e_1,\ldots, e_\zeta)$, of $\cE$. Fix a corresponding term $T$ in  \eqref{eq:Sigma1},     
and let  $\Rcal$ denote the set of $j$ such that the  pebble $z_j$ associated with $e_j$ is equal to $z_{j'}$ for some $j'<j$. We call $\Rcal$ the {\em repetition set} of $T$ and set  $s=|\Rcal|$. Also let $\cE_=$ denote the subsequence of $\cE_+$ consisting of all $e_j$ with $j\in\Rcal$.  
Clearly the number of possible repetition sets is at most 
$$
\zeta^{s}\le (2i)^s.
$$
Now consider the contribution to  $\E\left[\Sigma_1^{\mathrm{rep}}\mid U_t=U\right]$ from all terms $T$ for a given  ${\bf r}$  and ${\bf c}$  and the repetition set $\Rcal$. Analogous to the argument leading to~\eqn{fromPebbles}, the $\zeta-s$ distinct pebbles can now be chosen in $n^{\zeta-s}\left(1+O(i^2/n)\right)$ ways.   The probability that these $\zeta-s$ pebbles are all assigned to the correct vertex boxes is clearly 
$n^{-\zeta+s}
\big(
1+O\big( (i\log^2n+i^2)/n\big)
\big).
$
Then   for the pebbles $z_j$ with $j\in \Rcal$,  we can choose which  ones they copy in at most $(2i)^s$ ways. 
Hence, given ${\bf r}$, ${\bf c}$ and $\Rcal$,  the contribution to $\E( \Sigma_1^{\mathrm{rep}} \, |\,U_t=U)$ is 
  given by $O((2i)^sD^{(t,k)}_{c_i,t})$; c.f.~\eqn{fromPebbles}.

Next, we break the summation of this bound
  over ${\bf r}$, ${\bf c}$ and $\Rcal$  into terms of two types.  Firstly, consider those terms where the penultimate edge $\{r_i,c_i\}$ of $\cE$ is not $e_j$ for some $j\in\Rcal$.  Here,  each of the  $2i-1-s$ edges in 
   $\cE_+ \setminus  (\{(r_i,c_i)\}\cup\Rcal $  that do not use repeated pebbles gives at its ``right hand" endpoint (as determined in Figure~\ref{f:zigzag0}) an independent choice of a vertex in $A$ (at most $i-1$ of these) or a colour in $Q$. This gives $O(\rho^{i-s}n^{i-1})$ choices for $r_1,\ldots,r_i,c_1\ldots, c_{i-1}$ since the right hand  endpoints of edges in the equality set are all determined from earlier edges in the sequence.  
Summing $D^{(t,k)}_{c_i,t}
$ over  $c_i\in A$  as in~\eqn{cisum} again gives $n$. This  produces the bound $O((2i)^s\rho^{i-s}n^{i})  
$   for the contribution to $\E( \Sigma_1^{\mathrm{rep}} \, |\,U_t=U)$  from terms of this type.
 
For the other terms,  $\{r_i,c_i\}\in \cE_=$. Here there are $O(\rho^{i-s+1}n^{i-1})$ choices for $r_1,\ldots,r_i$ and $c_1\ldots, c_{i-1}$,  accounting for the other $s-1$ edges in $\cE_=$. Since $c_i$ is determined by a repeated pebble, there is only one choice of $c_i$, which contributes $O(\log ^2 n)$ to $\sum_{c_i\in A}D^{(t,k)}_{c_i,t}$ by \cref{lem:colourDegreeConcentration} and since we condition on $U_t = U$ for $U\in \Ucal$. Comparing with~\eqn{cisum}, this again  gives the bound $O((2i)^s\rho^{i-s}n^{i})$ since $\rho<n/\log^2 n$.

Summing first over the choices of repetition sets $\Rcal$ and then over $s\le 2i$, we obtain
$$
\E\left(
\Sigma_1^{\mathrm{rep}}
\,\middle|\, U_t=U
\right)
=O(1) \sum_{s=1}^{2i}  (2i)^{2s}\rho^{i-s}n^{i })=O(i^2\rho^{i-1}n^{i }),
$$
 since $\log^2n = o(\rho)$.
Combining this estimate with \eqref{eq:ES1-dis} proves the claim since $\rho <n/\log^2 n$ and $i\le \log n$.
\end{proof}

We now turn to the remaining terms in the expansion \eqref{altbeta} of
$\beta_{a,t}^{(i)}(\Dv^{(t,k)})$, those in which
$r_h=t$ for at least one $h\in[i]$ .
Let $\Sigma_2(a,t,i;\dv)$ denote the  sum of these terms, so that 
\[
\beta_{a,t}^{(i)}(\dv)
=\Sigma_1(a,t,i;\dv)+\Sigma_2(a,t,i;\dv).
\]

\begin{claim}\lab{cl:ES2}
 Uniformly  for all $U\in\Ucal$,
$1\le k\le m_t$, $a\in A$, and $1\le i\le\istar$,
\begin{align*}
\E\left[
\Sigma_2(a,t,i;\Dv^{(t,k)})
\,\middle|\,U_t=U
\right]
\le
 O(1)^i\left(
\rho^{i-1}n^i\log^2n
+(i-1)\rho^{i-2}n^{i+1}
\right).
\end{align*}
\end{claim}

\begin{proof}
For
$r,s\in Q$ and $\dv\in\D$, set
\[
S_{r,s}(\dv)=\sum_{c\in A}d_{c,r}d_{c,s}.
\]
With $r_{i+1}=t$, \eqref{altbeta} can be rewritten as
\begin{align}
\beta_{a,t}^{(i)}(\dv)
=
\sum_{r_1,\ldots,r_i\in Q}
d_{a,r_1}\prod_{h=1}^iS_{r_h,r_{h+1}}(\dv)
\lab{eq:Sigma-Alt}
\end{align}
and  $\Sigma_2(a,t,i;\dv)$ is the part of this sum for which
$r_h=t$ for at least one $h\in[i]$. 

Fix $U\in\Ucal$ and $1\le k\le m_t$. We first establish   a high probability bound on the factors $S_{r_h,r_{h+1}}(\dv)$. Let $\Fcal$ be the event
$\{U_t=U\}$ and $\Jcal$ the event that $ 
S_{r,s}(\Dv^{(t,k)})\le 4n$
 for every $r,s\in Q$. We claim that, uniformly over the present choices of $t$, $k$ and $U$,
\begin{align}
\Pr(\overline\Jcal\mid\Fcal)\le\xi_n
\lab{eq:Jprob}
\end{align}
for a suitable sequence $\xi_n=o(n^{-2\log n}).$ 

Indeed, if either $r$ or $s$ is less than $t$, then
$S_{r,s}(\Dv^{(t,k)})=n$ by \cref{obs:degreesDuringPhase}. The case
$r=s=t$ follows deterministically from
\cref{lem:colourDegreeConcentration}. It remains to consider $r,s\ge t$ with
at least one of them strictly greater than $t$.
Let $J=\lfloor 2\log^2n\rfloor$ and recall that $U_t=U\in\Ucal$ implies in particular that $|U|=n$.  
Conditioning on $\Fcal$, i.e.\ that $\{U_t=U\}$, the images of the colour classes $Q_r$ with $r > t$  
form a uniformly random injection $\pi^*$ into $[n^2]\sm U$, and thus 
$$
\Pr(D_{c,r}\ge J\mid \Fcal)
\le \binom{n}{J}\frac{(n-\theta_c(U))_J}{(n(n-1))_J}
\le \binom {n}{J}(n-1)^{-J}
$$
for all $c\in A$ and $r> t$. 
Taking the union bound shows that with probability
$1-o(n^{-3\log n})$, all such degrees $D_{c,r}$ are at most $J$. 
Hence, in view of \cref{obs:degreesDuringPhase}, 
\bel{Dtrunc}
\pr(D^{(t,k)}_{c,r}\le J \text{ for all } 0\le k \le m_t \text{ and } r> t\mid \Fcal)= 1-o(n^{-3\log n}).
\ee
To show concentration, we repeat the idea in the proof of \cref{l:Lstarconc}. For $r,s\ge t$, let $Z_{r,s}$ denote the version of $S_{r,s}(\Dv^{(t,k)})$ obtained by truncating all the colour degrees $D_{c,r}$ from above at $J$. Changing the  
injection $\pi^*$ by a transposition changes $Z_{r,s}$ by $O(J)$. Also, elementary
sampling calculations give that, for $r>t$, 
\begin{align*}
\E\Big (\sum_cD_{c,r}^2\,\big|\,\Fcal\Big)
&=
n+\frac{(n)_2}{(n^2-n)_2}
\sum_c(n-\theta_c(U))_2
\le2n,
\end{align*}
and, for distinct $r,s>t$,
\begin{align*}
\E\Big(\sum_cD_{c,r}D_{c,s}\,\big|\,\Fcal\Big)
=
\frac{n^2}{(n^2-n)_2}
\sum_c(n-\theta_c(U))_2
\le2n.
\end{align*}

Finally, if $s>t$, then 
$
\E (D_{c,s} \mid \Fcal)= (n-\theta_c(U))/(n-1)
$
and hence, since the $t$-degrees in the $k$th step of the $t$-phase are fixed under
$\Fcal$,
\begin{align*}
\E\Big(
\sum_cD^{(t,k)}_{c,t}D_{c,s}
\,\big|\,\Fcal
\Big)
=
\frac1{n-1}
\sum_cD^{(t,k)}_{c,t}(n-\theta_c(U))
\le 2n 
\end{align*}
for $n>1$. Applying \cref{c:partials}\ref{c:3}, with one or two unexposed colours and
deviation $n$, gives 
\[
\Pr(Z_{r,s}>4n\mid\Fcal)
\le2\exp\left(-\Omega\left(n/  J^2  \right)\right).
\]
The union bound over $r$ and $s$, followed by removal of the truncation in defining $Z_{r,s}$  with the help of~\eqn{Dtrunc}, proves \eqref{eq:Jprob}. 

Splitting according to $\Jcal$ we get 
\begin{align}
\E(\Sigma_2\mid\Fcal)
=
\E(\Sigma_2\mid\Fcal,\Jcal)\Pr(\Jcal\mid\Fcal)
+\E(\Sigma_2\mid\Fcal,\overline\Jcal)
\Pr(\overline\Jcal\mid\Fcal).
\lab{sig2cond}
\end{align}
By definition of $\Jcal$ and $\Sigma_2$ (cf.~\eqref{eq:Sigma-Alt}), 
\begin{align}\label{eq:aux672}
\E(\Sigma_2(a,t,i;\Dv^{(t,k)}) \mid \Fcal,\Jcal) \le (4n)^i 
\sum_{\substack{r_1,\ldots,r_i\in Q\\
r_h=t\text{ for some }h}}
\E(D^{(t,k)}_{a,r_1}\mid \Fcal,\Jcal) .
\end{align}
If, in the sum on the right hand side, $r_1=t$, we have  $D^{(t,k)}_{a,t}\le 2\log^2 n$, by \cref{lem:colourDegreeConcentration} and since we condition on $\Fcal=\{U_t=U\}$. 
Thus, the tuples with $r_1=t$ contribute at most $2\rho^{i-1}\log^2n$. 
For each $2\le h\le i$, the tuples with $r_h=t$ and $r_1\ne t$ 
contribute at most
$\rho^{i-2}\sum_{r_1\in Q}D^{(t,k)}_{a,r_1}\le 2 \rho^{i-2} n,$ 
since the original total degree at $a$ is at
most $n$, while replacing the colours below $t$ by $1$ can add at most
$\rho$ to that total.   Hence,  
\begin{align*}
\E(\Sigma_2\mid\Fcal,\Jcal)
 =O(1)^i\left(
\rho^{i-1}n^i\log^2n
+(i-1)\rho^{i-2}n^{i+1}
\right).
\end{align*}
  
For the term involving $\overline\Jcal$ in~\eqn{sig2cond}, we use the general deterministic bound
\begin{align*} \textstyle
S_{r,s}(\Dv^{(t,k)}) = \sum_{c\in A}
D^{(t,k)}_{c,r}D^{(t,k)}_{c,s}
\le
\left(\sum_cD^{(t,k)}_{c,r}\right)
\left(\sum_cD^{(t,k)}_{c,s}\right)
=n^2,
\end{align*}
by  non-negativity and expanding. 
Recalling that $\Sigma_2$ is the sum on the right-hand-side of~\eqref{eq:Sigma-Alt} for which $r_h=t$ for at least one $h\in [i]$, we obtain that 
$\Sigma_2 \le i \rho^{i-1} n^{2i+1}$ for all $\dv\in\dset$.  
Multiplying by the bound on $\Pr(\overline\Jcal\mid\Fcal)$ in~\eqn{eq:Jprob}  and using $i\le\log n$ gives a bound absorbed by the preceding one.
The claim now
follows from \eqref{sig2cond}.
\end{proof}

We return to the proof of \cref{l:EH1}. Combining Claims
\ref{cl:ES1} and \ref{cl:ES2}, we obtain that  for all $U\in\Ucal$, 
$1\le k\le m_t$, and $a\in A$,
\begin{align}
&\left|
\E\Big(
\beta_{a,t}^{(i)}(\Dv^{(t,k)})
\,\big|\,U_t=U
\Big)
-(\rho-1)^in^i
\right|
=O(n)^i \big( \rho^{i-1}   \log^2n + (i-1)\rho^{i-2} n \big)
\lab{eq:bPE}
\end{align}
since $1\le i\le \istar\le \log n$ and $\rho=o(n/\log^{2}n)$.

Conditional on $U_t=U$, the length $m_t$ and the vertices
$x_{t,k},y_{t,k}$ are fixed. Therefore, 
the term $(\rho-1)^in^i$ in the left side of
\eqref{eq:bPE} cancels in the difference~\eqref{eq:Kit:ChangedNotation} 
defining $K_{i,t}$, and we obtain 
\begin{align*}
\left|
\E (K_{i,t}(\Dv)\mid U_t=U ) 
\right|
&=   m_t\, O(n)^i \big( \rho^{i-1}  \log^2n + (i-1)\rho^{i-2} n \big)\\
&= O(n)^i 
\big( \rho^{i-1} n  \log^2n + (i-1)\rho^{i-2} n^2\big),
\end{align*}
  Averaging over
$U\in\Ucal$ preserves the same bound.

To deal with $\overline\Ucal$, recall that 
$0\le \beta_{a,q}^{(i)}(\dv')\le n^{2i+1}$ for all~$\dv'\in\D$, by  the final comment in \cref{r:beta}. 
Consequently $|K_{i,t}(\dv)|\le m_t \, n^{2i+1}\le n^{2i+2}$ since it is easily checked from the definitions that  $\dv'\in \dset$ for every $\dv'\in \ct(\dv)$.
Hence, by \cref{lem:colourDegreeConcentration}, there exists a sequence
$\xi_n=o(n^{-2\log n})$ such that
$$
\E(K_{i,t}(\dv)\mid U_t \in\overline \Ucal)\pr(\overline \Ucal)
= O(n^{2i+2}\xi_n).
$$
Combining this with the case $U_t\in\Ucal$ above gives the first assertion of the lemma.

The second assertion follows easily  from this bound, with the  only significant contributions coming from terms with $i=1$.   This completes the proof of \cref{l:EH1}.
\end{proof}

\begin{proof}[Proof of \cref{c:EL}]
By \eqref{Lagain}, \cref{c:izero}, and \cref{l:EH1},
\begin{align*}
\E L(\Dv)
&=
\frac1n\left(\frac{\rho n}{2}+O(\rho)\right)
+\sum_{t\in Q}\sum_{i=1}^{\istar}
\frac{\E K_{i,t}(\Dv)}{n^{2i+1}}
=
\frac\rho2+O\left(\frac{\rho\log^2n}{n}\right).\qedhere
\end{align*}
\end{proof}

We finish by transferring the expectation from $L$ to $\Ltilde$.

\begin{proof}[Proof of \cref{c:ELstar}] 
Recall the definition of $L(\dv)$ from~\eqref{c:ELstar}. 
Recall that 
$\E[ \Ltilde(\Dv)\Ind_{\dsetminus_0}]=   \E[ L(\Dv)\Ind_{\dsetminus_0}]$ by Remark~\ref{r:betatilde}; it follows that
$$
 \E[ \Ltilde(\Dv)] = \E L(\Dv)-\E[ L(\Dv)\Ind_{\dset\setminus\dsetminus_0}]+   \E[ \Ltilde(\Dv)\Ind_{\dset\setminus\dsetminus_0}].
$$

As noted at the end of the proof \cref{l:EH1}, $\beta_{x,t}^{(i)}(\dv') \le n^{2i+1}$,  for any $\beta$ appearing in the definition of $L(\dv)$.
It follows that $L(\ds)=O(\ell i^*)=O(\rho n \log n)$ uniformly for all $\ds\in\dset$. 
Moreover, from \cref{l:ImmediatePropertiesMultinomial}\ref{l:D0cond:perms} we have 
 $ \pr(\dsr\not\in\dsetminus_0)=o(1/n^2)$. Thus, % \cref{c:EL} implies 
 $$   \E\bigl[L(\Dv)\Ind_{\dset\setminus\dsetminus_0}\bigr]
    =O\left(\frac{\rho\log n}{n}\right).
$$
By virtually the same argument, we also have 
$$\E[ \Ltilde(\Dv)\Ind_{\dset\setminus\dsetminus_0}]  =O\left(\frac{\rho\log n}{n}\right).$$ 
Thus, by  \cref{c:EL},   
\begin{align*}
\E \Ltilde(\Dv) &=    \rho/2 + O(\rho\log^2 n/n),
\end{align*}
as required.
\end{proof}
As noted at the start of Section~\ref{s:last}, this completes all the pieces of the proof of  Theorems~\ref{t:main} and \ref{t:general}.
\smallskip

\noindent {\bf AI Declaration.\ }In this work, AI was not used for obtaining any results or proofs, but only for some minor assistance in making a few editorial and notational changes in one round of revising the presentation.

\end{document}